\documentclass[12pt]{amsart}
\usepackage[utf8]{inputenc}
\usepackage{tikz}
\usetikzlibrary{arrows.meta}
\usetikzlibrary{calc}
\usepackage{graphicx}
\usepackage{float}
\usepackage[T1]{fontenc}
\usepackage{lmodern}
\usepackage{amsmath,amssymb,amsthm,mathtools}
\usepackage[a4paper,margin=27mm]{geometry}
\usepackage{microtype}
\usepackage{enumitem}
\usepackage[colorlinks=true,linkcolor=blue,citecolor=blue,urlcolor=blue]{hyperref}
\usepackage{tikz-cd}
\usepackage{booktabs,tabularx}
\hypersetup{pdftitle={Cusp limits of Kahler--Einstein metrics on surface models}}
\numberwithin{equation}{section}
\newtheorem{theorem}{Theorem}[section]
\newtheorem{proposition}[theorem]{Proposition}
\newtheorem{lemma}[theorem]{Lemma}
\newtheorem{corollary}[theorem]{Corollary}
\theoremstyle{definition}
\newtheorem{definition}[theorem]{Definition}
\newtheorem{remark}[theorem]{Remark}

\newcommand{\Q}{\mathbb Q}
\newcommand{\C}{\mathbb C}
\newcommand{\CP}{\mathbb{CP}}
\newcommand{\ddc}{dd^c}
\newcommand{\D}{\mathbb D}

\DeclareMathOperator{\Exc}{Exc}
\DeclareMathOperator{\Supp}{Supp}
\DeclareMathOperator{\Sing}{Sing}
\DeclareMathOperator{\ord}{ord}
\DeclareMathOperator{\tr}{tr}
\DeclareMathOperator{\Ric}{Ric}
\DeclareMathOperator{\Bisec}{Bisec}
\allowdisplaybreaks[1]
\definecolor{lineone}{HTML}{1F63AD}
\definecolor{linetwo}{HTML}{258774}
\definecolor{linethree}{HTML}{9A5A13}
\definecolor{linefour}{HTML}{7850A3}
\definecolor{exceptional}{HTML}{C73942}
\definecolor{ink}{HTML}{202B35}
\definecolor{muted}{HTML}{596774}
\definecolor{survivor}{HTML}{B82E3A}

\newcommand{\diagramfont}{\fontsize{12}{14}\selectfont}

\tikzset{
    curve/.style = {
        line width = 1.15pt,
        line cap = round
    },
    cycle curve/.style = {
        curve,
        line width = 0.50pt,
        double = white,
        double distance = 1.15pt
    },
    exceptional curve/.style = {
        curve,
        draw = exceptional
    },
    survivor curve/.style = {
        curve,
        draw = survivor,
        solid
    },
    omitted string/.style = {
        draw = ink,
        densely dotted,
        line width = 1pt
    },
    point/.style = {
        circle,
        fill = ink,
        inner sep = 1.45pt
    },
    point label/.style = {
        font = \diagramfont,
        text = ink
    },
    curve label/.style = {
        font = \diagramfont
    },
    label/.style = {
        font = \diagramfont,
        text = ink,
        align = center
    },
    survivor label/.style = {
        label,
        text = survivor
    },
    heading/.style = {
        font = \bfseries\diagramfont,
        text = ink,
        align = center
    },
    explanation/.style = {
        font = \diagramfont,
        text = muted
    },
    center highlight/.style = {
        draw = exceptional,
        densely dashed,
        line width = 0.5pt
    },
    filling graph/.style = {
        font = \footnotesize,
        text = ink,
        line cap = round,
        line join = round
    },
    filling edge/.style = {
        draw = ink,
        line width = 0.8pt
    },
    filling vertex/.style = {
        point,
        draw = ink,
        inner sep = 0pt,
        minimum size = 5.4pt
    },
    filling survivor/.style = {
        circle,
        draw = survivor,
        fill = white,
        line width = 1.25pt,
        inner sep = 0pt,
        minimum size = 7pt
    },
    filling text/.style = {
        inner sep = 1.6pt
    },
    filling title/.style = {
        font = \small\bfseries,
        inner sep = 1pt
    },
    filling number/.style = {
        font = \scriptsize,
        text = lineone,
        inner sep = 1pt
    },
    filling mark/.style = {
        draw = survivor,
        line width = 1.15pt
    },
    filling arrow/.style = {
        filling edge,
        -{Stealth[length = 1.7mm]},
        line width = 0.7pt
    }
}

\newcommand{\fillingMark}[2]{%
    \draw[filling mark]
        ($(#1)!.5!(#2)!.11cm!90:(#2)$)
        --
        ($(#1)!.5!(#2)!.11cm!-90:(#2)$);
}

\newcommand{\Lm}[1]{L^{(m)}_{#1}}
\newcommand{\Sm}[1]{S_{m,#1}}

\newcommand{\stricttransforms}{%
    \draw[curve, lineone] (-5.5,-2.5) -- (6,-2.5);
    \draw[cycle curve, linetwo] (-5.3,5.06) -- (4.6,-1.87);
    \draw[cycle curve, linethree] (-4.8,-3.1) -- (-0.7,5.1);
    \draw[cycle curve, linefour] (-1.3,5.1) -- (2.8,-3.1);
    \node[curve label, lineone] at (-1.0,-3.1) {$L_1$};
    \node[curve label, linetwo] at (-5.5,4.5) {$L_2$};
    \node[curve label, linethree, anchor = east] at (-3.3,0.7) {$L_3$};
    \node[curve label, linefour, anchor = west] at (0.1,2.8) {$L_4$};
    \foreach \x/\y in {-4.5/-2.5,2.5/-2.5,-1/4.5}{
        \node[point] at (\x,\y) {};
    }
    \node[point] at ({-103/54},{145/54}) {};
    \node[point] at ({23/26},{19/26}) {};
    \node[point label] at (-5,-1.8) {$P_{13}$};
    \node[point label] at (2,-3.2) {$P_{14}$};
    \node[point label, anchor = east] at (-2.25,2.65) {$P_{23}$};
    \node[point label, anchor = west] at (1.15,1.1) {$P_{24}$};
    \node[point label, anchor = west] at (-0.65,4.1) {$P_{34}$};
}

\newcommand{\curvestroke}[3][curve]{%
    \draw[#1] ($(#2)!-0.10!(#3)$) -- ($(#2)!1.10!(#3)$);
}

\newcommand{\caseconfiguration}[1]{%
    \draw[cycle curve] (-5.15,3.59) -- (-1.5,8.7);
    \draw[cycle curve] (-2.5,8.7) -- (2,2.4);
    \draw[cycle curve] (-5.2,6.54) -- (6.7,1.185);
    \node[label] at (-4,7.5) {$\Lm{3}$};
    \node[label] at (0.5,6.5) {$\Lm{4}$};
    \node[label] at (6.0,2.5) {$\Lm{2}$};
    \node[label] at (-1.9,5.9) {$C_m^{\mathrm{cyc}}$};
    \node[point] at (-2,8) {};
    \node[point] at ({-132/37},{1074/185}) {};
    \node[point] at ({20/19},{354/95}) {};
    \node[label] at (-2,9.5) {$P_{34}$};
    \node[label] at (-5,5.5) {$P_{23}$};
    \node[label] at (2.1,4) {$P_{24}$};

    \draw[curve, draw = lineone] (-6.2,-6) -- (6.7,-6);
    \node[label, text = lineone] at (0,-6.8)
        {$\Lm{1}$};

    \coordinate (b0) at (5.3,-6);
    \coordinate (b1) at (6.1,-5.05);
    \coordinate (a1) at (5.3,-4.25);
    \coordinate (a2) at (6.1,-3.45);
    \coordinate (b2) at (5.3,-2.6);
    \coordinate (b3) at (6.1,-1.4);
    \coordinate (a3) at (5.3,-0.75);
    \coordinate (a4) at (6.1,-0.1);
    \coordinate (b4) at (5.3,0.65);
    \coordinate (b5) at (6.1,1.455);
    \curvestroke{b1}{a1}
    \draw[omitted string] (a1) -- (a2);
    \curvestroke{a2}{b2}
    \curvestroke{b2}{b3}
    \curvestroke{b3}{a3}
    \draw[omitted string] (a3) -- (a4);
    \curvestroke{a4}{b4}

    \coordinate (c03) at (-5.9,-6);
    \coordinate (c13) at (-5.3,-3.8);
    \coordinate (c23) at (-5.9,-2.0);
    \coordinate (c33) at (-4.8,0.1);
    \coordinate (c43) at (-5.0,3.8);
    \curvestroke{c03}{c13}
    \draw[omitted string] (c13) -- (c23);
    \curvestroke{c23}{c33}

    \coordinate (c04) at (0.8,-6);
    \coordinate (c14) at (0.2,-3.8);
    \coordinate (c24) at (0.8,-2.0);
    \coordinate (c34) at (0.2,0.1);
    \coordinate (c44) at (1.75,2.75);
    \curvestroke{c04}{c14}
    \draw[omitted string] (c14) -- (c24);
    \curvestroke{c24}{c34}

    \ifnum#1=1\relax
        \curvestroke[survivor curve]{b0}{b1}
        \curvestroke[survivor curve]{b4}{b5}
        \curvestroke[survivor curve]{c33}{c43}
        \curvestroke[survivor curve]{c34}{c44}
        \node[survivor label, anchor = east] at (5.6,-5.35)
            {$\Sm{1}$};
        \node[survivor label, anchor = west] at (3,0.9)
            {$\Sm{2}$};
        \node[survivor label, anchor = east] at (-5.2,2.3)
            {$\Sm{3}$};
        \node[survivor label, anchor = west] at (-1.2,1.8)
            {$\Sm{4}$};
    \else
        \node[label, font = \bfseries\diagramfont] at (3.5,-3.5)
            {Chain I};
        \node[label, font = \bfseries\diagramfont] at (-2.3,-5.1)
            {Chain II};
    \fi
}

\title{Fillings of complete K\"{a}hler-Einstein metrics}

\author{Ching-Hsien Lee}
\address{Department of Mathematics, Rutgers University, Piscataway, NJ 08854, U.S.A.}
\email{cl1539@math.rutgers.edu}

\author{Chi Li}
\address{%
\begin{tabular}[t]{@{}l@{}}
Department of Mathematics, Rutgers University, Piscataway, NJ 08854, U.S.A.\\
Department of Mathematics, Johns Hopkins University, 
Baltimore, MD 21218, U.S.A.
\end{tabular}}
\email{chi.li@rutgers.edu, cli261@jh.edu}

\author{Wenfei Liu}
\address{%
\begin{tabular}[t]{@{}l@{}}School of Mathematical Sciences, Xiamen University, 422 Siming South Road,\\
Xiamen 361005, Fujian Province, P. R. China
\end{tabular}}
\email{wliu@xmu.edu.cn}

\date{\today}
\begin{document}
\begin{abstract}
We give a metric interpretation of Alexeev-Liu's construction of the volume accumulation phenomenon. Let $X$ be a normal projective log canonical surface
and 
$B$ be a reduced simple normal crossings divisor in the smooth locus of $X$ such that $K_X + B$ is ample. Under explicit hypotheses on boundary blow-ups and contractions, the canonical K\"{a}hler-Einstein metrics on the resulting models with ample canonical divisors, pulled back to the complement of $B$ and the non-klt points of $X$, converge smoothly on compact subsets to its complete K\"ahler--Einstein metric of Poincar\'e type along $B$. Such metric convergence is the K\"{a}hler-Einstein analogue of Thurston's Dehn filling construction for complete hyperbolic manifolds. 
\end{abstract}

\maketitle

\section{Introduction}

In low-dimensional topology and Riemannian geometry, Dehn filling provides a fundamental mechanism for compactifying complete cusped manifolds. Thurston's hyperbolic Dehn surgery theorem \cite[\S5.8]{Thurston} produces hyperbolic metrics on sufficiently large fillings of cusped hyperbolic 3-manifolds, while Anderson \cite{Anderson} and Bamler \cite{Bamler} constructed Einstein metrics on fillings of toral ends of finite-volume real-hyperbolic manifolds in higher dimensions, establishing smooth convergence on compact subsets and pointed Gromov--Hausdorff convergence to the limiting cusp metric. 

In parallel, an algebraic counterpart to Dehn filling emerges from the birational geometry of surfaces in Alexeev and Liu's study (\cite{AL}, \cite{ALAccumulation}) about volume accumulation for log surfaces. In this paper, we will mainly focus on a direct generalization of examples in \cite{AL} which already illustrate the key idea of their construction. Set $B = L_1 + L_2 + L_3 + L_4$, where $L_i$ are four lines in general position. Starting from $(\CP^2, B)$, 
Alexeev and Liu constructed the six four-parameter series of normal projective log canonical surfaces $Z_m$ of Picard rank one with ample canonical divisors in \cite[Table~2]{AL} whose canonical volume $K_{Z_m}^2$ converges to the log canonical volume $(K_{\CP^2}+B)^2$. More precisely, they obtain each surface by a sequence of blow-ups $\pi_m: X_m \to \CP^2$ centered at crossings of boundary curves. Then, one keeps four exceptional curves $S_{m,1}, \dots, S_{m,4}$ on $X_m$ and contracts all the other boundary curves via a birational morphism $\mu_m: X_m \to Z_m$. The images of the kept curves are called \emph{survivors}. Each of the six series has four integer parameters $x_1,\ldots,x_4 \geq 2$. We consider sufficiently large parameters for which the resulting surface is log canonical with an ample canonical divisor. The \emph{weight matrix} is defined by
\[
    W_m := \left(\ord_{S_{m,a}}(\pi_m^*L_i)\right)_{a,i=1}^4.
\]
For our purposes, we write these parameters as $x_i = x_{m,i}$ for a sequence of configurations. In each row indexed by $a$, the positions of the two nonzero entries identify the two original lines whose intersection is the initial blow-up center. The column indexed by $i$ containing $x_{m,a}$ identifies the line $L_i$ whose strict transform is followed by the subsequent blow-ups. For example, Case~2 of \cite[Table~2]{AL} has the following weight matrix and dual graph where $L^{(m)}_i$ is the strict transform of $L_i$ on $X_m$.
\begin{figure}[H]
    \centering
    \begin{minipage}[c]{0.42\linewidth}
        \centering
        $\displaystyle
            W_m = \begin{pmatrix}
                x_{m,1} & 1 & 0 & 0 \\
                1 & x_{m,2} & 0 & 0 \\
                1 & 0 & x_{m,3} & 0 \\
                1 & 0 & 0 & x_{m,4}
            \end{pmatrix}
        $
    \end{minipage}\hfill%
    \begin{minipage}[c]{0.55\linewidth}
        \centering
        \begin{tikzpicture}[
            x = 0.68cm,
            y = 0.68cm,
            font = \diagramfont,
            graph edge/.style = {
                draw = ink,
                line width = 1.0pt,
                line cap = round
            },
            original vertex/.style = {
                circle,
                draw = ink,
                fill = ink,
                minimum size = 2.6mm,
                inner sep = 0pt
            },
            survivor vertex/.style = {
                circle,
                draw = survivor,
                fill = white,
                line width = 1.1pt,
                minimum size = 3mm,
                inner sep = 0pt
            }
        ]
            \coordinate (V1) at (-2,-2);
            \coordinate (V2) at (-2,2);
            \coordinate (V3) at (2,2);
            \coordinate (V4) at (2,-2);
    
            \draw[graph edge] (V1) -- (V2) -- (V3) -- (V4) -- cycle;
            \draw[graph edge] (V2) -- (V4);
    
            \draw[graph edge] (V1) -- (-0.16,-0.16);
            \draw[graph edge] (0.16,0.16) -- (V3);
    
            \foreach \i in {1,2,3,4}{
                \node[original vertex] at (V\i) {};
            }
    
            \node[survivor vertex] at (-2,-1) {};
            \node[survivor vertex] at (-2,1) {};
            \node[survivor vertex] at (1,1) {};
            \node[survivor vertex] at (0.8,-2) {};
    
            \node[anchor = north east] at (-2.12,-2.12) {$\Lm{1}$};
            \node[anchor = south east] at (-2.12,2.12) {$\Lm{2}$};
            \node[anchor = south west] at (2.12,2.12) {$\Lm{3}$};
            \node[anchor = north west] at (2.12,-2.12) {$\Lm{4}$};
    
            \node[text = survivor, anchor = east]
                at (-2.22,-1) {$\Sm{1}$};
            \node[text = survivor, anchor = east]
                at (-2.22,1) {$\Sm{2}$};
            \node[text = survivor, anchor = north west]
                at (0.5,0.6) {$\Sm{3}$};
            \node[text = survivor, anchor = north]
                at (0.8,-2.22) {$\Sm{4}$};
        \end{tikzpicture}
    \end{minipage}
\end{figure}
\noindent The first two entries in the first row are nonzero, so we blow up $P_{12} = L_1 \cap L_2$, which creates an exceptional curve of weight $(1,1,0,0)$. Then, because $x_{m,1}$ is in the first column, we repeatedly blow up the intersection of the newest exceptional curve with the strict transform of $L_1$,
\[
    (1,1,0,0) \longrightarrow (2,1,0,0) \longrightarrow \cdots \longrightarrow (x_{m,1},1,0,0),
\]
giving the first row of the weight matrix. The following diagram further illustrates the blow-up process: 
\begin{figure}[H]
    \centering
    \resizebox{.78\textwidth}{!}{%
    \begin{minipage}{\textwidth}
    \begin{tikzpicture}[x = 0.58cm, y = 0.5cm, text = ink]
        \begin{scope}
            \node[heading] at (0,6.5) {(a) Four lines in general position};
            \draw[curve, lineone] (-5.5,-2.5) -- (6,-2.5);
            \draw[cycle curve, linetwo] (-5.3,5.06) -- (6,-2.85);
            \draw[cycle curve, linethree] (-4.8,-3.1) -- (-0.7,5.1);
            \draw[cycle curve, linefour] (-1.3,5.1) -- (2.8,-3.1);
            \foreach \x/\y in {-4.5/-2.5,2.5/-2.5,-1/4.5,5.5/-2.5}{
                \node[point] at (\x,\y) {};
            }
            \node[point] at ({-103/54},{145/54}) {};
            \node[point] at ({23/26},{19/26}) {};
            \node[point label] at (-5,-1.8) {$P_{13}$};
            \node[point label] at (2,-3.2) {$P_{14}$};
            \node[point label, anchor = east] at (-3,2.65) {$P_{23}$};
            \node[point label, anchor = west] at (1.15,1.1) {$P_{24}$};
            \node[point label, anchor = west] at (-0.65,4.1) {$P_{34}$};
            \node[point label] at (5.25,-3.25) {$P_{12}$};
            \node[curve label, lineone] at (-1.0,-3.1) {$L_1$};
            \node[curve label, linetwo] at (-5.5,4.5) {$L_2$};
            \node[curve label, linethree, anchor = east] at (-3.3,0.7) {$L_3$};
            \node[curve label, linefour, anchor = west] at (0.1,2.8) {$L_4$};
            \draw[center highlight] (5.5,-2.5) circle[radius = 0.3];
        \end{scope}

        \begin{scope}[xshift = 8.3cm]
            \node[heading] at (0,6.5) {(b) First blow-up at $P_{12}$};
            \stricttransforms
            \draw[exceptional curve] (4.0,-2.95) -- (4.0,-0.95);
            \node[point] at (4.0,-2.5) {};
            \node[curve label, exceptional, anchor = west] at (4,-0.5)
                {$E_1$};
            \draw[center highlight] (4.0,-2.5) circle[radius = 0.3];
        \end{scope}
    \end{tikzpicture}

    \begin{minipage}[t]{0.49\linewidth}
        \vspace{0pt}
        \centering
        \parbox[t][0.75cm][t]{\linewidth}{%
            \centering\diagramfont\bfseries
            (c) Complete configuration on $X_m$
        }\par
        \begin{tikzpicture}[x = 0.50cm, y = 0.45cm]
            \path[use as bounding box] (-7.5,-7.4) rectangle (7.5,9.9);
            \caseconfiguration{1}
        \end{tikzpicture}

    \end{minipage}\hfill%
    \begin{minipage}[t]{0.49\linewidth}
        \vspace{0pt}
        \centering
        \parbox[t][0.75cm][t]{\linewidth}{%
            \centering\diagramfont
            {\bfseries (d) Four survivors removed}
        }\par
        \begin{tikzpicture}[x = 0.50cm, y = 0.45cm]
            \path[use as bounding box] (-7.5,-7.4) rectangle (7.5,9.9);
            \caseconfiguration{0}
        \end{tikzpicture}
    \end{minipage}
    \end{minipage}}%
    \caption{The blow-up construction in Case~2}
    \label{fig:case2-configurations}
\end{figure}
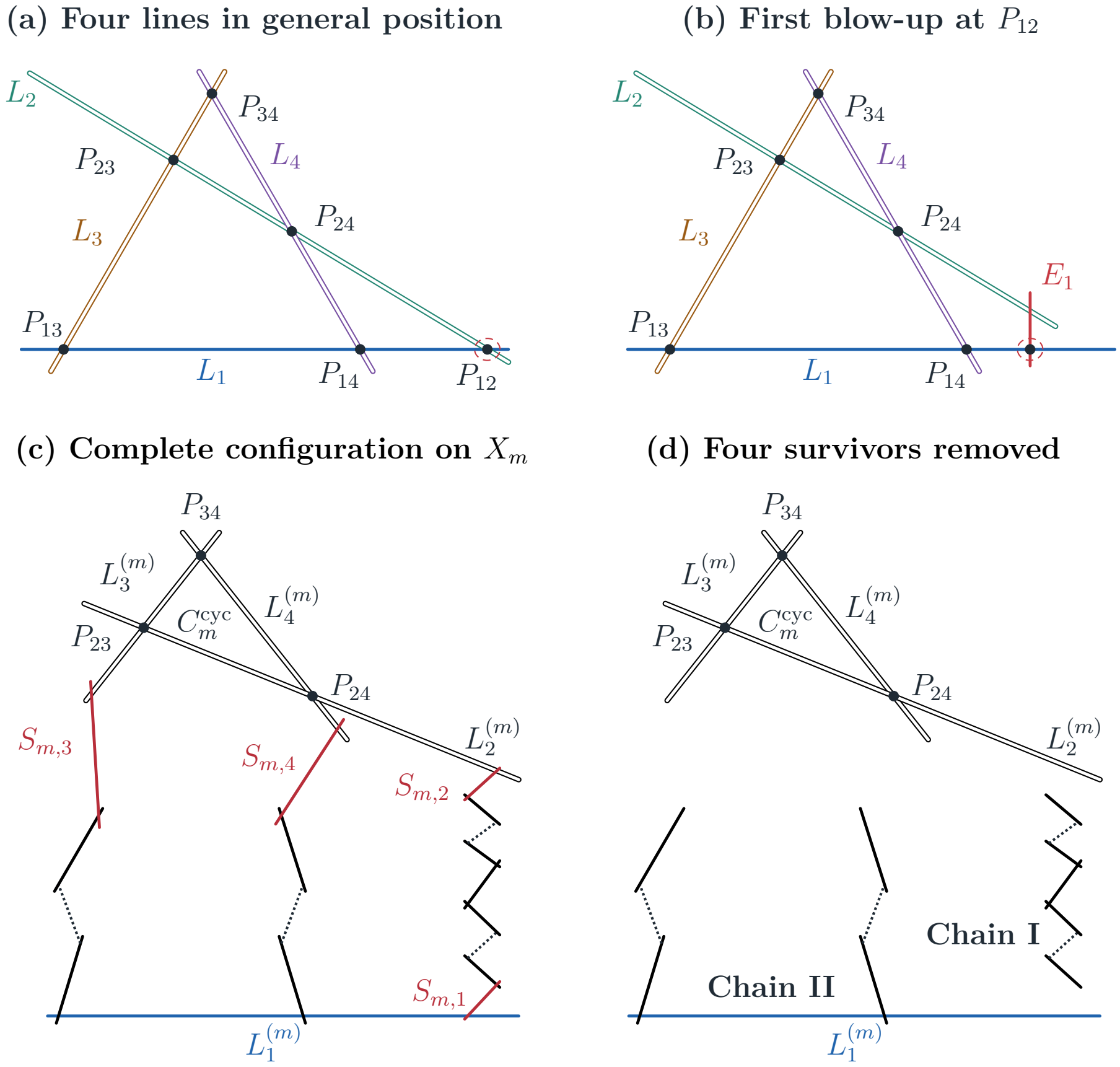
\noindent It is worth noting that there is a cycle $C_m^{\mathrm{cyc}} = \Lm{2} + \Lm{3} + \Lm{4}$ shown with double strokes and two chains. For sufficiently large parameters, the cycle contracts to a log canonical non-klt cusp, and the two chains contract to klt singularities. As mentioned previously, this construction admits a direct interpretation via filling slopes. See Remark~\ref{rem:local-filling}. In addition, the surfaces $Z_m$ may have different topology, mirroring the non-homeomorphic manifolds produced by Thurston's surgery. 

This geometric picture motivates the question of whether the canonical K\"ahler--Einstein metrics on these birational models recover the complete K\"ahler--Einstein metric of Poincar\'e type on the four-line complement. Put $U = \CP^2 \setminus B$ and let $\omega_\infty$ be the complete K\"ahler--Einstein metric of Poincar\'e type on $U$ \cite{Kob,TY}. For each $Z_m$, let $\omega_{Z_m}$ be its canonical K\"ahler--Einstein current, restricted to a smooth metric on $(Z_m)_{\mathrm{reg}}$ \cite[Theorem~A]{BG}. Normalize both metrics by $\Ric(\omega) = - \omega$, set $U_m = \pi_m^{-1}(U)$, and use the comparison embedding
\[
    \iota_m := \mu_m \circ (\pi_m|_{U_m})^{-1}:U \hookrightarrow (Z_m)_{\mathrm{reg}}.
\]
We establish the following convergence theorem.

\begin{theorem}
\label{thm:alexeev-liu}
Let $(Z_m)$ be a sequence of normal projective log canonical surfaces with ample canonical divisors obtained from one of the six four-parameter constructions in \cite[Table~2]{AL}. If $\min_i x_{m,i} \to \infty$ as $m \to \infty$, then
\[
    \iota_m^*\omega_{Z_m} \longrightarrow \omega_\infty
\]
in $C^\infty_{\mathrm{loc}}(U)$. Let $(Y_m,d_m)$ be the metric completion of $((Z_m)_{\mathrm{reg}},d_{\omega_{Z_m}})$. For every fixed basepoint $o \in U$,
\[
    (Y_m,d_m,\iota_m(o)) \longrightarrow (U,d_{\omega_\infty},o)
\]
in the pointed Gromov--Hausdorff topology.
\end{theorem}
More generally, let $X$ be a connected normal projective log canonical surface and write $\Sing(X)$ for its singular locus, $\Sigma_{\mathrm{nklt}}$ for the non-klt locus of $X$, and $\Sigma_{\mathrm{klt}} = \Sing(X) \setminus \Sigma_{\mathrm{nklt}}$ for the set of klt singular points of $X$. Let $B$ be a reduced simple normal crossings (SNC) divisor on $X$ whose support is disjoint from $\Sing(X)$ such that $K_X + B$ is ample. Assume that each point of $\Sigma_{\mathrm{nklt}}$ has one of the types in Kobayashi's classification \cite[Theorem~3.1, pp.~343--346]{Kob90}, namely type~\textup{(2)}, type~\textup{(2)}$^*$, type~\textup{(3)}, or type~\textup{(3)}$^*$. See Section~\ref{sec:local-estimates} for a description of these singularities and their local models. Put $U = X \setminus (B \cup \Sigma_{\mathrm{nklt}})$. Since $K_X + B$ is ample, $(X,B)$ is its own log canonical model. Again, let $\omega_\infty$ be Kobayashi's complete K\"ahler--Einstein orbifold metric on $U$, normalized by $\Ric(\omega_\infty) = -\omega_\infty$ \cite[\S3.0, Theorem~1]{Kob90}. Since $\omega_\infty$ is of Poincar\'e type along $B$, its volume form is locally bounded above by a constant multiple of the Poincar\'e model volume form. Thus the plurisubharmonic weights induced by $\omega_\infty^2$ on $K_X + B$ are locally bounded above near $B$ and extend across $B$. They also extend across the isolated singularities of $X$ by normality. Thus, Kobayashi's volume formula \cite[\S3.2.3, p.~358]{Kob90} and uniqueness in the full-mass class \cite{BG} identify $\omega_\infty$ with the restriction of the canonical K\"ahler--Einstein current of $(X,B)$ to $U$. At each point of $\Sigma_{\mathrm{klt}}$, its lift to a uniformizing chart is smooth and positive. Along $B$, the metric is of Poincar\'e type. On a punctured neighborhood of each point of $\Sigma_{\mathrm{nklt}}$, it is comparable to the metric induced by the product Poincar\'e metric on the bidisk in types \textup{(2)} and \textup{(2)}$^*$, or by the complex hyperbolic metric on the ball in types \textup{(3)} or type \textup{(3)}$^*$. The estimates in \cite[\S3.2.2, pp.~354--357]{Kob90} give bounded geometry in quasi-coordinates near $B$ and near each point of $\Sigma_{\mathrm{nklt}}$. 

Let $f \colon \widetilde X \to X$ be the minimal good resolution over $\Sigma_{\mathrm{nklt}}$ and an isomorphism elsewhere. Since $f$ is an isomorphism near $B$, we identify $B$ with its pullback $f^*B$. Write $E = \sum_i E_i$ for the reduced exceptional divisor of $f$ and put $\widetilde B = E + B$. Then, $E \cap B = \varnothing$ and $\widetilde B$ has simple normal crossings.

\begin{theorem}\label{thm:main}
Let $(X,B)$, $U$, $\omega_\infty$, $f \colon \widetilde X \to X$ and $\widetilde B$ be as above. Suppose that the following conditions hold:
\begin{enumerate}[label = \textup{(H\arabic*)}, leftmargin = *]
    \item\label{hyp:boundary-blowups} For each $m$, the morphism $\pi_m \colon X_m \to \widetilde X$ is a finite composition of blow-ups, each centered at a crossing of the reduced total transform of $\widetilde B$.
    \item\label{hyp:canonical-models} For each $m$, the morphism $\mu_m \colon X_m \to Z_m$ is birational, $Z_m$ is a normal projective log canonical surface, $K_{Z_m}$ is ample, and $\Exc(\mu_m) \subseteq (\pi_m^*\widetilde B)_{\mathrm{red}}$.
    \item\label{hyp:discrepancy-decay} As $m \to \infty$, we have
    \begin{equation}\label{eq:discrepancy-decay}
        \varepsilon_m := \max_S \frac{1}{\ord_S(\pi_m^*\widetilde B)} \longrightarrow 0,
    \end{equation}
    where the maximum runs over the prime components $S$ of $(\pi_m^*\widetilde B)_{\mathrm{red}}$ such that $\mu_m(S)$ is a curve. The maximum is taken to be zero if there are no such components.
\end{enumerate}
Put $U_m := (f \circ \pi_m)^{-1}(U)$ and define $\iota_m := \mu_m \circ \bigl((f \circ \pi_m)|_{U_m}\bigr)^{-1}$. Let $\omega_{Z_m}$ be the canonical K\"ahler--Einstein current on $Z_m$ normalized by $\Ric(\omega_{Z_m}) = -\omega_{Z_m}$ on $(Z_m)_{\mathrm{reg}}$ and  $(Y_m,d_m)$ be the metric completion of $((Z_m)_{\mathrm{reg}},d_{\omega_{Z_m}})$. Then,
\begin{enumerate}[label = \textup{(\arabic*)}, leftmargin = *]
    \item $\iota_m^*\omega_{Z_m} \to \omega_\infty$ in $C^\infty_{\mathrm{loc}}(U)$ as $m \to \infty$, with convergence in uniformizing charts at the points of $\Sigma_{\mathrm{klt}}$.
    \item For every $o \in U$, the pointed spaces $(Y_m,d_m,\iota_m(o))$ converge to $(U,d_{\omega_\infty},o)$ in the pointed Gromov--Hausdorff topology as $m \to \infty$, where $d_{\omega_\infty}$ is the orbifold length distance.
\end{enumerate}
\end{theorem}

The following corollary says that when $B = 0$ and every non-klt point of $X$ has type~\textup{(2)}, \textup{(2)}$^*$, or \textup{(3)}$^*$, the approximating surfaces in Theorem~\ref{thm:main} can be chosen to be klt. Note that this type condition corresponds to the condition of \textit{accessibility} for log canonical singularities in the sense of Alexeev-Liu \cite[Definition 2.3]{ALAccumulation}. 
\begin{corollary}\label{uni:existfill}
Let $X$ be a connected normal projective log canonical surface with ample $K_X$. Suppose that every non-klt point of $X$ is a cusp of type~\textup{(2)}, a quotient of a cusp of type~\textup{(2)}$^*$, or a quotient of a simple elliptic singularity of type~\textup{(3)}$^*$. Then $X$ is a limit, in the two metric senses of Theorem~\ref{thm:main} with $B = 0$, of projective klt surfaces with ample canonical divisor.
In particular, the complete K\"{a}hler-Einstein metric space $X$ is a Gromov-Hausdorff limit of compact K\"{a}hler-Einstein spaces with isolated orbifold singularities. 
\end{corollary}

\begin{remark}
In \cite[Theorem~3.1]{ALAccumulation}, Alexeev-Liu studied a general construction for volume accumulation of stable surfaces. For their general examples, one should be able to adapt the construction of canonical K\"{a}hler-Einstein currents on varieties of general type via higher birational models in (\cite{Tsu06}, \cite{BEGZ10}, \cite{ST12}) to derive weak convergence of K\"{a}hler-Einstein currents. In the specific examples considered in Theorem \ref{thm:main}, we upgrade the weak convergence to smooth convergence on common open subsets by using precise regularity properties of K\"{a}hler-Einstein metrics on log canonical surfaces. 
\end{remark}
The convergence in Theorem \ref{thm:main} is related to earlier results on cusp formation in degenerating K\"ahler--Einstein metrics. \textcolor{black}{For a fixed pair, Guenancia \cite{GuenanciaConesCusps} showed that conic K\"ahler--Einstein metrics with negative Ricci curvature converge to the complete K\"ahler--Einstein metric of Poincar\'e type as the cone angle approaches zero. Later work by Ji \cite{Ji} treated small-angle limits for simple normal crossings boundaries, whereas Biquard and Guenancia \cite{BiquardGuenancia} established sharper degeneration and rescaling results in locally symmetric and Fano settings. Cusp formation also arises when the complex structure varies on a fixed four-manifold: Fu, Hein, and Jiang \cite{FuHeinJiang} constructed such a degeneration of K\"ahler--Einstein surfaces with negative Ricci curvature in which a complex-hyperbolic cusp forms and a Tian--Yau gravitational instanton bubbles off.}

\textcolor{black}{While those cone-to-cusp constructions vary the cone angles along a fixed divisor, we instead vary the boundary blow-ups and contractions with $m$, producing normal, projective, log canonical surfaces $Z_m$ whose canonical divisors are ample. Through the embeddings $\iota_m \colon U \hookrightarrow Z_m$, all of these canonical metrics live on the common open surface $U$, where we compare them using small-angle conic metrics along $B$ for the lower volume-form bound.} Theorem \ref{thm:main} gives sufficient conditions for convergence by controlling boundary modifications, resulting singularities, and log discrepancies relative to the boundary multiplicities. The discrepancy condition \eqref{eq:discrepancy-decay} provides the divisor comparisons, while the boundary estimates justify the volume form comparison and Siu--Yau arguments. 	Subsection \ref{subsec:four-lines} verifies these conditions for Alexeev--Liu's six series, giving a metric interpretation of their volume accumulation phenomenon \cite{AL}: the canonical metrics recover the complete cusp metric on the four-line complement, smoothly on compact subsets and, after metric completion, in the pointed Gromov--Hausdorff sense.

Di Cerbo and Golla \cite[Theorem~1.1]{DiCerboGolla} construct finite-volume complex-hyperbolic surfaces whose smooth compactifications obtained by filling all cusps with disk bundles over tori admit no Einstein metric. \textcolor{black}{In contrast, the singular birational compactifications produced by Alexeev--Liu's construction admit canonical K\"ahler--Einstein metrics of negative Ricci curvature, and Theorem~\ref{thm:main} establishes that they converge to the complete Poincar\'e-type K\"ahler--Einstein metric on the four-line complement both locally smoothly and in the pointed Gromov--Hausdorff sense. Even when topological obstructions rule out smooth Einstein fillings in the complex-hyperbolic setting, these singular birational models and their local filling interpretation provide a natural analogue of Einstein Dehn filling.
\vskip 2mm
\noindent \textbf{Outline of the Proof.} 
Our method to prove metric convergence is based on geometric estimates for complex Monge-Amp\`{e}re equations.  
Volume-form upper and lower bounds are derived from the divisor inequalities in Section~\ref{sec:volume-squeeze}. Section~\ref{sec:local-estimates} establishes the bounds for the pulled-back canonical metric near the boundary by combining Royden's theorem with finite quotient charts at the klt singularities and ball or bidisk cusp models at non-klt points. In Section~\ref{sec:smooth-convergence}, these volume estimates yield local $C^0$ convergence of the relative potentials, which the Siu--Yau estimate and interior elliptic regularity upgrade to smooth convergence of the metrics on compact subsets of $U$, including on local uniformizing charts over $\Sigma_{\mathrm{klt}}$.} Section~\ref{sec:pointed-gh-convergence} identifies the metric completions and uses length comparisons on compact balls of the complete limiting orbifold to prove pointed Gromov--Hausdorff convergence for every basepoint in $U$. Section~\ref{sec:examples-on-the-projective-plane} verifies the hypotheses for the six Alexeev--Liu series and for the construction from a smooth plane cubic and a transverse line in $\CP^2$. Finally, Section~\ref{uni:recipes} proves Corollary~\ref{uni:existfill} by constructing klt fillings for singularities of types~\textup{(2)}, \textup{(2)}$^*$, and \textup{(3)}$^*$ when $B = 0$.
\vskip 2mm
\noindent
\textbf{Acknowledgement}
C.-H. Lee and C. Li are partially supported by NSF (Grant No. DMS-2305296).
W. Liu is supported by the NSFC (no. 12571046).
This project was initiated when the second author visited Xiamen University in July 2026 and he would like to thank the math department at Xiamen University for its hospitality. 
\vskip 2mm
\noindent
\textbf{AI Usage Statement}
The authors developed the ideas and proof strategy for the divisor comparison, volume form comparison, smooth convergence, and pointed Gromov–Hausdorff convergence. AI was used to carry out and check associated computations and to assist with exposition, literature searches, and LaTeX/TikZ preparation. The authors take full responsibility for the mathematical claims, references, and final text.

\section{Preliminaries}
\label{sec:preliminaries}

\begin{definition}
\label{def:log-discrepancies}
Let $X$ be a normal variety and $\mathcal D$ an effective $\mathbb Q$-divisor such that $K_X + \mathcal D$ is $\mathbb Q$-Cartier. For a proper birational morphism $\mu: Y \to X$, with $Y$ normal, define the crepant pullback divisor $\mathcal D_Y$ by
\[
    K_Y + \mathcal D_Y = \mu^*(K_X + \mathcal D).
\]
For a prime divisor $C \subset Y$, its log discrepancy is defined as $A_{X, \mathcal D}(C) = 1 - \ord_C \mathcal D_Y$. The pair is \emph{Kawamata log terminal} (klt) if $A_{X, \mathcal D}(C) > 0$ and \emph{log canonical} (lc) if $A_{X, \mathcal D}(C) \geq 0$ for every prime divisor $C$ on every normal birational model $Y$ of $X$. 
\end{definition}

We adopt the convention $dd^c = \sqrt{-1}\partial\bar\partial$. The Ricci form of a K\"ahler metric $\omega$ on a smooth surface is given in local holomorphic coordinates by $\Ric(\omega) = - dd^c\log\omega^2$. For a smooth Hermitian metric $h$ on a holomorphic line bundle $L$ and a local holomorphic frame $e$, we define the curvature form by
\[
    \Theta(h) = - dd^c\log\|e\|_h^2.
\]
For an orbifold metric, these formulas are understood in uniformizing charts. Write $B = \sum_i B_i$. Since the support of $B$ is disjoint from $\Sing(X)$, each prime divisor $B_i$ is Cartier, and $\mathcal O_X(B_i)$ has a canonical holomorphic section $\sigma_{B_i}$ with zero divisor $B_i$. Fix a smooth Hermitian metric $h_{B_i}$ on each $\mathcal O_X(B_i)$, put $h_B := \bigotimes_i h_{B_i}$, and let $\sigma_B := \bigotimes_i \sigma_{B_i}$. Define
\begin{equation}\label{eq:boundary-section-norm}
    \|\sigma_B\|^2 := \prod_i \|\sigma_{B_i}\|_{h_{B_i}}^2.
\end{equation}
When $B$ is empty, the product is understood to be $1$. Write $E = \sum_i E_i$ for the reduced exceptional divisor of $f$, where the $E_i$ are its irreducible components. Since $f$ is an isomorphism near $B$, we identify $B$ with $f^*B$ and write $\widetilde B = E + B$ as in Theorem~\ref{thm:main}. For each component $B_j$ of $B$, we also write $\sigma_{B_j}$ and $h_{B_j}$ for the pullbacks $f^*\sigma_{B_j}$ and $f^*h_{B_j}$ on $\widetilde X$. Since $E \cap B = \varnothing$, we may choose a smooth Hermitian metric $h_{E_i}$ on each $\mathcal O_{\widetilde X}(E_i)$ for which $\sigma_{E_i}$ has norm one near $B$. For $\widetilde B = B + E$, the product metric gives
\[
    \|\sigma_{\widetilde B}\|^2 = \|\sigma_B\|^2 \prod_i \|\sigma_{E_i}\|_{h_{E_i}}^2,
\]
as in \eqref{eq:boundary-section-norm}. Write $(\pi_m^*\widetilde B)_{\mathrm{red}} = \sum_j C_j$. Each $C_j$ lies in the smooth locus of $X_m$ and is therefore Cartier. We choose smooth Hermitian metrics $h_{m,C_j}$ on $\mathcal O_{X_m}(C_j)$ so that for each component $\widetilde C$ of $\widetilde B$,
\begin{equation}\label{eq:pullback-metric-calibration}
    \bigotimes_j h_{m,C_j}^{\ord_{C_j}(\pi_m^*\widetilde C)} = \pi_m^*h_{\widetilde C}.
\end{equation}
To make these choices, start with arbitrary smooth Hermitian metrics on the component line bundles. The strict transform of $\widetilde C$ occurs with multiplicity one in $\pi_m^*\widetilde C$ and with multiplicity zero in the pullback of every other prime component of $\widetilde B$. We may therefore adjust the metric on each strict transform by a smooth positive function so that \eqref{eq:pullback-metric-calibration} holds for all $\widetilde C$. Using these fixed component metrics for every $\Q$-divisor $D = \sum_j d_j C_j$ supported on $(\pi_m^*\widetilde B)_{\mathrm{red}}$, we define
\begin{equation}\label{eq:divisor-section-norm}
    \|\sigma_D\|^2 := \prod_{j:\,d_j \ne 0} \left(\|\sigma_{C_j}\|_{h_{m,C_j}}^2\right)^{d_j}
\end{equation}
on $X_m \setminus \Supp D$. By \eqref{eq:pullback-metric-calibration}, these choices ensure that
\[
\begin{aligned}
    \|\sigma_{\pi_m^*B}\|^2 &= (f \circ \pi_m)^*\|\sigma_B\|^2, \\
    \|\sigma_{\pi_m^*\widetilde B}\|^2 &= \pi_m^*\|\sigma_{\widetilde B}\|^2.
\end{aligned}
\]
The following lemma relates the coefficients of a divisor to the vanishing and pole orders of its section norm in the Monge--Amp\`ere equations.

\begin{lemma}\label{lem:section-norms}
Let $\mathcal D = \sum_j a_j \mathcal D_j$ be a $\Q$-divisor supported in the smooth locus of a normal surface. For fixed smooth Hermitian metrics $h_{\mathcal D_j}$ on $\mathcal O(\mathcal D_j)$, define
\[
    \|\sigma_{\mathcal D}\|^2 := \prod_j \left(\|\sigma_{\mathcal D_j}\|_{h_{\mathcal D_j}}^2\right)^{a_j}
\]
on the complement of $\Supp \mathcal D$. Let $W$ be a coordinate chart in the smooth locus in which the components of $\Supp \mathcal D$ meeting $W$ are $\mathcal D_1,\ldots,\mathcal D_k$, with $\mathcal D_j \cap W = \{z_j = 0\}$. After shrinking $W$, there is a constant $C \geq 1$, depending on $\mathcal D$, the chart, and the chosen metrics, such that
\begin{equation}\label{eq:local-section-norm}
    C^{-1}\prod_{j=1}^k |z_j|^{2a_j} \leq \|\sigma_{\mathcal D}\|^2 \leq C\prod_{j=1}^k |z_j|^{2a_j}
\end{equation}
on $W \setminus \Supp \mathcal D$.
\end{lemma}

\begin{definition}\label{def:comparability}
Two K\"ahler metrics $\omega_1$ and $\omega_2$ on a complex manifold $V$ are comparable if there is a constant $C \geq 1$ such that
\[
    C^{-1}\omega_2 \leq \omega_1 \leq C\omega_2.
\]
The inequalities are understood as inequalities of quadratic forms. Thus, for every $x \in V$ and every real tangent vector $\xi \in T_xV$, with $J$ the complex structure,
\[
    C^{-1}\omega_2(\xi,J\xi) \leq \omega_1(\xi,J\xi) \leq C\omega_2(\xi,J\xi).
\]
Similarly, two positive volume forms $\Omega_1$ and $\Omega_2$ on $V$ are comparable if there is a constant $C \geq 1$ such that
\[
    C^{-1} \leq \frac{\Omega_1}{\Omega_2}(x) \leq C
\]
for every $x \in V$. On a complex orbifold, the same definitions apply to the lifted metrics and volume forms in uniformizing charts with the same constant $C$ on all charts.
\end{definition}

\section{Volume form squeeze}
\label{sec:volume-squeeze}

With the notation of Theorem~\ref{thm:main}, let $\omega_\infty$ be the complete K\"ahler--Einstein orbifold metric on $U$ and, for each $m$, let $Z_m$ be the corresponding normal projective log canonical surface. By the orbifold extension of the Aubin--Yau theorem in the klt case \cite{Aubin,Yau,EGZ} and the existence theorem of Berman--Guenancia in the log canonical case \cite{BG}, there exists a canonical K\"ahler--Einstein current $\omega_{Z_m}$ on $Z_m$. Its restriction to $(Z_m)_{\mathrm{reg}}$, the regular part of $Z_m$, is a smooth K\"ahler metric satisfying
\begin{equation}\label{eq:canonical-current-on-Z_m}
    \Ric(\omega_{Z_m}) = -\omega_{Z_m}.
\end{equation}
Since $\mu_m$ maps $U_m = (f \circ \pi_m)^{-1}(U)$ isomorphically onto its image, the pullback of $\omega_{Z_m}$ defines a K\"ahler orbifold metric on $U_m$. We write
\begin{equation}\label{eq:pullback-canonical-metric}
    \omega_m := (\mu_m^*\omega_{Z_m})|_{U_m}.
\end{equation}
The following proposition compares the volume forms on $U_m$. Here $\omega_{\Gamma_m}$ denotes the canonical K\"ahler--Einstein metric for the perturbed boundary $\Gamma_m$ constructed in Lemma~\ref{lem:divisor-squeeze} below. The metrics on $\widetilde X$, $Z_m$ and $U$ are pulled back by $\pi_m$, $\mu_m$ and $f \circ \pi_m$, respectively. At points over $\Sigma_{\mathrm{klt}}$, the comparisons are understood in uniformizing charts.

\begin{proposition}\label{prop:volume-squeeze}\label{min:volume}
Assume \ref{hyp:boundary-blowups}--\ref{hyp:discrepancy-decay}. Then for all sufficiently large $m$, we have
\begin{equation}\label{eq:volume-form-squeeze}
    (\pi_m^*\omega_{\Gamma_m})^2 \leq \omega_m^2 \leq ((f \circ \pi_m)^*\omega_\infty)^2
\end{equation}
on $U_m = X_m \setminus (\pi_m^*\widetilde B)_{\mathrm{red}}$.
\end{proposition}
Our strategy is to compare the corresponding divisors on $X_m$, since their coefficients control the vanishing and pole orders of the defining section norms in the Monge--Amp\`ere equations. Combining these section-norm estimates with potential bounds controls the logarithmic volume ratios near the boundary, after which the maximum principle can be applied to obtain \eqref{eq:volume-form-squeeze}. Write $E = \sum_i E_i$ for the reduced exceptional divisor of $f$. When $E \ne 0$, negative definiteness of its intersection matrix gives a unique $\Q$-divisor $F = \sum_i a_i E_i$ satisfying $F \cdot E_i = -1$ for every $i$. Its coefficients are positive by \cite[Lemmas~3.40--3.41]{KM}. Pick a positive integer $n$ so that $nF$ is integral and set $G = B + nF$, or simply take $G = B$ if $E = 0$. We next use $G$ to build a boundary $\Gamma_m$ on $\widetilde X$ whose pullback bounds $\mu_m^*K_{Z_m}$ from below.
\begin{lemma}\label{lem:divisor-squeeze}
Assume \ref{hyp:boundary-blowups}--\ref{hyp:discrepancy-decay} and recall from \eqref{eq:discrepancy-decay} that
\[
    \varepsilon_m = \max_S \frac{1}{\ord_S(\pi_m^*\widetilde B)} \longrightarrow 0,
\]
where $S$ runs over the prime components of $(\pi_m^*\widetilde B)_{\mathrm{red}}$ mapped to curves by $\mu_m$. For all sufficiently large $m$, the boundary 
\[
    \Gamma_m := f^*(K_X + B) - K_{\widetilde X} - \left(\varepsilon_m + \frac{1}{m}\right)G
\]
satisfies
\begin{equation}\label{eq:divisor-squeeze}
    \pi_m^*(K_{\widetilde X} + \Gamma_m) \leq \mu_m^*K_{Z_m} \leq (f \circ \pi_m)^*(K_X + B),
\end{equation}
The difference $\mu_m^*K_{Z_m} - \pi_m^*(K_{\widetilde X} + \Gamma_m)$ is at least $m^{-1}\pi_m^*G$ and hence has positive coefficient along every component of $(\pi_m^*\widetilde B)_{\mathrm{red}}$.
\end{lemma}
\begin{proof}
By \ref{hyp:boundary-blowups}, the reduced divisor $(\pi_m^* \widetilde B)_{\mathrm{red}}$ is SNC and the standard blow-up formulas give
\begin{equation}\label{eq:crepant-pullback}
    K_{X_m} + (\pi_m^*\widetilde B)_{\mathrm{red}} = \pi_m^*(K_{\widetilde X} + \widetilde B).
\end{equation}
In addition, \ref{hyp:canonical-models} assumes $\Exc(\mu_m) \subseteq (\pi_m^*\widetilde B)_{\mathrm{red}}$, so 
\begin{equation}\label{eq:upper-divisor-gap}
    H_m := (f \circ \pi_m)^*(K_X + B) - \mu_m^*K_{Z_m} = \sum_{C \subset (\pi_m^*\widetilde B)_{\mathrm{red}}} \bigl(A_{Z_m}(C) - A_{X,B}(C)\bigr)C,
\end{equation}
The pushforward $(f \circ \pi_m)_*H_m$ is supported on $B$. On the strict transform $C$ of each component of $B$, we have $\ord_C(H_m) = A_{Z_m}(C) \geq 0$ by log canonicity. Thus, $(f \circ \pi_m)_*H_m$ is effective. For every curve $C$ contracted by $f \circ \pi_m$, we have $(-H_m) \cdot C = \mu_m^*K_{Z_m} \cdot C \geq 0$. The negativity lemma \cite[Lemma~3.39(1)]{KM} gives $H_m \geq 0$, proving the second inequality in \eqref{eq:divisor-squeeze}. For the first inequality, note that log canonicity of $(X,B)$ gives
\[
    \ord_S(H_m) = 1 - A_{X,B}(S) \leq 1 \leq \varepsilon_m \ord_S(\pi_m^*G).
\]
for each component $S$ of $(\pi_m^*\widetilde B)_{\mathrm{red}}$ mapped to a curve by $\mu_m$, 
Thus $\mu_{m*}(\varepsilon_m \pi_m^*G - H_m)$ is effective. Since $-G$ is $f$-ample and $K_X + B$ is ample, $f^*(K_X + B) - \varepsilon_m G$ is nef for all sufficiently large $m$ by \cite[Proposition~1.45]{KM}. Hence, $H_m - \varepsilon_m \pi_m^*G = \pi_m^*(f^*(K_X + B) - \varepsilon_m G) - \mu_m^*K_{Z_m}$ is $\mu_m$-nef. The negativity lemma gives
\begin{equation}\label{min:divisors}
    H_m \leq \varepsilon_m \pi_m^*G.
\end{equation}
By the definition of $\Gamma_m$, the first inequality follows from
\[
    \mu_m^*K_{Z_m} - \pi_m^*(K_{\widetilde X} + \Gamma_m) = (\varepsilon_m + 1/m)\pi_m^*G - H_m \geq \frac{1}{m}\pi_m^*G
\]
\end{proof}

Since $B$ is disjoint from $\operatorname{Sing}(X)$, we identify a neighborhood of $B$ in $X_{\mathrm{reg}}$ with its inverse image under $f$. For $p \in B$, choose coordinates $x = (x_1,x_2)$ near $p$ in which $B = \{x_1\cdots x_l = 0\}$, where $l \in \{1,2\}$. In these coordinates, $\omega_\infty$ is comparable to
\begin{equation}\label{eq:poincare-model}
    \omega_{B,\mathrm{loc}} := \sum_{j = 1}^l \frac{\sqrt{-1}\,dx_j \wedge d\bar x_j}{|x_j|^2(- \log|x_j|^2)^2} + \sum_{j = l + 1}^2 \sqrt{-1}\,dx_j \wedge d\bar x_j.
\end{equation}
Fix a smooth Hermitian metric on the $\Q$-line bundle $K_X$ and let $\Omega$ be the induced volume form on $X_{\mathrm{reg}}$. At each klt singular point of $X$, the lift of $\Omega$ extends to a smooth positive volume form on a uniformizing chart. On $U$, using these lifts at the quotient points, we define the normalized potential $\varphi_\infty$ of $\omega_\infty$ by
\[
    \varphi_\infty := \log\frac{\omega_\infty^2}{\Omega} + \log\|\sigma_B\|^2,
\]
so that $\varphi_\infty$ solves the Monge--Amp\`ere equation
\begin{equation}\label{eq:cusp-ke-volume}
    \omega_\infty^2 = e^{\varphi_\infty}\frac{\Omega}{\|\sigma_B\|^2}.
\end{equation}
By taking determinants in the comparison with \eqref{eq:poincare-model} and applying Lemma~\ref{lem:section-norms} to $B$, we obtain the estimate
\[
    \left|\varphi_\infty + 2\sum_{j = 1}^l \log(- \log|x_j|^2)\right| \leq C,
\]
which shows that $\varphi_\infty \to -\infty$ along $B$.

To compute the pullback of $\omega_\infty$, fix $q \in (f \circ \pi_m)^{-1}(p)$ and choose blow-up coordinates $z = (z_1,z_2)$ near $q$ such that $(\pi_m^*B)_{\mathrm{red}} = \{z_1\cdots z_k = 0\}$, where $k \in \{1,2\}$. Let $C_j = \{z_j = 0\}$ be  the components through $q$. In these charts $x_i \circ \pi_m$ denotes the pullback of $x_i$ under the identification by $f$. We show that $((f \circ \pi_m)^*\omega_\infty)^2$ is comparable to
\begin{equation}\label{eq:pullback-cusp-volume}
    \frac{\prod_{j = 1}^k |z_j|^{-2}}{\prod_{i = 1}^l\bigl(- \log|x_i \circ \pi_m|^2\bigr)^2}\bigwedge_{j = 1}^2(\sqrt{-1}\,dz_j \wedge d\bar z_j),
\end{equation}
with comparison constants depending on $m$ and the chart. We consider the following three cases.
\begin{enumerate}
    \item Both $p$ and $q$ are crossings. Then $(k,l) = (2,2)$ and the blow-up charts give
    \begin{equation}\label{eq:monomial-crossing}
        \begin{aligned}
        x_1 \circ \pi_m & = z_1^az_2^b, \\
        x_2 \circ \pi_m & = z_1^cz_2^d.
        \end{aligned}
    \end{equation}
    \item $p$ is a crossing but $q$ lies on only one boundary component over $p$. Then $(k,l) = (1,2)$ and we translate (and shrink if needed) a blow-up chart centered at $(0,w)$ to obtain
    \begin{equation}\label{eq:monomial-single-component}
        \begin{aligned}
        x_1 \circ \pi_m & = z_1^a(w + z_2)^b, \\
        x_2 \circ \pi_m & = z_1^c(w + z_2)^d,
        \end{aligned}
    \end{equation}
    where $w \ne 0$ and $|z_2| < |w|/2$.
    \item $p$ lies on only one component of $B$. Then $(k,l) = (1,1)$. Since every blow-up center over $B$ maps to a crossing of $B$, the map $\pi_m$ is locally an isomorphism near $q$. We choose coordinates so that
    \begin{equation}\label{eq:monomial-smooth}
        \begin{aligned}
        x_1 \circ \pi_m & = z_1, \\
        x_2 \circ \pi_m & = z_2.
        \end{aligned}
    \end{equation}
\end{enumerate}
In Cases 1 and 2, $a,b,c,d$ are nonnegative integers and $ad - bc = \pm 1$. \textcolor{black}{Differentiating $\pi_m$ in coordinates gives
\begin{equation}\label{eq:local-jacobian}
    J_{\pi_m} := \det\left(\frac{\partial(x_i \circ \pi_m)}{\partial z_j}\right) = \mathfrak u(z)\prod_{j = 1}^k z_j^{\ord_{C_j}(\pi_m^*B) - 1},
\end{equation}
where $\mathfrak u$ is holomorphic and nowhere zero. In all three charts $ad - bc = \pm 1$. We therefore deduce that 
\begin{equation}\label{eq:jacobian-boundary-ratio}
    \frac{|J_{\pi_m}|^2}{\prod_{i = 1}^l |x_i \circ \pi_m|^2} = \begin{cases} (|z_1|^2|z_2|^2)^{-1}, & (k,l) = (2,2), \\ (|z_1|^2|w + z_2|^2)^{-1}, & (k,l) = (1,2), \\ |z_1|^{-2}, & (k,l) = (1,1). \end{cases}
\end{equation}
Shrink the charts so that $|x_i| < e^{-1}$ for $i \leq l$ and $|z_j| < 1$ for $j \leq k$. Each $-\log|x_i \circ \pi_m|^2$ is then a nonnegative linear combination of $-\log|z_j|^2$, up to the bounded term $\log|w + z_2|^2$ in the translated chart, so for $1 \leq i \leq l$,
\begin{equation}\label{eq:boundary-log-control}
    1 \leq - \log|x_i \circ \pi_m|^2 \leq C_m\left(1 - \sum_{j = 1}^k \log|z_j|^2\right).
\end{equation}
Since $l \leq 2$, squaring and multiplying gives
\[
    1 \leq \prod_{i = 1}^l\bigl(- \log|x_i \circ \pi_m|^2\bigr)^2 \leq C_m\left(1 - \sum_{j = 1}^k \log|z_j|^2\right)^4.
\]
Substituting \eqref{eq:jacobian-boundary-ratio} into the pullback of \eqref{eq:poincare-model} gives \eqref{eq:pullback-cusp-volume} for $((f \circ \pi_m)^*\omega_\infty)^2$.}

Now, we write down the K\"ahler--Einstein equations for the metrics $\pi_m^*\omega_{\Gamma_m}$ and $\omega_m$ from \eqref{eq:volume-form-squeeze}. For fixed $m$, set $U_m = X_m \setminus (\pi_m^*\widetilde B)_{\mathrm{red}}$ and write $(\pi_m^*\widetilde B)_{\mathrm{red}} = \sum_j C_j$. Recall that  $\Gamma_m = f^*(K_X + B) - K_{\widetilde X} - (\varepsilon_m + 1/m)G$ in Lemma~\ref{lem:divisor-squeeze}. To express $(\pi_m^*\omega_{\Gamma_m})^2$ and $\omega_m^2$ using a common orbifold volume form on $X_m$, define $\widetilde\Omega := \|\sigma_{f^*K_X - K_{\widetilde X}}\|^2 f^*\Omega$ away from $E$. By the choice of $\Omega$, the section norm cancels the discrepancy factors in $f^*\Omega$, so $\widetilde\Omega$ extends to a smooth positive orbifold volume form on $\widetilde X$. Then, define $\Omega_{0,m}$ on $U_m$ by
\begin{equation}\label{eq:common-volume}
    \begin{aligned}
        \Omega_{0,m} & := \|\sigma_{\pi_m^*(K_{\widetilde X} + \Gamma_m) - K_{X_m}}\|^2 \pi_m^*\left(\frac{\widetilde\Omega}{\|\sigma_{\Gamma_m}\|^2}\right) \\
        & = \|\sigma_{(\pi_m^*\widetilde B)_{\mathrm{red}}}\|^2 \pi_m^*\left(\frac{\widetilde\Omega}{\|\sigma_{\widetilde B}\|^2}\right),
    \end{aligned}
\end{equation}
where the section norms are defined as in \eqref{eq:divisor-section-norm}. The second equality follows from \eqref{eq:pullback-metric-calibration} and the identity
\[
    \pi_m^*(K_{\widetilde X} + \Gamma_m) - K_{X_m} = (\pi_m^*\widetilde B)_{\mathrm{red}} + \pi_m^*(\Gamma_m - \widetilde B),
\]
obtained from \eqref{eq:crepant-pullback}. In addition, $\Omega_{0,m}$ extends smoothly and strictly positively across $(\pi_m^*\widetilde B)_{\mathrm{red}}$. Indeed, in a boundary chart $(z_1,z_2)$, the powers of $|z_j|$ in $\|\sigma_{(\pi_m^*\widetilde B)_{\mathrm{red}}}\|^2$ and $\pi_m^*(\widetilde\Omega/\|\sigma_{\widetilde B}\|^2)$ cancel, including at crossings. At each point over $\Sigma_{\mathrm{klt}}$, $\pi_m$ is an isomorphism and the lift of $\Omega_{0,m}$ to a uniformizing chart is smooth and positive. 

Writing $B = \sum_j B_j$, we have
\[
    \Gamma_m = \sum_j \left(1 - \varepsilon_m - \frac{1}{m}\right) B_j + \sum_i \left(1 - A_{X,B}(E_i) - n a_i \left(\varepsilon_m + \frac{1}{m}\right)\right) E_i.
\]
For all sufficiently large $m$, these coefficients lie in $(0,1)$. Since $\widetilde B = E + B$ has simple normal crossings in the smooth locus of $\widetilde X$ and each singular point of $\widetilde X$ is klt and lies outside $\operatorname{Supp}\Gamma_m$, the pair $(\widetilde X,\Gamma_m)$ is klt. Furthermore, since $-G$ is $f$-ample and $K_X + B$ is ample, \cite[Proposition~1.45]{KM} shows that $K_{\widetilde X} + \Gamma_m$ is ample for all sufficiently large $m$.  Denote by $\omega_{\Gamma_m}$ its unique canonical K\"ahler--Einstein current. It has bounded local potentials and restricts to a smooth K\"ahler metric away from $\widetilde B \cup \operatorname{Sing}(\widetilde X)$ by \cite[Theorem~7.12]{EGZ}. At each klt singular point of $\widetilde X$, the lift of $\omega_{\Gamma_m}$ extends to a smooth K\"ahler metric on a uniformizing ball by \cite{CKNS} and the Bedford--Taylor comparison principle. Let $\varphi_{\Gamma_m}$ be the bounded potential of $\omega_{\Gamma_m}$ normalized by
\[
    \omega_{\Gamma_m}^2 = e^{\varphi_{\Gamma_m}}\frac{\widetilde\Omega}{\|\sigma_{\Gamma_m}\|^2}.
\]
By \eqref{eq:common-volume}, \eqref{eq:crepant-pullback}, and the choice of section norms in \eqref{eq:pullback-metric-calibration}, its pulled-back equation on $U_m$ is
\begin{equation}
    (\pi_m^*\omega_{\Gamma_m})^2 = e^{\varphi_{\Gamma_m} \circ \pi_m}\frac{\Omega_{0,m}}{\|\sigma_{\pi_m^*(K_{\widetilde X} + \Gamma_m) - K_{X_m}}\|^2}.
\end{equation}
Also, denote by $\varphi_m$ the potential normalized on $U_m$ by
\begin{equation}\label{eq:model-ke-volume}
    \omega_m^2 = e^{\varphi_m}\frac{\Omega_{0,m}}{\|\sigma_{\mu_m^*K_{Z_m} - K_{X_m}}\|^2}.
\end{equation}
Let $h$ be the Hermitian metric on $\mathcal O_{X_m}(\mu_m^*K_{Z_m} - K_{X_m})$ induced by the component metrics in \eqref{eq:divisor-section-norm}. The smooth closed orbifold form
\[
    \theta_m := -\Ric(\Omega_{0,m}) + \Theta(h)
\]
represents $2\pi c_1(\mu_m^*K_{Z_m})$. Taking $dd^c$ of the logarithm of \eqref{eq:model-ke-volume} and using $\Ric(\omega_m) = -\omega_m$ gives $\omega_m = \theta_m + dd^c\varphi_m$ on $U_m$. The potential $\varphi_m$ extends to a global $\theta_m$-plurisubharmonic potential of $\mu_m^*\omega_{Z_m}$ on $X_m$ \cite{BG}. In particular, $\varphi_m$ is bounded above by compactness.

\begin{lemma}\label{lem:potential-lower-bound}
Assume \ref{hyp:boundary-blowups} and \ref{hyp:canonical-models}, and set $E_m := (\Exc(\mu_m))_{\mathrm{red}}$. Fix $m$ and $a > 0$. Then there exists $C_{m,a} > 0$ such that
\begin{equation}\label{eq:exceptional-potential-lower-bound}
    \varphi_m \geq a\log\|\sigma_{E_m}\|^2 - C_{m,a}
\end{equation}
holds on $X_m \setminus E_m$. Since $\pi_m^*\widetilde B - E_m$ is effective, we obtain
\begin{equation}\label{eq:boundary-potential-lower-bound}
    \varphi_m \geq a\log\|\sigma_{\pi_m^*\widetilde B}\|^2 - C_{m,a}
\end{equation}
on $U_m$.
\end{lemma}
\begin{proof}
Hypothesis \ref{hyp:canonical-models} ensures that $Z_m$ is a normal stable surface. When $Z_m$ is klt, its canonical potential is bounded, so \eqref{eq:exceptional-potential-lower-bound} is automatic. To obtain the same bound in the presence of non-klt points, we apply the log--log estimate of \cite[Proposition~1]{DNGGcorr} to reduced Cartier divisors whose supports intersect precisely in the non-klt locus. Otherwise, let $p_1,\ldots,p_r$ be the non-klt points of $Z_m$ and embed $Z_m$ by $\lvert kK_{Z_m}\rvert$ for a sufficiently divisible $k > 0$. Consider the linear system consisting of the divisors $Z_m \cap \{Q = 0\}$ where $Q$ ranges over all homogeneous polynomials of degree $r$ satisfying $Q(p_1) = \cdots = Q(p_r) = 0$ and $Q|_{Z_m} \not\equiv 0$. Its base locus is exactly $\{p_1,\ldots,p_r\} \subset \Sing(Z_m)$, so Bertini's theorem implies that a general member of this linear system is smooth on $(Z_m)_{\mathrm{reg}}$. As $\Sing(Z_m)$ is finite, every irreducible component meets $(Z_m)_{\mathrm{reg}}$, where the general member is smooth, and hence has multiplicity one, so the divisor is reduced. Choose a basis $s_1,\ldots,s_N$ for the space of sections defining the linear system with each $s_j$ general. Rescale the Hermitian metric so that $\|s_j\|^2 \leq e^{-1}$ for every $j$. Choose a smooth Hermitian metric $h_{Z_m}$ on $\mathcal O_{Z_m}(kK_{Z_m})$ and write $\varphi_{Z_m}$ for the potential of $\omega_{Z_m}$ with respect to this metric, so that
\[
    \omega_{Z_m} = \frac{1}{k}\Theta(h_{Z_m}) + dd^c \varphi_{Z_m}.
\]
The divisors $(s_j = 0)$ are reduced, and each contains the non-klt locus $\{p_1,\ldots,p_r\}$ of $Z_m$ because this locus is the common zero set of the sections $s_j$. Hence, \cite[Proposition~1]{DNGGcorr} gives
\begin{equation}\label{eq:canonical-potential-loglog-bound}
    \varphi_{Z_m} \geq -A\log\bigl(-\log\|s_j\|^2\bigr) - C_{m,j}.
\end{equation}
for some $A > 0$ and constants $C_{m,j}$ on $Z_m$. Let $h_m$ be the smooth Hermitian metric on $\mu_m^*\mathcal O_{Z_m}(kK_{Z_m})$ of curvature $k\theta_m$ used to define $\varphi_m$. The potentials $\varphi_{Z_m} \circ \mu_m$ and $\varphi_m$ describe the same pulled-back current with respect to $\mu_m^*h_{Z_m}$ and $h_m$ respectively, so
\[
    \varphi_m = \varphi_{Z_m} \circ \mu_m + \frac{1}{k}\log\frac{h_m}{\mu_m^*h_{Z_m}} + c_m
\]
for an additive normalization constant $c_m$. Because $h_m/\mu_m^*h_{Z_m}$ is positive and continuous on the compact surface $X_m$, its logarithm is bounded. Pulling back \eqref{eq:canonical-potential-loglog-bound} and using the fact that for any $b > 0$, $A\log t - bt$ is bounded above on $[1, \infty)$, we deduce $\varphi_m \geq b\log\|\mu_m^*s_j\|^2 - C_{m,b}$ for every $j$. So,
\[
    \varphi_m \geq b\log\left(\max_j \|\mu_m^*s_j\|^2\right) - C_{m,b}
\]
on $X_m \setminus E_m$. In a local chart $W$, let $g$ and $f_j$ represent $\sigma _{E_{m}}$ and $\mu _{m}^{*}s_{j}$. Since the common zero set of the pullback sections is $\mu_m^{-1}(\{p_1,\ldots,p_r\}) \subseteq E_m$, $g$ vanishes wherever all the $f_j$ vanish. By the local Nullstellensatz,
\[
    g^{N_W} = \sum_j a_j f_j
\]
for some positive integer $N_W$ and holomorphic functions $a_j$ on $W$. Cover $X_m$ by finitely many charts and set $M := \max_W N_W$. Multiplying each identity by $g^{M - N_W}$ expresses $g^M$ as a linear combination of the $f_j$ whose coefficients remain bounded after shrinking $W$. By taking norms and using the largest constant over this finite cover, we get the inequality
\[
    \|\sigma_{E_m}\|^{2M} \leq C_m \max_j \|\mu_m^*s_j\|^2
\]
on $X_m$. Then, the lower bound for $\varphi_m$ with $b = a/M$ proves \eqref{eq:exceptional-potential-lower-bound}.
\end{proof}

\begin{proof}[Proof of Proposition~\ref{prop:volume-squeeze}]
Assume \ref{hyp:discrepancy-decay} and that $m$ is sufficiently large. For $(\pi_m^*\omega_{\Gamma_m})^2 \leq \omega_m^2$, consider
\begin{equation}\label{eq:lower-divisor-gap}
    F_m := \mu_m^*K_{Z_m} - \pi_m^*(K_{\widetilde X} + \Gamma_m).
\end{equation}
Using the same component metrics and divisor norms in \eqref{eq:divisor-section-norm}, we have
\begin{equation}\label{eq:divisor-norm-ratio}
    \frac{\|\sigma_{\mu_m^*K_{Z_m} - K_{X_m}}\|^2}{\|\sigma_{\pi_m^*(K_{\widetilde X} + \Gamma_m) - K_{X_m}}\|^2} = \|\sigma_{F_m}\|^2.
\end{equation}
Combining \eqref{eq:divisor-norm-ratio} with the Monge--Amp\`ere equations gives
\[
    \log\frac{(\pi_m^*\omega_{\Gamma_m})^2}{\omega_m^2} = \varphi_{\Gamma_m} \circ \pi_m + \log\|\sigma_{F_m}\|^2 - \varphi_m.
\]
The proof of Lemma~\ref{lem:divisor-squeeze} gives $F_m \geq m^{-1}\pi_m^*G \geq m^{-1}\pi_m^*\widetilde B$. Hence $F_m - m^{-1}\pi_m^*\widetilde B$ is effective, so the norm of its canonical section is bounded above on $X_m$. By \eqref{eq:divisor-section-norm},
\[
    \log\|\sigma_{F_m}\|^2 \leq \frac{1}{m}\log\|\sigma_{\pi_m^*\widetilde B}\|^2 + C_m
\]
on $U_m$. The boundedness of the potential $\varphi_{\Gamma_m}$ and Lemma~\ref{lem:potential-lower-bound} with $a = 1/(2m)$ yield
\[
    \log\frac{(\pi_m^*\omega_{\Gamma_m})^2}{\omega_m^2} \leq \frac1{2m}\log\|\sigma_{\pi_m^*\widetilde B}\|^2 + C_m \longrightarrow -\infty
\]
along $(\pi_m^*\widetilde B)_{\mathrm{red}}$. Since $X_m$ is compact and the logarithmic volume ratio tends to $-\infty$ along $X_m \setminus U_m$, it attains the global maximum at some $q_m \in U_m$. Since the complex Hessian at $q_m$ is negative semidefinite, the K\"ahler--Einstein equations yield
\[
    \left.dd^c\log\frac{(\pi_m^*\omega_{\Gamma_m})^2}{\omega_m^2}\right|_{q_m} = \left.\bigl(\pi_m^*\omega_{\Gamma_m} - \omega_m\bigr)\right|_{q_m} \leq 0.
\]
When $q_m$ is a klt singularity, we carry out this computation on a local uniformizing chart at a preimage of $q_m$, where the lifted volume ratio attains its maximum. Consequently, $\pi_m^*\omega_{\Gamma_m} \leq \omega_m$ at $q_m$, meaning the eigenvalues $\lambda_1(q_m)$ and $\lambda_2(q_m)$ of $\pi_m^*\omega_{\Gamma_m}$ with respect to $\omega_m$ are no greater than $1$. Therefore, for every $x \in U_m$ we have
\[
    \left.\frac{(\pi_m^*\omega_{\Gamma_m})^2}{\omega_m^2}\right|_x \leq \left.\frac{(\pi_m^*\omega_{\Gamma_m})^2}{\omega_m^2}\right|_{q_m} = \lambda_1(q_m)\lambda_2(q_m) \leq 1.
\]
For the other inequality, fix $\eta > 0$ and consider
\[
    v_m := \log\frac{\omega_m^2}{((f \circ \pi_m)^*\omega_\infty)^2}.
\]
We first choose the metric on $\mathcal O_{\widetilde X}(G)$ used in the following maximum principle argument. \textcolor{black}{Let $h_0$ be the product metric induced by the component metrics from Section~\ref{sec:preliminaries}. Pick sufficiently small and pairwise disjoint neighborhoods $W_p \subset X \setminus B$ around each $p \in \Sigma_{\mathrm{nklt}}$ and set $V_p := f^{-1}(W_p)$. Because $-G$ is $f$-ample, some multiple $-k_p G$ yields a relative embedding $V_p \hookrightarrow W_p \times \CP^{N_p}$. Pulling back the Fubini--Study metric endows $\mathcal O_{\widetilde X}(-k_p G)|_{V_p}$ with a semipositive Hermitian metric and we take $h_p$ to be the $k_p$-th root of its dual. Fixing smooth cutoffs $\chi_p$ supported in $V_p$ that equal one near $f^{-1}(p)$, we define
\[
    h_G := h_0 \exp\left(\sum_{p \in \Sigma_{\mathrm{nklt}}} \chi_p \log\frac{h_p}{h_0}\right),
\]
extending each summand by zero outside $V_p$. If $\sigma_G$ denotes the canonical section of $\mathcal O_{\widetilde X}(G)$, we may rescale $h_G$ by a positive constant—which leaves its curvature unchanged—so that $\|\sigma_G\|_{h_G}^2 \leq 1$. Near $B$, smoothness of $h_G$ together with \eqref{eq:poincare-model} gives
\begin{equation}\label{eq:cusp-metric-lower-bound}
    \Theta(h_G) \leq C''\sqrt{-1}\sum_{j = 1}^2 dx_j \wedge d\bar x_j \leq C'\omega_{B,\mathrm{loc}} \leq C f^*\omega_\infty
\end{equation}
away from $B$ for constants $C, C', C'' > 0$ after shrinking the boundary charts. Near $E$, our construction ensures $\Theta(h_G) \leq 0$.} On the remaining compact set, $f^*\omega_\infty$ is smooth and positive, with the comparison understood in uniformizing charts at the klt singular points. Hence, for some $C > 0$,
\begin{equation}\label{eq:boundary-curvature-bound}
    \Theta(h_G) \leq C f^*\omega_\infty
\end{equation}
on $f^{-1}(U)$. Fix $\eta > 0$. Near $(\pi_m^*B)_{\mathrm{red}}$, use the boundary coordinates from \eqref{eq:pullback-cusp-volume}. Thus $B = \{x_1 \cdots x_l = 0\}$ locally on $X$, and the components of $(\pi_m^*B)_{\mathrm{red}}$ meeting the chosen chart on $X_m$ are $C_j = \{z_j = 0\}$ for $1 \leq j \leq k$. As before, we identify the $x_i$ with their pullbacks by $f$. The upper bound for $\varphi_m$, \eqref{eq:model-ke-volume}, \eqref{eq:local-section-norm}, and \eqref{eq:pullback-cusp-volume} give
\[
    e^{v_m} \leq C_m \prod_{j = 1}^k |z_j|^{2A_{Z_m}(C_j)} \prod_{i = 1}^l \bigl(-\log|x_i \circ \pi_m|^2\bigr)^2 \leq C_m\left(1 - \sum_{j = 1}^k \log|z_j|^2\right)^4.
\]
The last inequality follows from log canonicity, \eqref{eq:boundary-log-control}, and $l \leq 2$. Since $G = B$ near $B$, the section $\pi_m^*\sigma_G$ vanishes to order $\ord_{C_j}(\pi_m^*B) \geq 1$ along each $C_j$. Applying \eqref{eq:local-section-norm} with the smooth metric $\pi_m^*h_G$ gives
\[
    v_m + \eta\log\|\pi_m^*\sigma_G\|_{\pi_m^*h_G}^2 \leq \eta\sum_{j = 1}^k \log|z_j|^2 + 4\log\left(1 - \sum_{j = 1}^k \log|z_j|^2\right) + C_{m,\eta} \longrightarrow -\infty
\]
as a point of $U_m$ approaches $(\pi_m^*B)_{\mathrm{red}}$. It remains to estimate $v_m$ near $(\pi_m^*E)_{\mathrm{red}}$. By bounded geometry in quasi-coordinates near $\Sigma_{\mathrm{nklt}}$ and the isomorphism $(f \circ \pi_m)|_{U_m} \colon U_m \to U$, there are constants $r > 0$ and $C > 0$ such that each $z \in U_m$ sufficiently close to $(\pi_m^*E)_{\mathrm{red}}$ admits a quasi-coordinate map $\Phi \colon \mathbb B_{2r} \to U_m$ with $\Phi(0) = z$ and
\[
    \Phi^*\bigl((f \circ \pi_m)^*\omega_\infty\bigr) \geq C\sqrt{-1}\sum_{j = 1}^2 dw_j \wedge d\bar w_j.
\]
\textcolor{black}{Let $\omega_{\mathbb B_r}$ be the complete K\"ahler--Einstein metric on $\mathbb B_r \subset \C^2$ normalized by $\Ric(\omega_{\mathbb B_r}) = -\omega_{\mathbb B_r}$. Because the volume density of $\Phi^*\omega_m$ is bounded on $\overline{\mathbb B_r}$ while the volume density of $\omega_{\mathbb B_r}$ blows up along $\partial\mathbb B_r$, the ratio $(\Phi^*\omega_m)^2 / \omega_{\mathbb B_r}^2$ attains an interior maximum on $\mathbb B_r$. At the maximum point, the K\"ahler--Einstein equations imply $\Phi^*\omega_m \leq \omega_{\mathbb B_r}$ and hence $(\Phi^*\omega_m)^2 \leq \omega_{\mathbb B_r}^2$ throughout $\mathbb B_r$.} Evaluating at the origin and using the lower bound for $\Phi^*((f \circ \pi_m)^*\omega_\infty)$, we obtain the estimate:
\[
    e^{v_m(z)} = \left.\frac{(\Phi^*\omega_m)^2}{\bigl(\Phi^*((f \circ \pi_m)^*\omega_\infty)\bigr)^2}\right|_{0} \leq \frac{\omega_{\mathbb B_r}^2(0)}{C^2}.
\]
Since $r$ and $C$ are independent of $z$, this gives a uniform upper bound for $v_m$ near $(\pi_m^*E)_{\mathrm{red}}$. Since $G \geq E$, the section $\pi_m^*\sigma_G$ vanishes along every component of $(\pi_m^*E)_{\mathrm{red}}$. Hence,
\[
    v_m + \eta\log\|\pi_m^*\sigma_G\|_{\pi_m^*h_G}^2 \longrightarrow -\infty
\]
as a point of $U_m$ approaches $(\pi_m^*E)_{\mathrm{red}}$. Consequently, by the boundary estimates, the function $v_m + \eta\log\|\pi_m^*\sigma_G\|_{\pi_m^*h_G}^2$ attains a global maximum at some $q_{m,\eta} \in U_m$. At this point, its complex Hessian is nonpositive, so
\[
    dd^c\left(v_m + \eta\log\|\pi_m^*\sigma_G\|_{\pi_m^*h_G}^2\right) = \omega_m - (f \circ \pi_m)^*\omega_\infty - \eta\pi_m^*\Theta(h_G) \leq 0.
\]
If $q_{m,\eta}$ is a klt singular point, this calculation is performed in a uniformizing chart. Applying \eqref{eq:boundary-curvature-bound} gives 
\[
    \omega_m \leq (1 + \eta C)(f \circ \pi_m)^*\omega_\infty
\]
at $q_{m,\eta}$, which implies
\[
    v_m(q_{m,\eta}) \leq 2\log(1 + \eta C).
\]
By maximality and the normalization $\|\sigma_G\|_{h_G}^2 \leq 1$, every $z \in U_m$ satisfies
\[
    v_m(z) + \eta\log\|(\pi_m^*\sigma_G)(z)\|_{\pi_m^*h_G}^2 \leq v_m(q_{m,\eta}) \leq 2\log(1 + \eta C).
\]
Since $\pi_m^*\sigma_G$ is nonzero on $U_m$, letting $\eta \downarrow 0$ with $z$ fixed gives $v_m(z) \leq 0$, proving the upper volume inequality.
\end{proof}

\section{Bounds for the pulled-back canonical metric near the boundary}
\label{sec:local-estimates}

Fix $m$ and let $\Sigma_m$ denote the non-klt locus of $Z_m$. Our goal is to bound $\omega_m = \mu_m^*\omega_{Z_m}$ from above in coordinates adapted to $(\pi_m^*\widetilde B)_{\mathrm{red}}$. By \ref{hyp:canonical-models}, $Z_m$ is a normal projective log canonical surface with ample canonical divisor. As in the discussion of $(X,B)$ in the introduction, we apply Kobayashi's results to the pair $(Z_m,0)$ to obtain a complete K\"ahler--Einstein orbifold metric $\omega_m^{\mathrm K}$ on $Z_m \setminus \Sigma_m$ and the local uniformizations at the singular points of $Z_m$ \cite[\S3.0, Theorem~1(ii), Theorem~3.1, and \S\S3.2.2--3.2.3]{Kob90}. With the normalization $\Ric(\omega_m^{\mathrm K}) = -\omega_m^{\mathrm K}$, his volume formula gives
\[
    \int_{(Z_m)_{\mathrm{reg}}} \left(\frac{\omega_m^{\mathrm K}}{2\pi}\right)^2 = K_{Z_m}^2.
\]
By the Einstein equation and the volume identity above, \cite[Theorem~A]{BG} identifies $\omega_m^{\mathrm K}$ with $\omega_{Z_m}$ on $(Z_m)_{\mathrm{reg}}$ in our normalization. At both klt and non-klt singularities, the corresponding local models give upper bounds for $\omega_{Z_m}$ and its pullback $\mu_m^*\omega_{Z_m}$. In Section~\ref{sec:smooth-convergence}, we use the bound for the pullback to estimate $\tr_{(f \circ \pi_m)^*\omega_\infty}\omega_m$ near the boundary.

For each singular point $p \in Z_m$, the local uniformization gives an open neighborhood $V_{m,p}$ of $p$ such that $V_{m,p} \setminus \{p\}$ is biholomorphic to $\Omega'/G_{m,p}$. Here, $\Omega'$ is a domain in $\Omega = \mathbb B^2$ or $\Omega = \mathbb H \times \mathbb H$, and $G_{m,p}$ is a discrete group of holomorphic isometries of $\Omega$ that preserves $\Omega'$ and acts freely and properly discontinuously on it.
\begin{enumerate}
    \item At a klt singularity of type~\textup{(1)}$^*$, the whole neighborhood $V_{m,p}$ is biholomorphic to $\mathbb B^2/G_{m,p}$, where $G_{m,p} \subset U(2)$ is finite and $p$ is the image of the origin. The group acts freely on $\Omega' = \mathbb B^2 \setminus \{0\}$. The lift of $\omega_{Z_m}$ to $\mathbb B^2$ extends smoothly across the origin and is positive there.
    \item At a cusp of type~\textup{(2)}, the exceptional divisor of the minimal resolution is either a cycle of smooth rational curves or an irreducible rational curve with one node. Type~\textup{(2)}$^*$ consists of finite quotients of such cusps. In both cases, $\Omega'$ is a cusp domain in $\mathbb H \times \mathbb H$, and $G_{m,p}$ is a discrete subgroup of $\operatorname{Aut}(\mathbb H \times \mathbb H)$ that preserves $\Omega'$ and fixes the boundary point $(\infty,\infty)$.
    \item At a simple elliptic singularity of type~\textup{(3)}, the exceptional divisor of the minimal resolution is a smooth elliptic curve of negative self-intersection. Type~\textup{(3)}$^*$ consists of finite quotients of such singularities. In both cases, $\Omega'$ is a horoball in $\mathbb B^2$, and $G_{m,p}$ is a discrete subgroup of $\operatorname{Aut}(\mathbb B^2)$ that preserves $\Omega'$ and fixes the point of $\partial\mathbb B^2$ at which the horoball is centered.
\end{enumerate}
Let $\rho_{m,p}:\Omega' \to V_{m,p} \setminus \{p\}$ be the quotient covering map. Take $\omega_\Omega$ to be the complex hyperbolic metric on $\mathbb B^2$ when $\Omega = \mathbb B^2$ and the product Poincar\'e metric on $\mathbb H \times \mathbb H$ when $\Omega = \mathbb H \times \mathbb H$, both normalized by $\Ric(\omega_\Omega) = -\omega_\Omega$. Since $G_{m,p}$ preserves $\omega_\Omega$, its restriction to $\Omega'$ descends to a unique K\"ahler metric $\omega_{\mathrm{mod},m,p}$ on $V_{m,p} \setminus \{p\}$ satisfying
\[
    \rho_{m,p}^*\omega_{\mathrm{mod},m,p} = \omega_\Omega|_{\Omega'}.
\]
If $p \in \Sigma_m$, Kobayashi compares $\omega_{Z_m}$ with $\omega_{\mathrm{mod},m,p}$ on a sufficiently small punctured neighborhood of $p$ \cite[\S3.2.2, pp.~356--357]{Kob90}. If $p \not \in \Sigma_m$, the lift of $\omega_{Z_m}$ is smooth and positive at the origin, so it is comparable with the complex hyperbolic metric on a sufficiently small ball. These bounds descend to the punctured quotient neighborhood. Thus, in either case, there is a constant $C_{m,p} \geq 1$ such that
\begin{equation}\label{eq:singular-model-comparison}
    C_{m,p}^{-1}\omega_{\mathrm{mod},m,p} \leq \omega_{Z_m} \leq C_{m,p}\omega_{\mathrm{mod},m,p}
\end{equation}
on $V_{m,p} \setminus \{p\}$ after shrinking $V_{m,p}$.

Next, we combine the following form of Royden's theorem with \eqref{eq:singular-model-comparison} to bound $\omega_m$ from above in terms of the complete product Poincar\'e metric on a punctured boundary chart.

\begin{lemma}[Royden {\cite[Theorem~2, p.~557]{Royden}}]\label{lem:royden}
Let $(M,\omega_M)$ be a complete K\"ahler manifold whose Riemannian sectional curvature is bounded below and whose holomorphic sectional curvature is bounded below by $\kappa \leq 0$. Let $(N,\omega_N)$ be a K\"ahler manifold whose holomorphic sectional curvature is bounded above by $K < 0$. Then every holomorphic map $f:M \to N$ satisfies
\[
    f^*\omega_N \leq \frac{\kappa}{K}\omega_M.
\]
\end{lemma}

Fix $q \in (\pi_m^*\widetilde B)_{\mathrm{red}}$ and put $p := \mu_m(q)$. Choose a sufficiently small boundary polydisc $W = \D_r^2$ centered at $q$ with coordinates $(z_1,z_2)$ and $0 < r < 1$ such that
\[
    (\pi_m^*\widetilde B)_{\mathrm{red}} \cap W = \{z_1\cdots z_k = 0\}
\]
Here, $\D_r := \{z \in \C : |z| < r\}$ and $\D_r^* := \D_r \setminus \{0\}$. Put $W' := \D_{r/2}^2$ and
\[
    W^\circ := W \setminus (\pi_m^*\widetilde B)_{\mathrm{red}}
    = (\D_r^*)^k \times \D_r^{2-k}.
\]
Let $\omega_{P,W}$ denote the complete product Poincar\'e metric on $W^\circ$ normalized by $\Ric(\omega_{P,W}) = -\omega_{P,W}$. Explicitly,
\begin{equation}\label{eq:complete-Poincare-metric-W}
    \omega_{P,W}
    = 2\sum_{j = 1}^k
    \frac{\sqrt{-1}\,dz_j \wedge d\bar z_j}
    {|z_j|^2\bigl(\log(r^2/|z_j|^2)\bigr)^2}
    + 2\sum_{j = k + 1}^2
    \frac{r^2\sqrt{-1}\,dz_j \wedge d\bar z_j}
    {(r^2 - |z_j|^2)^2}.
\end{equation}

If $p$ is singular, choose $W$ sufficiently small that $\mu_m(W) \subset V_{m,p}$. Since $\mu_m^{-1}(p) \subset (\pi_m^*\widetilde B)_{\mathrm{red}}$, the restriction
\[
    \mu_m|_{W^\circ} :
    (W^\circ,\omega_{P,W}) \longrightarrow
    (V_{m,p} \setminus \{p\},\omega_{\mathrm{mod},m,p})
\]
is a well-defined holomorphic map. To apply Lemma~\ref{lem:royden} to $\mu_m|_{W^\circ}$, observe that $\omega_{P,W}$ is complete and locally isometric to the product of two disks of Gaussian curvature $-1$. Let $g_j$ denote the Riemannian metric on the $j$-th factor of $W^\circ$. For any pair of tangent vectors $v = (v_1,v_2)$ and $w = (w_1,w_2)$ orthonormal with respect to $g_{\omega_{P,W}}$, the curvature tensor of the product splits into the curvature tensors $R_1$ and $R_2$ of the two factors. Since each factor has Gaussian curvature $-1$, we obtain
\[
    \sec_{g_{\omega_{P,W}}}(v,w) = \sum_{j=1}^2 g_j(R_j(v_j,w_j)w_j,v_j) = -\sum_{j=1}^2 \left(\|v_j\|_{g_j}^2\|w_j\|_{g_j}^2 - g_j(v_j,w_j)^2\right).
\]
Each term in parentheses is nonnegative by Cauchy--Schwarz and is at most $\|v_j\|_{g_j}^2$ because $\|w_j\|_{g_j} \leq 1$. Since $\sum_{j=1}^2 \|v_j\|_{g_j}^2 = 1$, it follows that $-1 \leq \sec_{g_{\omega_{P,W}}}(v,w) \leq 0$. Its holomorphic sectional curvature in the direction of any nonzero tangent vector $v = (v_1,v_2)$ is
\[
    H(v) = -\frac{\|v_1\|^4 + \|v_2\|^4}{(\|v_1\|^2 + \|v_2\|^2)^2} \in [-1,-1/2].
\]
The normalized complex hyperbolic metric on the ball has constant holomorphic sectional curvature $-2/3$, while the product metric on the bidisk has holomorphic sectional curvature in $[-1,-1/2]$. Since the quotient covering map $\rho_{m,p}$ is a local isometry, the holomorphic sectional curvature of $\omega_{\mathrm{mod},m,p}$ is at most $-1/2$ in both cases. Taking $\kappa = -1$ and $K = -1/2$ in Lemma~\ref{lem:royden} and pulling back the upper bound in \eqref{eq:singular-model-comparison}, we obtain
\begin{equation}\label{eq:singular-schwarz-pick}
    \omega_m = (\mu_m|_{W^\circ})^*\omega_{Z_m}
    \leq C_{m,p}(\mu_m|_{W^\circ})^*\omega_{\mathrm{mod},m,p}
    \leq 2C_{m,p}\omega_{P,W}
\end{equation}
on $W^\circ$. On $W' \cap W^\circ$, we have $\log(r^2/|z_j|^2) \geq \log 4$ for $j \leq k$ and $r^2 - |z_j|^2 \geq 3r^2/4$ for $j > k$. Thus,
\[
    \omega_m \leq 2C_{m,p}\omega_{P,W}
    \leq C_{m,W}\left(
    \sum_{j = 1}^k \frac{\sqrt{-1}\,dz_j \wedge d\bar z_j}{|z_j|^2}
    + \sum_{j = k + 1}^2 \sqrt{-1}\,dz_j \wedge d\bar z_j
    \right).
\]

If $p$ is smooth, choose $W$ so that $\mu_m(W) \subset (Z_m)_{\mathrm{reg}}$. Then $\mu_m^*\omega_{Z_m}$ is smooth on $W$ and is bounded above on $\overline{W'}$ by a constant multiple of the Euclidean metric. Since $|z_j|^{-2} \geq 1$ for $j \leq k$ on $W' \cap W^\circ$, the same upper bound holds in this case. We have therefore proved the following proposition.

\begin{proposition}\label{prop:general-bound}
Assume \ref{hyp:boundary-blowups} and \ref{hyp:canonical-models}. Fix $m$ and $q \in (\pi_m^*\widetilde B)_{\mathrm{red}}$. For every sufficiently small boundary polydisc $W$ centered at $q$ as above, there is a constant $C_{m,W} > 0$ such that
\begin{equation}\label{eq:logbound}
    \omega_m \leq C_{m,W}\left(
    \sum_{j = 1}^k
    \frac{\sqrt{-1}\,dz_j \wedge d\bar z_j}{|z_j|^2}
    + \sum_{j = k + 1}^2
    \sqrt{-1}\,dz_j \wedge d\bar z_j
    \right)
\end{equation}
on $W' \cap W^\circ$.
\end{proposition}

\section{Smooth convergence}
\label{sec:smooth-convergence}
In this section, we prove assertion~\textup{(1)} of Theorem~\ref{thm:main}. Namely, for every compact set $K \Subset U$ and every integer $k \geq 0$,
\begin{equation}\label{eq:metric-smooth-convergence}
    \|\omega_m - (f \circ \pi_m)^*\omega_\infty\|_{C^k((f \circ \pi_m)^{-1}(K),(f \circ \pi_m)^*\omega_\infty)} \longrightarrow 0.
\end{equation}
The norms use the pullback of the fixed background metric $\omega_\infty$ and its covariant derivatives. We recall the following local form of the complex Monge--Amp\`ere Laplacian estimate \cite[p.~99]{Siu}.
\begin{lemma}[Siu--Yau]\label{lem:siu-yau}
Let $g,h$ be K\"ahler metrics in complex dimension $n$, and put
\[
    v := \log\frac{h^n}{g^n}.
\]
Assume that $\Bisec(g) \geq - C$ for some $C \geq 0$. Then
\begin{equation}\label{eq:siu-yau}
    \Delta_h\log\tr_g h \geq \frac{\Delta_g v}{\tr_g h} - C\tr_h g.
\end{equation}
\end{lemma}
To apply the maximum principle argument using the Siu--Yau Laplacian estimate, we first obtain the following upper bound for $\tr_{(f \circ \pi_m)^*\omega_\infty}\omega_m$ near $(\pi_m^*B)_{\mathrm{red}}$. 

\begin{lemma}\label{lem:boundary-trace}
Assume \ref{hyp:boundary-blowups} and \ref{hyp:canonical-models}. Fix $q \in (\pi_m^*B)_{\mathrm{red}}$. In the coordinates $(z_1,z_2)$ used to derive \eqref{eq:pullback-cusp-volume}, choose a sufficiently small boundary polydisc $W = \D_r^2$ centered at $q$, with $0 < r < 1$, such that
\[
    (\pi_m^*B)_{\mathrm{red}} \cap W = \{z_1 \cdots z_k = 0\}
\]
for some $k \in \{1,2\}$ and define $W' := \D_{r/2}^2$. Then, there is a constant $C_{m,W} > 0$ such that
\begin{equation}\label{eq:boundary-trace}
    \tr_{(f \circ \pi_m)^*\omega_\infty}\omega_m \leq C_{m,W}\left(1 - \sum_{j = 1}^k \log|z_j|^2\right)^2
\end{equation}
on $W' \setminus (\pi_m^*B)_{\mathrm{red}}$.
\end{lemma}
\begin{proof}
Put $T := 1 - \sum_{j = 1}^k \log|z_j|^2$. Near $B$, the comparison with the Poincar\'e model in \eqref{eq:poincare-model} gives $\omega_\infty \geq c\omega_{B,\mathrm{loc}}$ on the complement of $B$ for some $c > 0$. After pulling back by $f \circ \pi_m$, we obtain the inequality:
\begin{equation}\label{eq:pullback-poincare-comparison}
    (f \circ \pi_m)^*\omega_\infty \geq c(f \circ \pi_m)^*\omega_{B,\mathrm{loc}}.
\end{equation}
Since $f$ is an isomorphism near $B$, we identify the coordinates $x_i$ with their pullbacks and rewrite the lower bound in the $z$-coordinate. By writing the boundary terms of $\omega_{B,\mathrm{loc}}$ in terms of $dx_i/x_i$ and $d\bar{x}_i/\bar{x}_i$, we see that in the case of \eqref{eq:monomial-crossing},
\[
    \begin{pmatrix} \pi_m^*(dx_1/x_1) \\ \pi_m^*(dx_2/x_2) \end{pmatrix}
    = M \begin{pmatrix} dz_1/z_1 \\ dz_2/z_2 \end{pmatrix}, \quad
    M := \begin{pmatrix} a & b \\ c & d \end{pmatrix}
\]
and $\det M = \pm 1$. Following Definition~\ref{def:comparability}, evaluate both sides of \eqref{eq:pullback-poincare-comparison} on $(\xi,J\xi)$ for a real tangent vector $\xi$ and set $u_j = dz_j(\xi)/z_j$ for $j = 1,2$. Since $(\sqrt{-1}\,\alpha \wedge \bar\alpha)(\xi,J\xi) = 2|\alpha(\xi)|^2$ for every $(1,0)$-form $\alpha$, the pulled-back model satisfies
\[
    \begin{aligned}
        \bigl((f \circ \pi_m)^*\omega_{B,\mathrm{loc}}\bigr)(\xi,J\xi)
        & = \frac{2|a u_1 + b u_2|^2}{(-\log|x_1 \circ \pi_m|^2)^2} + \frac{2|c u_1 + d u_2|^2}{(-\log|x_2 \circ \pi_m|^2)^2} \\
        & \geq \frac{2}{c_{m,W}^2 T^2}\bigl(|a u_1 + b u_2|^2 + |c u_1 + d u_2|^2\bigr) \\
        & \geq \frac{2}{c_{m,W}^2 T^2 \|M^{-1}\|^2}\bigl(|u_1|^2 + |u_2|^2\bigr).
    \end{aligned}
\]
The first inequality follows from \eqref{eq:boundary-log-control} for some constant $c_{m, W} > 0$ and the second follows from $\|u\| \leq \|M^{-1}\|\|Mu\|$ for $u = (u_1,u_2)^t$. In the case of \eqref{eq:monomial-single-component}, the same computation applies with $u_2 = dz_2(\xi)/(w + z_2)$. Since $|w + z_2|$ is bounded above and away from zero, $|u_2|^2$ is comparable to $|dz_2(\xi)|^2$. Finally, in the case of \eqref{eq:monomial-smooth}, only the $dz_1/z_1$ term carries a logarithmic weight which is bounded below by $c_{m,W}^{-2}T^{-2}$ as above and the $dz_2$ term has coefficient one and $1 \geq T^{-2}$. In all three cases, \eqref{eq:pullback-poincare-comparison} therefore gives
\begin{equation}\label{eq:boundary-reference-lower}
    (f \circ \pi_m)^*\omega_\infty \geq c_{m,W} T^{-2}\left(\sum_{j = 1}^k \frac{\sqrt{-1}\,dz_j \wedge d\bar z_j}{|z_j|^2} + \sum_{j = k + 1}^2 \sqrt{-1}\,dz_j \wedge d\bar z_j\right)
\end{equation}
on $W' \cap U_m$ for some $c_{m,W} > 0$. Using \eqref{eq:logbound} and \eqref{eq:boundary-reference-lower}, we obtain
\[
    \omega_m \leq A_{m,W}T^2(f \circ \pi_m)^*\omega_\infty
\]
on $W' \setminus (\pi_m^*B)_{\mathrm{red}}$ for some $A_{m,W} > 0$. Taking the trace with respect to $(f \circ \pi_m)^*\omega_\infty$ gives
\[
    \tr_{(f \circ \pi_m)^*\omega_\infty}\omega_m
    \leq 2A_{m,W}T^2,
\]
which proves \eqref{eq:boundary-trace}.
\end{proof}

Under the isomorphism $(f \circ \pi_m)|_{U_m} \colon U_m \to U$, the metrics $\omega_m$ and $(f \circ \pi_m)^*\omega_\infty$ on $U_m$ correspond to $\iota_m^*\omega_{Z_m}$ and $\omega_\infty$ on $U$, respectively. Part~\textup{(1)} of Theorem~\ref{thm:main} therefore follows from the following proposition.

\begin{proposition}\label{prop:smooth-convergence}
Recall that
\[
    v_m = \log\frac{\omega_m^2}{((f \circ \pi_m)^*\omega_\infty)^2}.
\]
Under the hypotheses of Theorem~\ref{thm:main}, for every compact set $K \Subset U$ and every integer $k \geq 0$, the logarithmic volume ratio $v_m$ satisfies
\begin{equation}\label{eq:potential-smooth-convergence}
    \|v_m\|_{C^k((f \circ \pi_m)^{-1}(K),(f \circ \pi_m)^*\omega_\infty)} \longrightarrow 0,
\end{equation}
where the norms at points over $\Sigma_{\mathrm{klt}}$ are taken in uniformizing charts. Consequently, $\omega_m - (f \circ \pi_m)^*\omega_\infty$ converges to zero in the same local norms.
\end{proposition}
\begin{proof}
First, we prove the local $C^0$ convergence by the volume form squeeze. Let the numbers $\varepsilon_m$ and the boundaries $\Gamma_m$ be chosen in Lemma \ref{lem:divisor-squeeze}. Since $f^*(K_X + B) - (K_{\widetilde X} + \Gamma_m) = (\varepsilon_m + 1/m)G$, the normalized K\"ahler--Einstein equations give on $f^{-1}(U)$
\begin{equation}\label{eq:conic-cusp-volume-ratio}
    \log\frac{(f^*\omega_\infty)^2}{\omega_{\Gamma_m}^2} = \varphi_\infty \circ f - \varphi_{\Gamma_m} - \left(\varepsilon_m + \frac{1}{m}\right)\log\|\sigma_G\|^2
\end{equation}
Since $\varphi_{\Gamma_m}$ is bounded below, $\varphi_\infty$ is bounded above, and switching the product metric to $h_G$ only changes \eqref{eq:conic-cusp-volume-ratio} by a bounded function on $\widetilde X$, we obtain
\[
    \log\frac{(f^*\omega_\infty)^2}{\omega_{\Gamma_m}^2} + \left(\varepsilon_m + \frac{2}{m}\right)\log\|\sigma_G\|_{h_G}^2 \leq \frac{1}{m}\log\|\sigma_G\|_{h_G}^2 + C_m.
\]
The right-hand side tends to $-\infty$ along $\widetilde B$, so the function on the left attains a maximum at some $p_m \in f^{-1}(U)$. At $p_m$, the complex Hessian is nonpositive, so
\[
    dd^c\left(\log\frac{(f^*\omega_\infty)^2}{\omega_{\Gamma_m}^2} + \left(\varepsilon_m + \frac{2}{m}\right)\log\|\sigma_G\|_{h_G}^2\right) = f^*\omega_\infty - \omega_{\Gamma_m} - \left(\varepsilon_m + \frac{2}{m}\right)\Theta(h_G) \leq 0.
\]
Rearranging and applying the curvature bound \eqref{eq:boundary-curvature-bound} gives
\[
    \omega_{\Gamma_m} \geq f^*\omega_\infty - \left(\varepsilon_m + \frac{2}{m}\right)\Theta(h_G) \geq \left(1 - C\left(\varepsilon_m + \frac{2}{m}\right)\right)f^*\omega_\infty.
\] 
If $p_m$ is a klt singular point, the calculation is made in a uniformizing chart. For all sufficiently large $m$, the factor on the right is positive. Recall that $\|\sigma_G\|_{h_G}^2 \leq 1$, so we obtain
\[
    2\log\left(1 - C\left(\varepsilon_m + \frac{2}{m}\right)\right) + \left(\varepsilon_m + \frac{2}{m}\right)\log\|\sigma_G\|_{h_G}^2 \leq \log\frac{\omega_{\Gamma_m}^2}{(f^*\omega_\infty)^2}
\]
throughout $f^{-1}(U)$. Pulling back by $\pi_m$ and applying \eqref{eq:volume-form-squeeze} gives
\begin{equation}\label{eq:weighted-potential-bound}
    2\log\left(1 - C\left(\varepsilon_m + \frac{2}{m}\right)\right) + \left(\varepsilon_m + \frac{2}{m}\right)\log\|\pi_m^*\sigma_G\|_{\pi_m^*h_G}^2 \leq v_m \leq 0
\end{equation}
on $U_m$. For every compact set $K \Subset U$, the function $\log\|\sigma_G\|_{h_G}^2$ is bounded on $f^{-1}(K)$. Since $\varepsilon_m + 2/m \to 0$, it follows that
\begin{equation}\label{eq:potential-c0-convergence}
    \sup_{(f \circ \pi_m)^{-1}(K)} |v_m| \longrightarrow 0.
\end{equation}
For the second-order estimate, recall that the bounded geometry of $\omega_\infty$ in quasi-coordinates near $B$ and $\Sigma_{\mathrm{nklt}}$ and in uniformizing charts at $\Sigma_{\mathrm{klt}}$, there is a constant $C_{\mathrm{bis}} \geq 0$, independent of $m$, such that $\Bisec((f \circ \pi_m)^*\omega_\infty) \geq -C_{\mathrm{bis}}$. Let $C_G$ be the constant in \eqref{eq:boundary-curvature-bound}, set $A = C_{\mathrm{bis}} + 2C_G + 2$, and define on $U_m$
\begin{equation}\label{eq:siu-yau-auxiliary-function}
    Q_m := \log\tr_{(f \circ \pi_m)^*\omega_\infty}\omega_m - Av_m + 2\log\|\pi_m^*\sigma_G\|_{\pi_m^*h_G}^2.
\end{equation}
By \eqref{eq:weighted-potential-bound}, for all sufficiently large $m$,
\[
    Q_m \leq \log\tr_{(f \circ \pi_m)^*\omega_\infty}\omega_m + \left(2 - A\left(\varepsilon_m + \frac{2}{m}\right)\right)\log\|\pi_m^*\sigma_G\|_{\pi_m^*h_G}^2 + 2A\log 2.
\]
Since $G = B$ near $B$, Lemmas~\ref{lem:boundary-trace} and~\ref{lem:section-norms} give, for all sufficiently large $m$,
\[
    Q_m \leq 2\log\left(1 - \sum_{j = 1}^k \log|z_j|^2\right) + \frac{3}{2}\sum_{j = 1}^k \log|z_j|^2 + C_{m,W} \longrightarrow -\infty
\]
as a point of $U_m$ approaches $(\pi_m^*B)_{\mathrm{red}}$ in $W'$. It remains to prove that $Q_m \to -\infty$ along $(\pi_m^*E)_{\mathrm{red}}$. Fix $m$ sufficiently large and choose a boundary polydisc $W$ as in Section~\ref{sec:local-estimates} near $(\pi_m^*E)_{\mathrm{red}}$. As in the proof of \eqref{eq:logbound}, applying Lemma~\ref{lem:royden} to $\mu_m$ and $f \circ \pi_m$ on $W^\circ$ with the corresponding local models bounds both $\omega_m$ and $(f \circ \pi_m)^*\omega_\infty$ from above by $C_{m,W}\omega_{P,W}$ on $W' \cap U_m$. In the other direction, \eqref{eq:volume-form-squeeze} says
\[
    ((f \circ \pi_m)^*\omega_\infty)^2 \geq (\pi_m^*\omega_{\Gamma_m})^2 \geq c_m \pi_m^*\widetilde\Omega,
\]
with the second bound coming from the Monge--Amp\`ere equation for $\omega_{\Gamma_m}$, as $\varphi_{\Gamma_m}$ is bounded below and $\Vert{}\sigma_{\Gamma_m}\Vert{}^2$ is bounded above. Thus,
\[
    \tr_{(f \circ \pi_m)^*\omega_\infty}\omega_m
    = \frac{2\omega_m \wedge (f \circ \pi_m)^*\omega_\infty}{\bigl((f \circ \pi_m)^*\omega_\infty\bigr)^2}
    \leq C_{m,W}\frac{\omega_{P,W}^2}{\pi_m^*\widetilde\Omega}.
\]
Let $C_1,\ldots,C_k$ be the prime components of $(\pi_m^*E)_{\mathrm{red}}$ with $C_j \cap W = \{z_j = 0\}$. Along each $C_j = \{z_j = 0\}$, the density of $\omega_{P,W}^2$ contributes at most a factor $|z_j|^{-2}$ on $W' \cap U_m$ while by \eqref{eq:crepant-pullback}, the Jacobian of $\pi_m$ vanishes to order $\ord_{C_j}(\pi_m^*\widetilde B) - 1$ along $C_j$, so its squared modulus contributes the factor $|z_j|^{2(\ord_{C_j}(\pi_m^*\widetilde B) - 1)}$ to the density of $\pi_m^*\widetilde\Omega$. Since $G \geq \widetilde B$, it follows that
\[
    \tr_{(f \circ \pi_m)^*\omega_\infty}\omega_m
    \leq C_{m,W}\prod_{j = 1}^k |z_j|^{-2\ord_{C_j}(\pi_m^*\widetilde B)}
    \leq \frac{C_{m,W}}{\|\pi_m^*\sigma_G\|_{\pi_m^*h_G}^2}.
\]
Taking logarithms and using the preceding upper bound for $Q_m$ gives
\[
    Q_m \leq C_{m,W} + \frac{1}{2}\log\|\pi_m^*\sigma_G\|_{\pi_m^*h_G}^2 \longrightarrow -\infty
\]
along $(\pi_m^*E)_{\mathrm{red}}$. For each sufficiently large $m$, compactness of $X_m$ now gives a maximum point $q_m \in U_m$. If $q_m$ is a klt singular point, the following calculation is made in a uniformizing chart. The K\"ahler--Einstein equations give $\ddc v_m = \omega_m - (f \circ \pi_m)^*\omega_\infty$. Taking the traces with respect to $(f \circ \pi_m)^*\omega_\infty$ and $\omega_m$, respectively, gives
\begin{equation}\label{eq:relative-laplacian}
    \begin{aligned}
        \Delta_{(f \circ \pi_m)^*\omega_\infty}v_m & = \tr_{(f \circ \pi_m)^*\omega_\infty}\omega_m - 2, \\
        \Delta_{\omega_m}v_m & = 2 - \tr_{\omega_m}(f \circ \pi_m)^*\omega_\infty.
    \end{aligned}
\end{equation}
Applying Lemma~\ref{lem:siu-yau} and using $\bigl(\tr_{(f \circ \pi_m)^*\omega_\infty}\omega_m\bigr)\bigl(\tr_{\omega_m}(f \circ \pi_m)^*\omega_\infty\bigr) \geq 4$, we obtain
\[
    \Delta_{\omega_m}\log\tr_{(f \circ \pi_m)^*\omega_\infty}\omega_m \geq 1 - \left(C_{\mathrm{bis}} + \frac{1}{2}\right)\tr_{\omega_m}(f \circ \pi_m)^*\omega_\infty.
\]
Moreover, \eqref{eq:boundary-curvature-bound} gives
\[
    \Delta_{\omega_m}\log\|\pi_m^*\sigma_G\|_{\pi_m^*h_G}^2 = -\tr_{\omega_m}\pi_m^*\Theta(h_G) \geq -C_G\tr_{\omega_m}(f \circ \pi_m)^*\omega_\infty.
\]
\textcolor{black}{Combining these estimates with \eqref{eq:relative-laplacian} and our choice of $A$, we obtain
\begin{equation}\label{eq:siu-yau-differential-bound}
\begin{aligned}
    \Delta_{\omega_m}Q_m &\geq \left(A - C_{\mathrm{bis}} - \frac{1}{2} - 2C_G\right)\tr_{\omega_m}(f \circ \pi_m)^*\omega_\infty - (2A - 1) \\
    &\geq \tr_{\omega_m}(f \circ \pi_m)^*\omega_\infty - (2A - 1).
\end{aligned}
\end{equation}
Evaluating at the maximum $q_m$ forces $\tr_{\omega_m}(f \circ \pi_m)^*\omega_\infty(q_m) \leq 2A - 1$. Recall that for positive Hermitian forms $g$ and $h$ in complex dimension $n \geq 2$,
\[
    \tr_g h \leq \frac{h^n}{g^n}\bigl(\tr_h g\bigr)^{n - 1}.
\]
Setting $g = (f \circ \pi_m)^*\omega_\infty$ and $h = \omega_m$ on the surface $U_m$ and using the definition of $v_m$, we find
\[
    \tr_{(f \circ \pi_m)^*\omega_\infty}\omega_m \leq e^{v_m}\tr_{\omega_m}\bigl((f \circ \pi_m)^*\omega_\infty\bigr).
\]
Since $v_m \leq 0$, this yields
\[
    \bigl(\tr_{(f \circ \pi_m)^*\omega_\infty}\omega_m\bigr)(q_m) \leq \bigl(\tr_{\omega_m}\bigl((f \circ \pi_m)^*\omega_\infty\bigr)\bigr)(q_m) \leq 2A - 1.
\]
Finally, substituting this bound and $\|\sigma_G\|_{h_G}^2 \leq 1$ into the upper estimate for $Q_m$ after \eqref{eq:siu-yau-auxiliary-function} shows that
\begin{equation}\label{eq:siu-yau-maximum-bound}
    Q_m \leq Q_m(q_m) \leq \log(2A - 1) + 2A\log 2.
\end{equation}}
This upper bound is independent of $m$. For every compact set $K \Subset U$, the function $\log\|\sigma_G\|_{h_G}^2$ is bounded on $f^{-1}(K)$. By \eqref{eq:siu-yau-auxiliary-function} and $v_m \leq 0$, we conclude that $\tr_{(f \circ \pi_m)^*\omega_\infty}\omega_m$ is uniformly bounded on $(f \circ \pi_m)^{-1}(K)$. For all sufficiently large $m$, \eqref{eq:potential-c0-convergence} tells us that $v_m \geq -1$ on $(f \circ \pi_m)^{-1}(K)$, so the product of the two relative eigenvalues is $e^{v_m} \geq e^{-1}$. Along with the trace bound, this produces a constant $C_K$ independent of $m$ such that
\begin{equation}\label{eq:local-metric-comparison}
    C_K^{-1}(f \circ \pi_m)^*\omega_\infty \leq \omega_m \leq C_K(f \circ \pi_m)^*\omega_\infty
\end{equation}
on $(f \circ \pi_m)^{-1}(K)$. For higher-order estimates, we cover $K$ by fixed holomorphic charts compactly contained in $U_{\mathrm{reg}}$ as well as fixed uniformizing charts around the points of $\Sigma_{\mathrm{klt}}$, pull them back to $U_m$ via $(f \circ \pi_m)\vert{}_{U_m}$, and apply interior estimates on slightly smaller charts. In these coordinates the background coefficients are independent of $m$, and
\begin{equation}\label{eq:relative-monge-ampere}
    \bigl((f \circ \pi_m)^*\omega_\infty + \ddc v_m\bigr)^2 = e^{v_m}\bigl((f \circ \pi_m)^*\omega_\infty\bigr)^2.
\end{equation}
The trace bound and \eqref{eq:potential-c0-convergence} give uniform interior $W^{2,r}$ bounds from the first identity in \eqref{eq:relative-laplacian} for any fixed $r > 4$. \textcolor{black}{Because the real dimension is four, Sobolev embedding yields uniform $C^{1,\alpha}$ bounds for $0 < \alpha < 1 - 4/r$. Meanwhile, the two-sided metric comparison \eqref{eq:local-metric-comparison} ensures that \eqref{eq:relative-monge-ampere} is uniformly elliptic, so the interior complex Evans--Krylov estimate \cite{TWWY} provides uniform $C^{2,\alpha}$ bounds after shrinking $\alpha$ if needed. Differentiating the equation and iterating interior Schauder estimates then produces bounds of all orders on smaller charts. In the fixed pulled-back coordinates, by Arzel\`a--Ascoli, the uniform $C^{k + 1}$ bounds on slightly larger charts imply that every subsequence of $(v_m)$ has a further subsequence converging in $C^k$ on $K$. By \eqref{eq:potential-c0-convergence}, every such limit is zero, so $v_m \to 0$ in $C^k$. Because $\omega_m - (f \circ \pi_m)^*\omega_\infty = \ddc v_m$, applying this estimate with $k + 2$ in place of $k$ implies the desired $C^k$ convergence of the metrics, including in local uniformizing charts over $\Sigma_{\mathrm{klt}}$.}
\end{proof}

\section{Pointed Gromov--Hausdorff convergence}
\label{sec:pointed-gh-convergence}

Given a K\"{a}hler form $\omega$, denote the associated Riemannian metric $g_\omega(v,w) = \omega(v,Jw)$ and its length distance $d_\omega$. Define
\begin{equation}\label{eq:metric-completion}
    (Y_m,d_m) := \operatorname{Completion}((Z_m)_{\mathrm{reg}},d_{\omega_{Z_m}}),
\end{equation}
and recall that $\Sigma_m$ is the non-klt locus of $Z_m$.
\begin{lemma}\label{lem:metric-completion}
The metric completion $Y_m$ is proper, geodesic, and canonically homeomorphic to $Z_m \setminus \Sigma_m$. For each $m$, the distance from any basepoint diverges to infinity as a point approaches $\Sigma_m$ in the analytic topology.
\end{lemma}
\begin{proof}
The canonical metric extends to a Riemannian orbifold metric on $Z_m \setminus \Sigma_m$, whose length distance we denote by $d_m^{\mathrm{orb}}$. Comparing the lifted metrics locally with the Euclidean metric shows that $d_m^{\mathrm{orb}}$ induces the analytic topology on $Z_m \setminus \Sigma_m$. Around each $p \in \Sigma_m$, pick a cusp neighborhood whose closure is disjoint from the chosen basepoint. In the ball or bidisk model, the distance to the boundary of this neighborhood blows up at $p$, and the lower bound in \eqref{eq:singular-model-comparison} transfers this behavior to the $\omega_{Z_m}$-distance inside the neighborhood. Since any path from an exterior basepoint must cross this boundary, the ambient distance likewise diverges as one approaches $\Sigma_m$. Consequently, no metric Cauchy sequence can accumulate on $\Sigma_m$. By compactness of $Z_m$, any Cauchy sequence admits a subsequence converging to a limit in $Z_m \setminus \Sigma_m$, where a smooth or uniformizing chart upgrades this to convergence in $d_m^{\mathrm{orb}}$. Thus, this orbifold length space is complete and locally compact and thus proper and geodesic by Hopf--Rinow theorem. Then, by \cite[Proposition~15]{Borzellino}, any minimizing geodesic joining two regular points stays inside $(Z_m)_{\mathrm{reg}}$, so
\begin{equation}\label{eq:completion-distance-equality}
    d_m^{\mathrm{orb}}(x,y) = d_{\omega_{Z_m}}(x,y)
\end{equation}
for all $x,y \in (Z_m)_{\mathrm{reg}}$ and the uniqueness of the metric completion identifies $Y_m$ isometrically with $(Z_m \setminus \Sigma_m,d_m^{\mathrm{orb}})$.
\end{proof}

Fix a basepoint $o \in U$ and consider the open orbifold embeddings
\begin{equation}\label{eq:gh-embeddings}
    \iota_m = \mu_m \circ \bigl((f \circ \pi_m)|_{U_m}\bigr)^{-1} \colon U \hookrightarrow Z_m \setminus \Sigma_m \simeq Y_m.
\end{equation} 
By Proposition~\ref{prop:smooth-convergence},
\begin{equation}\label{eq:gh-smooth-metric-convergence}
    \iota_m^*g_{\omega_{Z_m}} \longrightarrow g_{\omega_\infty}
\end{equation}
smoothly on compact subsets of $U$, with convergence in uniformizing charts at the points of $\Sigma_{\mathrm{klt}}$.

\begin{proposition}\label{prop:pointed-gh-convergence}
Under the hypotheses of Theorem~\ref{thm:main}, for every $o \in U$,
\begin{equation}\label{eq:pointed-gh-convergence}
    (Y_m,d_m,\iota_m(o)) \longrightarrow (U,d_{\omega_\infty},o)
\end{equation}
in the pointed Gromov--Hausdorff topology.
\end{proposition}
\begin{proof}
Fix $R > 0$. Completeness of $\omega_\infty$ and Hopf--Rinow give $\overline B_{d_{\omega_\infty}}(o,6R) \Subset U$. All balls below are equipped with their ambient distance functions. \textcolor{black}{From \eqref{eq:gh-smooth-metric-convergence}, we can choose constants $b_{m,R} > 1$ with $b_{m,R} \to 1$ such that
\begin{equation}\label{eq:gh-metric-comparison}
    b_{m,R}^{-2}g_{\omega_\infty} \leq \iota_m^*g_{\omega_{Z_m}} \leq b_{m,R}^2g_{\omega_\infty}
\end{equation}
holds on $\overline B_{d_{\omega_\infty}}(o,6R)$. Taking square roots and integrating yields
\begin{equation}\label{eq:gh-length-comparison}
    b_{m,R}^{-1}L_{g_{\omega_\infty}}(\gamma) \leq L_{d_m}(\iota_m \circ \gamma) \leq b_{m,R}L_{g_{\omega_\infty}}(\gamma)
\end{equation}
for any rectifiable path $\gamma$ inside this ball. Because \eqref{eq:gh-metric-comparison} continues to hold in local uniformizing charts over $\Sigma_{\mathrm{klt}}$, the length comparison \eqref{eq:gh-length-comparison} remains true even when $\gamma$ ends at a klt singular point. Now pick $m$ sufficiently large so that $b_{m,R} < \sqrt{2}$. Since the image $\iota_m(\overline B_{d_{\omega_\infty}}(o,2R))$ is compact and thus closed in $Y_m$, any curve starting at $\iota_m(o)$ that exits $\iota_m(B_{d_{\omega_\infty}}(o,2R))$ must hit some point $\iota_m(z)$ with $d_{\omega_\infty}(o,z) = 2R$. Up to the first time it hits this boundary, such a path has a $d_m$-length at least $2R/b_{m,R} > \sqrt{2}R > R$. Because $Y_m$ is a geodesic space, this forces
\begin{equation}\label{eq:gh-ball-containment}
    \overline B_{d_m}(\iota_m(o),R) \subset \iota_m\bigl(B_{d_{\omega_\infty}}(o,2R)\bigr).
\end{equation}
Finally, for any $x,y \in \overline B_{d_{\omega_\infty}}(o,2R)$, a minimizing $g_{\omega_\infty}$-geodesic between them remains inside $\overline B_{d_{\omega_\infty}}(o,4R)$.} Its image under $\iota_m$ therefore has length at most $4b_{m,R}R$. Any path joining $\iota_m(x)$ to $\iota_m(y)$ that leaves $\iota_m(B_{d_{\omega_\infty}}(o,6R))$ must connect each endpoint to the boundary of this image. The initial and terminal portions lying inside the image each have length at least $(6R - 2R)/b_{m,R}$. Thus the total length is at least
\[
    \frac{8R}{b_{m,R}} > 4b_{m,R}R
\]
for all sufficiently large $m$, since $b_{m,R} \to 1$. Comparing with the path constructed above shows that a minimizing $d_m$-geodesic between $\iota_m(x)$ and $\iota_m(y)$ cannot leave this image. Applying \eqref{eq:gh-length-comparison} therefore gives
\begin{equation}\label{eq:gh-distance-comparison}
    b_{m,R}^{-1}d_{\omega_\infty}(x,y) \leq d_m(\iota_m(x),\iota_m(y)) \leq b_{m,R}d_{\omega_\infty}(x,y).
\end{equation}
Together with \eqref{eq:gh-ball-containment}, this yields
\[
    \iota_m\bigl(\overline B_{d_{\omega_\infty}}(o,R/b_{m,R})\bigr) \subset \overline B_{d_m}(\iota_m(o),R) \subset \iota_m\bigl(\overline B_{d_{\omega_\infty}}(o,b_{m,R}R)\bigr).
\]
Since $b_{m,R} \to 1$, these distance and ball comparisons imply convergence of the compact radius-$R$ balls, by the argument in \cite[proof of Lemma~3.2]{Lessa}. As $R > 0$ is arbitrary, pointed Gromov--Hausdorff convergence follows.
\end{proof}

\begin{proof}[Proof of Theorem~\ref{thm:main}]
The conclusion now follows from Proposition~\ref{prop:smooth-convergence}, Lemma~\ref{lem:metric-completion}, and Proposition~\ref{prop:pointed-gh-convergence}.
\end{proof}

\section{Examples on the projective plane}
\label{sec:examples-on-the-projective-plane}
Theorem~\ref{thm:main} applies to two choices of boundary divisor on $\mathbb{CP}^2$. For four lines in general position, the six Alexeev--Liu series satisfy its hypotheses, yielding Theorem~\ref{thm:alexeev-liu}. For a smooth cubic and a transverse line, we construct a sequence in which $\mu_m$ contracts the strict transform of the cubic to a simple elliptic singularity on each $Z_m$.

\subsection{Four lines in the plane and Picard rank one}
\label{subsec:four-lines}
In this subsection, we prove Theorem~\ref{thm:alexeev-liu} by verifying Hypotheses~\ref{hyp:boundary-blowups}--\ref{hyp:discrepancy-decay} of Theorem~\ref{thm:main} for each of the six series. Let $X = \mathbb{CP}^2$ and $B = L_1 + L_2 + L_3 + L_4$ be four lines in general position. Then, $B$ is reduced SNC and $K_X + B \sim H$, where $H$ is the class of a line. We consider the normal projective log canonical surfaces with ample canonical divisor in the six four-parameter series described in \cite[Theorem~5.7 and its proof, Remark~5.9, and Table~2]{AL}. Fix one such series and a sequence of its members $Z_m$ with integer parameters $x_{m,i} \geq 2$ satisfying $\min_i x_{m,i} \to \infty$. Following \cite[Construction~1.1]{AL}, denote the prescribed sequence of blow-ups at boundary crossings by $\pi_m:X_m \to X$ and the corresponding contraction by $\mu_m:X_m \to Z_m$. The components of $(\pi_m^*B)_{\mathrm{red}}$ are called the \emph{visible curves}. The four visible curves not contracted by $\mu_m$ are denoted by $S_{m,1},\ldots,S_{m,4}$ and their images under $\mu_m$ are called the \emph{survivors}. All other visible curves, including the strict transforms of the original lines, are contracted by $\mu_m$. The weight vector of a visible curve $C$ is
\[
    w_m(C) := \bigl(\ord_C(\pi_m^*L_1),\ldots,\ord_C(\pi_m^*L_4)\bigr)
\]
and the rows of the weight matrix are $w_m(S_{m,a})$ for $1 \leq a \leq 4$. In particular, the six matrices are
\begin{equation}\label{eq:four-lines-weight-matrices}
    \begin{aligned}
    W_{m,1} &= \begin{pmatrix} x_{m,1} & 1 & 0 & 0 \\ 1 & x_{m,2} & 0 & 0 \\ 0 & 0 & x_{m,3} & 1 \\ 0 & 0 & 1 & x_{m,4} \end{pmatrix}, \qquad
    W_{m,2} = \begin{pmatrix} x_{m,1} & 1 & 0 & 0 \\ 1 & x_{m,2} & 0 & 0 \\ 1 & 0 & x_{m,3} & 0 \\ 1 & 0 & 0 & x_{m,4} \end{pmatrix}, \\
    W_{m,3} & = \begin{pmatrix} x_{m,1} & 1 & 0 & 0 \\ 1 & x_{m,2} & 0 & 0 \\ 1 & 0 & 0 & x_{m,3} \\ 0 & 1 & x_{m,4} & 0 \end{pmatrix}, \qquad
    W_{m,4} = \begin{pmatrix} x_{m,1} & 1 & 0 & 0 \\ 1 & 0 & 0 & x_{m,2} \\ 0 & x_{m,3} & 1 & 0 \\ 0 & 1 & x_{m,4} & 0 \end{pmatrix}, \\
    W_{m,5} & = \begin{pmatrix} 1 & x_{m,1} & 0 & 0 \\ x_{m,2} & 0 & 1 & 0 \\ 1 & 0 & 0 & x_{m,3} \\ 0 & 1 & x_{m,4} & 0 \end{pmatrix}, \qquad
    W_{m,6} = \begin{pmatrix} 1 & x_{m,1} & 0 & 0 \\ 0 & 1 & x_{m,2} & 0 \\ 0 & 0 & 1 & x_{m,3} \\ x_{m,4} & 0 & 0 & 1 \end{pmatrix}.
    \end{aligned}
\end{equation}
Let $W_m$ be the weight matrix of the chosen series and let $\widehat W_m$ be obtained from $W_m$ by appending a column of ones and then a row of ones. By \cite[Theorem~4.2(3)]{AL}, $K_{Z_m}$ is ample precisely when $\det\widehat W_m/\det W_m > 0$. Let $e_1,\ldots,e_4$ be the standard basis vectors of $\mathbb Z^4$. For $1 \leq a \leq 4$, write row $a$ as $x_{m,a}e_{i_a} + e_{j_a}$. The corresponding sequence begins by blowing up $L_{i_a} \cap L_{j_a}$. Rows corresponding to the same crossing share this first blow-up. The next $x_{m,a} - 1$ blow-ups are centered where the strict transform of $L_{i_a}$ meets the most recently created exceptional curve on that branch. The final exceptional curve is $S_{m,a}$ and these blow-ups verify \ref{hyp:boundary-blowups}. In the Alexeev--Liu construction, $\mu_m$ contracts only visible curves, so $\Exc(\mu_m) \subseteq (\pi_m^*B)_{\mathrm{red}}$, as required by \ref{hyp:canonical-models}. Finally, the weight vector $x_{m,a}e_{i_a} + e_{j_a}$ of $S_{m,a}$ gives $\ord_{S_{m,a}}(\pi_m^*B) = x_{m,a} + 1$. Since $\min_{1 \leq a \leq 4} x_{m,a} \to \infty$, we have
\[
    \max_{1 \leq a \leq 4} \frac{1}{\ord_{S_{m,a}}(\pi_m^*B)} = \frac{1}{\min_{1 \leq a \leq 4} x_{m,a} + 1} \longrightarrow 0.
\]
This verifies \ref{hyp:discrepancy-decay}, so Theorem~\ref{thm:alexeev-liu} follows from Theorem~\ref{thm:main}.

\begin{remark}\label{rem:four-lines-singularities}
The right column of Figure~\ref{fig:four-line-dual-graphs} shows the graph obtained in each case by deleting the vertices $S_{m,1},\ldots,S_{m,4}$ and their incident edges from the visible dual graph. Each connected component represents one reduced exceptional fiber of $\mu_m$. In Cases~3--6, the graph consists of two chains. In Cases~1--2, it also contains an SNC cycle formed by the crossings of the original lines left unchanged by $\pi_m$. Writing $L_i^{(m)}$ for the strict transform of $L_i$ on $X_m$, the two cycles are
\[
    \begin{aligned}
        \text{Case~1:} & \quad L_1^{(m)} - L_3^{(m)} - L_2^{(m)} - L_4^{(m)} - L_1^{(m)}, \\
        \text{Case~2:} & \quad L_2^{(m)} - L_3^{(m)} - L_4^{(m)} - L_2^{(m)}.
    \end{aligned}
\]
For large $m$, each $L_i$ is blown up at least $3$ times, so $(L_i^{(m)})^2 \leq -2$. Since every contracted $\pi_m$-exceptional curve is also blown up after its creation, these fibers contain no $(-1)$-curves and $\mu_m$ is minimal over them. The chains contract to cyclic quotient singularities and the cycles to cusps of type~\textup{(2)} \cite[Theorem~3.1]{Kob90}.
\end{remark}
\newif\ifALFiguresStandalone
\makeatletter
\ifx\documentclass\@notprerr\else\ALFiguresStandalonetrue\fi
\makeatother
\ifALFiguresStandalone
    \documentclass[12pt]{amsart}
    \usepackage[T1]{fontenc}
    \usepackage{lmodern}
    \usepackage[a4paper,margin=27mm]{geometry}
    \usepackage{tikz,float}
    \usetikzlibrary{calc}
    \definecolor{survivor}{HTML}{B82E3A}
    \newcommand{\Lm}[1]{L^{(m)}_{#1}}
    \newcommand{\Sm}[1]{S_{m,#1}}
    \def\ALFiguresBegin{\begin{document}\thispagestyle{empty}}
    \def\ALFiguresEnd{\end{document}}
\else
    \let\ALFiguresBegin\relax
    \let\ALFiguresEnd\relax
\fi
\ALFiguresBegin

\begingroup
\newcommand{\ALrowgap}{2.5mm}
\newcommand{\ALcolgap}{11mm}

\tikzset{
    AL edge/.style = {draw = black, line width = 0.75pt, line cap = round},
    AL vertex/.style = {circle, fill = black, inner sep = 0pt, minimum size = 1.75mm},
    AL survivor/.style = {circle, draw = survivor, fill = white, line width = 0.85pt, inner sep = 0pt, minimum size = 2.2mm},
    AL label/.style = {font = \fontsize{10}{12}\selectfont, inner sep = 1.2pt}
}
\newcommand{\ALsurvivor}[6]{%
    \node[AL survivor] (S#1) at ($(L#2)!0.333333!(L#3)$) {};
    \node[AL label, anchor = #4] at ($(S#1) + (#5,#6)$) {$\Sm{#1}$};
}
\newcommand{\ALvisiblecase}[1]{%
    \begin{tikzpicture}[x = 1.04cm, y = 0.5cm, baseline = (current bounding box.center)]
        \coordinate (L1) at (-1.6,0.7);
        \coordinate (L2) at (-1.6,3.9);
        \coordinate (L3) at (1.6,3.9);
        \coordinate (L4) at (1.6,0.7);
        \draw[AL edge] (L1) -- (L2);
        \draw[AL edge] (L2) -- (L3);
        \draw[AL edge] (L3) -- (L4);
        \draw[AL edge] (L1) -- (L4);
        \draw[AL edge] (L1) -- (L3);
        \draw[AL edge, preaction = {draw = white, line width = 3.6pt}] (L2) -- (L4);
        \node[AL vertex] at (L1) {};
        \node[AL label, anchor = east] at ($(L1) + (-0.17,0)$) {$\Lm{1}$};
        \node[AL vertex] at (L2) {};
        \node[AL label, anchor = east] at ($(L2) + (-0.17,0)$) {$\Lm{2}$};
        \node[AL vertex] at (L3) {};
        \node[AL label, anchor = west] at ($(L3) + (0.17,0)$) {$\Lm{3}$};
        \node[AL vertex] at (L4) {};
        \node[AL label, anchor = west] at ($(L4) + (0.17,0)$) {$\Lm{4}$};
        \ifcase#1\relax
        \or 
            \ALsurvivor{1}{1}{2}{east}{-0.13}{0.1}
            \ALsurvivor{2}{2}{1}{east}{-0.13}{-0.1}
            \ALsurvivor{3}{3}{4}{west}{0.13}{-0.1}
            \ALsurvivor{4}{4}{3}{west}{0.13}{0.1}
        \or 
            \ALsurvivor{1}{1}{2}{east}{-0.13}{0.1}
            \ALsurvivor{2}{2}{1}{east}{-0.13}{-0.1}
            \ALsurvivor{3}{3}{1}{east}{0.7}{-0.56}
            \ALsurvivor{4}{4}{1}{north}{0}{-0.16}
        \or 
            \ALsurvivor{1}{1}{2}{east}{-0.13}{0.1}
            \ALsurvivor{2}{2}{1}{east}{-0.13}{-0.1}
            \ALsurvivor{3}{4}{1}{north}{0}{-0.14}
            \ALsurvivor{4}{3}{2}{south}{0}{0.14}
        \or 
            \ALsurvivor{1}{1}{2}{east}{-0.13}{0.1}
            \ALsurvivor{2}{4}{1}{north}{0}{-0.14}
            \ALsurvivor{3}{2}{3}{south}{0}{0.14}
            \ALsurvivor{4}{3}{2}{south}{0}{0.14}
        \or 
            \ALsurvivor{1}{2}{1}{east}{-0.13}{-0.1}
            \ALsurvivor{2}{1}{3}{north west}{0.24}{0.17}
            \ALsurvivor{3}{4}{1}{north}{0}{-0.14}
            \ALsurvivor{4}{3}{2}{south}{0}{0.14}
        \or 
            \ALsurvivor{1}{2}{1}{east}{-0.13}{-0.1}
            \ALsurvivor{2}{3}{2}{south}{0}{0.14}
            \ALsurvivor{3}{4}{3}{west}{0.13}{0.1}
            \ALsurvivor{4}{1}{4}{north}{0}{-0.14}
        \fi
    \end{tikzpicture}%
}

\newcommand{\ALchain}[5]{%
    \draw[AL edge] (-2.7,#1) -- (2.7,#1);
    \draw[AL edge, densely dotted] (-3.35,#1) -- (-2.7,#1);
    \draw[AL edge, densely dotted] (2.7,#1) -- (3.35,#1);
    \foreach \x in {-2.7,-1.35,0,1.35,2.7}
        \node[AL vertex] at (\x,#1) {};
    \foreach \x/\txt in {-1.35/{#2},0/{#3},1.35/{#4},2.7/{#5}} {
        \ifx\txt\empty\else
            \node[AL label, above = 1.0mm] at (\x,#1) {$\txt$};
        \fi
    }
}
\newcommand{\ALcontractedcase}[1]{%
    \begin{tikzpicture}[x = 0.94cm, y = 0.52cm, baseline = (current bounding box.center)]
        \ifcase#1\relax
        \or 
            \draw[AL edge] (-1.1,3.85) -- (1.1,3.85);
            \draw[AL edge] (1.1,3.85) -- (1.1,2.65);
            \draw[AL edge] (1.1,2.65) -- (-1.1,2.65);
            \draw[AL edge] (-1.1,2.65) -- (-1.1,3.85);
            \node[AL vertex] (c0) at (-1.1,3.85) {};
            \node[AL label, anchor = east] at (-1.28,3.85) {$\Lm{1}$};
            \node[AL vertex] (c1) at (1.1,3.85) {};
            \node[AL label, anchor = west] at (1.28,3.85) {$\Lm{3}$};
            \node[AL vertex] (c2) at (1.1,2.65) {};
            \node[AL label, anchor = west] at (1.28,2.65) {$\Lm{2}$};
            \node[AL vertex] (c3) at (-1.1,2.65) {};
            \node[AL label, anchor = east] at (-1.28,2.65) {$\Lm{4}$};
            \ALchain{1.45}{}{E_{12}}{}{}
            \ALchain{0.26}{}{E_{34}}{}{}

        \or 
            \begin{scope}[yshift = 1.5mm]
                \draw[AL edge] (0,3.75) -- (-1.2,2.65);
                \draw[AL edge] (-1.2,2.65) -- (1.2,2.65);
                \draw[AL edge] (1.2,2.65) -- (0,3.75);
                \node[AL vertex] (c0) at (0,3.75) {};
                \node[AL label, anchor = south] at (0,3.9) {$\Lm{2}$};
                \node[AL vertex] (c1) at (-1.2,2.65) {};
                \node[AL label, anchor = east] at (-1.38,2.65) {$\Lm{3}$};
                \node[AL vertex] (c2) at (1.2,2.65) {};
                \node[AL label, anchor = west] at (1.38,2.65) {$\Lm{4}$};
            \end{scope}
            \ALchain{1.45}{}{\Lm{1}}{}{}
            \ALchain{0.26}{}{E_{12}}{}{}

        \or 
            \ALchain{2.45}{\Lm{1}}{\Lm{3}}{\Lm{4}}{\Lm{2}}
            \ALchain{0.65}{}{E_{12}}{}{}

        \or 
            \ALchain{2.45}{\Lm{1}}{\Lm{3}}{\Lm{4}}{\Lm{2}}
            \ALchain{0.65}{}{E_{23}}{}{}

        \or 
            \ALchain{2.45}{}{\Lm{1}}{}{}
            \ALchain{0.65}{\Lm{2}}{\Lm{4}}{\Lm{3}}{}

        \or 
            \ALchain{2.45}{\Lm{1}}{\Lm{3}}{}{}
            \ALchain{0.65}{\Lm{2}}{\Lm{4}}{}{}
        \fi
    \end{tikzpicture}%
}
\newcommand{\ALcaserow}[1]{#1 & \ALvisiblecase{#1} & \ALcontractedcase{#1}}
\begin{figure}[!h]
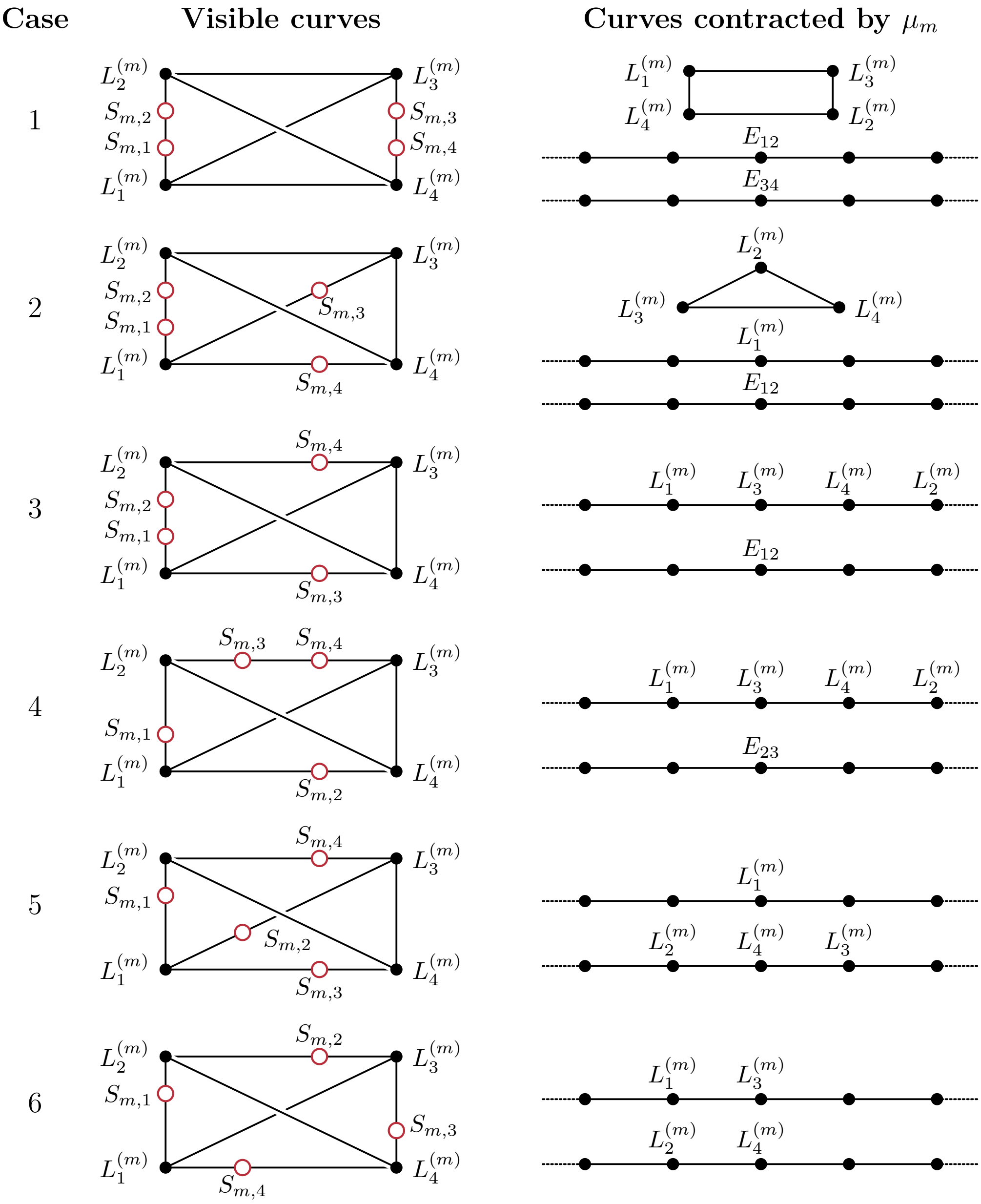

    \centering
    \setlength{\tabcolsep}{0pt}
    \scalebox{0.94}{%
    \begin{tabular}{@{}c@{\hspace{4mm}}c@{\hspace{\ALcolgap}}c@{}}
        \textbf{Case} & \textbf{Visible curves} & \textbf{Curves contracted by $\mu_m$} \\[2mm]
        \ALcaserow{1} \\ \noalign{\vskip\ALrowgap}
        \ALcaserow{2} \\ \noalign{\vskip\ALrowgap}
        \ALcaserow{3} \\ \noalign{\vskip\ALrowgap}
        \ALcaserow{4} \\ \noalign{\vskip\ALrowgap}
        \ALcaserow{5} \\ \noalign{\vskip\ALrowgap}
        \ALcaserow{6}
    \end{tabular}}
    \caption{Dual graphs of the six series. The vertex $E_{ij}$ represents the strict transform of the first exceptional curve over $L_i \cap L_j$.}
    \label{fig:four-line-dual-graphs}
\end{figure}
\endgroup

\ALFiguresEnd

\begin{remark}\label{rem:local-filling}
Let $S \subset X_m$ be the curve corresponding to a survivor over $L_i \cap L_j$. Write its weight as $w_i e_i + w_j e_j$, where $w_i = \ord_S(\pi_m^*L_i)$ and $w_j = \ord_S(\pi_m^*L_j)$. Near a general point of $S$, choose coordinates $(u,v)$ with $S = \{u = 0\}$. If $z_i$ and $z_j$ are local defining coordinates for $L_i$ and $L_j$ at their crossing, then
\[
    \begin{aligned}
        z_i \circ \pi_m &= u^{w_i}\mathfrak u_i(u,v), \\
        z_j \circ \pi_m &= u^{w_j}\mathfrak u_j(u,v),
    \end{aligned}
\]
where $\mathfrak u_i,\mathfrak u_j$ are holomorphic units. For sufficiently small $\epsilon > 0$, the image under $\pi_m$ of the transverse loop $u = \epsilon e^{\sqrt{-1}t}$, with $v = v_0$ and $0 \leq t \leq 2\pi$, represents the class
\begin{equation}\label{eq:meridian-slope}
    w_i[\gamma_i] + w_j[\gamma_j] \in H_1((\Delta^*)^2,\mathbb Z) = \mathbb Z^2,
\end{equation}
where $\gamma_i$ and $\gamma_j$ are the positively oriented coordinate meridians around $L_i$ and $L_j$. Indeed, the holomorphic units extend without zeros across the transverse disk and therefore contribute zero winding number. Since $\mu_m$ is an isomorphism near the chosen point of $S$, the image of the transverse loop under $\mu_m$ bounds the embedded disk $\mu_m(\{|u| \leq \epsilon,\ v = v_0\})$ in $(Z_m)_{\mathrm{reg}}$. For the $a$th row, take $i = i_a$ and $j = j_a$. Then $(w_i,w_j) = (x_{m,a},1)$, so the class in \eqref{eq:meridian-slope} is primitive. On a fixed flat angular torus, let $u_i$ and $u_j$ be the lattice vectors representing the two meridians. A geodesic representing this class has length $\|x_{m,a}u_i + u_j\|$, which tends to infinity as $x_{m,a} \to \infty$. This gives a local topological filling relation, and Theorem~\ref{thm:alexeev-liu} establishes the metric convergence.
\end{remark}

\subsection{A smooth cubic and a line in the plane}
\label{subsec:smooth-cubic-and-a-line}

Let $X = \CP^2$, $C \subset X$ be a smooth cubic, and $L$ be a line meeting $C$ transversely at $P_1,P_2$ and $P_3$. Then, $B = C + L$ is a reduced SNC divisor and $K_X + B \sim H$, where $H$ is the class of a line. Fix an integer $\ell \geq 4$. First blow up each $P_i$. Then, over each $P_i$, perform $\ell - 1$ further blow-ups toward $L$ and $\ell - 1$ toward $C$, each time blowing up the intersection of the strict transform of the chosen curve with the most recently created exceptional curve on that side. \textcolor{black}{Counting the initial blow-up once yields $2\ell - 1$ blow-ups over each $P_i$, for a total of $m := 6\ell - 3$. Let $\pi_m:X_m \to X$ denote their composition. Since every blow-up is centered at a crossing of the reduced total transform of $B$, Hypothesis~\ref{hyp:boundary-blowups} is satisfied. Figure~\ref{fig:cubic-line-geometry} illustrates this construction for $\ell = 4$.}

\newif\ifCubicGeometryStandalone
\makeatletter
\ifx\documentclass\@notprerr\else\CubicGeometryStandalonetrue\fi
\makeatother
\ifCubicGeometryStandalone
\documentclass[12pt]{amsart}
    \usepackage[T1]{fontenc}
    \usepackage{lmodern}
    \usepackage{tikz}
    \usepackage{float}
    \usepackage[paperwidth=16cm,paperheight=19.6cm,margin=8mm]{geometry}
    \def\CubicGeometryBegin{\begin{document}\thispagestyle{empty}}
    \def\CubicGeometryEnd{\end{document}}
\else
    \let\CubicGeometryBegin\relax
    \let\CubicGeometryEnd\relax
\fi
\CubicGeometryBegin

\begingroup
\definecolor{cubicLineInk}{HTML}{234D83}
\definecolor{cubicEllInk}{HTML}{136A58}
\tikzset{
    cubic plane line/.style = {draw = cubicLineInk, line width = 1.05pt, line cap = round},
    cubic plane elliptic/.style = {draw = cubicEllInk, line width = 1.05pt, line cap = round},
    cubic plane exceptional/.style = {draw = black!82, line width = 0.8pt, line cap = round},
    cubic plane survivor/.style = {draw = red!65!black, solid, line width = 1.45pt, line cap = round},
    cubic plane label/.style = {inner sep = 1.5pt, font = \small}
}
\newcommand{\CubicConnectedArc}[3]{%
    \begin{scope}[shift = {(4.35,#1)}, x = 0.855cm, y = #2cm]
        \draw[cubic plane elliptic] plot coordinates {
            (-4.27666,-0.32372) (-3.58583,-0.15009) (-3.00000,0.00000) (-2.48301,0.13533) (-2.03728,0.25486)
            (-1.64984,0.36162) (-1.31094,0.45794) (-1.01315,0.54571) (-0.75094,0.62644) (-0.52029,0.70146)
            (-0.31858,0.77201) (-0.14461,0.83929) (0.00136,0.90467) (0.11780,0.96967) (0.20293,1.03592)
            (0.25689,1.10477) (0.28347,1.17675) (0.28918,1.25155) (0.28071,1.32848) (0.26329,1.40681)
            (0.24051,1.48596) (0.21472,1.56551) (0.18744,1.64512) (0.15968,1.72457) (0.13211,1.80365)
            (0.10517,1.88221) (0.07918,1.96012) (0.05437,2.03727) (0.03088,2.11357) (0.00883,2.18893)
            (-0.01172,2.26327) (-0.03071,2.33653) (-0.04812,2.40864) (-0.06394,2.47956) (-0.07816,2.54924)
            (-0.09079,2.61763) (-0.10185,2.68470) (-0.11136,2.75041) (-0.11934,2.81475) (-0.12583,2.87768)
            (-0.13086,2.93918) (-0.13447,2.99925) (-0.13670,3.05786) (-0.13758,3.11502) (-0.13716,3.17072)
            (-0.13548,3.22494) (-0.13259,3.27771) (-0.12853,3.32901) (-0.12335,3.37886) (-0.11708,3.42726)
            (-0.10978,3.47423) (-0.10148,3.51977) (-0.09224,3.56390) (-0.08209,3.60664) (-0.07108,3.64800)
            (-0.05925,3.68800) (-0.04664,3.72666) (-0.03328,3.76400) (-0.01923,3.80005) (-0.00451,3.83482)
            (0.01083,3.86834) (0.02677,3.90063) (0.04326,3.93171) (0.06027,3.96162) (0.07777,3.99037)
            (0.09573,4.01799) (0.11411,4.04451) (0.13289,4.06994) (0.15204,4.09433) (0.17154,4.11768)
            (0.19134,4.14003) (0.21144,4.16140) (0.23180,4.18182) (0.25241,4.20131) (0.27324,4.21990)
            (0.29426,4.23760) (0.31547,4.25445) (0.33683,4.27046) (0.35834,4.28567) (0.37997,4.30008)
            (0.40170,4.31374) (0.42353,4.32665) (0.44543,4.33884) (0.46739,4.35032) (0.48941,4.36113)
            (0.51145,4.37128) (0.53352,4.38079) (0.55560,4.38968) (0.57768,4.39797) (0.59975,4.40568)
            (0.62179,4.41282) (0.64381,4.41941) (0.66579,4.42548) (0.68772,4.43103) (0.70960,4.43608)
            (0.73142,4.44065) (0.75316,4.44476) (0.77483,4.44841) (0.79642,4.45163) (0.81793,4.45442)
            (0.83934,4.45681) (0.86065,4.45880) (0.88186,4.46041) (0.90297,4.46165) (0.92396,4.46252)
            (0.94485,4.46306) (0.96561,4.46326) (0.98626,4.46313) (1.00678,4.46269) (1.02718,4.46195)
            (1.04745,4.46092) (1.06759,4.45960) (1.08760,4.45801) (1.10748,4.45616) (1.12721,4.45405)
            (1.14682,4.45170) (1.16628,4.44910) (1.18561,4.44628) (1.20479,4.44324) (1.22384,4.43998)
            (1.24274,4.43651) (1.26150,4.43284) (1.28012,4.42898) (1.29859,4.42493) (1.31693,4.42071)
            (1.33511,4.41630) (1.35316,4.41173) (1.37106,4.40700) (1.38882,4.40211) (1.40643,4.39707)
            (1.42390,4.39189) (1.44123,4.38656) (1.45842,4.38109) (1.47547,4.37550) (1.49237,4.36978)
            (1.50913,4.36393) (1.52576,4.35797) (1.54224,4.35189) (1.55858,4.34571) (1.57479,4.33941)
            (1.59086,4.33302) (1.60679,4.32653) (1.62258,4.31994) (1.63824,4.31325) (1.65377,4.30648)
            (1.66916,4.29963) (1.68442,4.29269) (1.69955,4.28567) (1.71455,4.27858) (1.72942,4.27141)
            (1.74415,4.26417) (1.75877,4.25686) (1.77325,4.24948) (1.78761,4.24204) (1.80184,4.23454)
            (1.81595,4.22697) (1.82994,4.21935) (1.84380,4.21168) (1.85755,4.20395) (1.87117,4.19617)
            (1.88467,4.18833) (1.89806,4.18045) (1.91133,4.17253) (1.92448,4.16456) (1.93752,4.15654)
            (1.95045,4.14849) (1.96326,4.14039) (1.97596,4.13226) (1.98855,4.12408) (2.00103,4.11588)
            (2.01340,4.10763) (2.02566,4.09935) (2.03781,4.09104) (2.04986,4.08270) (2.06180,4.07433)
            (2.07364,4.06593) (2.08538,4.05750) (2.09701,4.04904) (2.10854,4.04056) (2.11998,4.03205)
            (2.13131,4.02352) (2.14254,4.01496) (2.15367,4.00638) (2.16471,3.99778) (2.17565,3.98915)
            (2.18650,3.98051) (2.19725,3.97184) (2.20791,3.96316) (2.21847,3.95445) (2.22895,3.94573)
            (2.23933,3.93699) (2.24962,3.92823) (2.25982,3.91946) (2.26993,3.91066) (2.27995,3.90186)
            (2.28989,3.89303) (2.29974,3.88419) (2.30950,3.87534) (2.31918,3.86647) (2.32877,3.85759)
            (2.33828,3.84869) (2.34770,3.83978) (2.35705,3.83086) (2.36631,3.82193) (2.37548,3.81298)
            (2.38458,3.80402) (2.39360,3.79504) (2.40254,3.78606) (2.41139,3.77706) (2.42017,3.76805)
            (2.42888,3.75903) (2.43750,3.75000) (2.44605,3.74096) (2.45452,3.73190) (2.46291,3.72284)
            (2.47123,3.71376) (2.47947,3.70468) (2.48764,3.69558) (2.49574,3.68647) (2.50376,3.67735)
            (2.51171,3.66822) (2.51958,3.65908) (2.52739,3.64993) (2.53512,3.64077) (2.54278,3.63159)
            (2.55037,3.62241) (2.55788,3.61322) (2.56533,3.60401) (2.57270,3.59480) (2.58001,3.58557)
            (2.58725,3.57633) (2.59441,3.56708) (2.60151,3.55782) (2.60854,3.54855) (2.61550,3.53927)
            (2.62239,3.52998) (2.62921,3.52067) (2.63597,3.51136) (2.64266,3.50203) (2.64928,3.49269)
            (2.65583,3.48333) (2.66231,3.47397) (2.66873,3.46459) (2.67508,3.45520) (2.68136,3.44579)
            (2.68758,3.43638) (2.69373,3.42695) (2.69981,3.41750) (2.70583,3.40805) (2.71178,3.39857)
            (2.71766,3.38909) (2.72347,3.37959) (2.72922,3.37007) (2.73490,3.36054) (2.74052,3.35100)
            (2.74607,3.34144) (2.75155,3.33186) (2.75696,3.32227) (2.76230,3.31266) (2.76758,3.30304)
            (2.77279,3.29340) (2.77794,3.28374) (2.78301,3.27406) (2.78802,3.26436) (2.79295,3.25465)
            (2.79782,3.24492) (2.80262,3.23517) (2.80735,3.22540) (2.81201,3.21561) (2.81661,3.20580)
            (2.82113,3.19597) (2.82557,3.18612) (2.82995,3.17625) (2.83426,3.16635) (2.83849,3.15644)
            (2.84265,3.14650) (2.84674,3.13654) (2.85076,3.12655) (2.85469,3.11654) (2.85856,3.10651)
            (2.86235,3.09645) (2.86606,3.08637) (2.86970,3.07626) (2.87325,3.06612) (2.87673,3.05596)
            (2.88013,3.04577) (2.88345,3.03556) (2.88669,3.02531) (2.88985,3.01504) (2.89292,3.00473)
            (2.89591,2.99440) (2.89882,2.98403) (2.90164,2.97364) (2.90437,2.96321) (2.90701,2.95275)
            (2.90957,2.94226) (2.91203,2.93173) (2.91441,2.92117) (2.91669,2.91057) (2.91887,2.89994)
            (2.92096,2.88927) (2.92295,2.87856) (2.92484,2.86782) (2.92663,2.85704) (2.92832,2.84621)
            (2.92991,2.83535) (2.93139,2.82445) (2.93276,2.81350) (2.93402,2.80251) (2.93517,2.79148)
            (2.93620,2.78040) (2.93712,2.76928) (2.93792,2.75811) (2.93860,2.74689) (2.93916,2.73563)
            (2.93959,2.72431) (2.93989,2.71295) (2.94007,2.70153) (2.94011,2.69006) (2.94001,2.67854)
            (2.93977,2.66696) (2.93939,2.65533) (2.93886,2.64364) (2.93818,2.63189) (2.93735,2.62008)
            (2.93637,2.60821) (2.93522,2.59627) (2.93390,2.58427) (2.93242,2.57221) (2.93077,2.56008)
            (2.92893,2.54788) (2.92692,2.53562) (2.92471,2.52328) (2.92232,2.51086) (2.91972,2.49837)
            (2.91692,2.48581) (2.91392,2.47316) (2.91069,2.46044) (2.90725,2.44763) (2.90358,2.43474)
            (2.89967,2.42176) (2.89552,2.40869) (2.89112,2.39553) (2.88646,2.38228) (2.88154,2.36893)
            (2.87634,2.35548) (2.87086,2.34193) (2.86508,2.32828) (2.85900,2.31451) (2.85261,2.30064)
            (2.84590,2.28666) (2.83885,2.27255) (2.83146,2.25833) (2.82370,2.24399) (2.81557,2.22951)
            (2.80706,2.21491) (2.79814,2.20017) (2.78881,2.18529) (2.77905,2.17026) (2.76883,2.15509)
            (2.75815,2.13976) (2.74698,2.12428) (2.73531,2.10863) (2.72311,2.09281) (2.71036,2.07681)
            (2.69704,2.06063) (2.68312,2.04426) (2.66858,2.02769) (2.65338,2.01092) (2.63750,1.99394)
            (2.62091,1.97673) (2.60358,1.95930) (2.58546,1.94162) (2.56652,1.92370) (2.54673,1.90551)
            (2.52603,1.88706) (2.50439,1.86831) (2.48174,1.84927) (2.45805,1.82992) (2.43326,1.81024)
            (2.40730,1.79021) (2.38012,1.76982) (2.35164,1.74905) (2.32180,1.72788) (2.29050,1.70628)
            (2.25769,1.68423) (2.22325,1.66170) (2.18710,1.63866) (2.14914,1.61509) (2.10925,1.59094)
            (2.06732,1.56618) (2.02323,1.54075) (1.97685,1.51462) (1.92804,1.48773) (1.87667,1.46000)
            (1.82260,1.43139) (1.76570,1.40179) (1.70584,1.37112) (1.64294,1.33925) (1.57695,1.30607)
            (1.50794,1.27138) (1.43611,1.23500) (1.36194,1.19663) (1.28636,1.15592) (1.21104,1.11238)
            (1.13880,1.06535) (1.07396,1.01402) (1.02217,0.95756) (0.98873,0.89550) (0.97603,0.82819)
            (0.98256,0.75669) (1.00459,0.68232) (1.03826,0.60623) (1.08056,0.52924) (1.12934,0.45196)
            (1.18312,0.37481) (1.24090,0.29810) (1.30194,0.22208) (1.36573,0.14695) (1.43185,0.07288)
            (1.50000,0.00000) (1.56919,-0.07082) (1.63989,-0.14022) (1.71192,-0.20809) (1.78511,-0.27435)
            (1.85931,-0.33890) (1.93438,-0.40167) (2.01019,-0.46258) (2.08661,-0.52156) (2.16352,-0.57856)
            (2.24081,-0.63351) (2.31837,-0.68638) (2.39609,-0.73712) (2.47387,-0.78570) (2.55162,-0.83208)
            (2.62923,-0.87624) (2.70663,-0.91817) (2.78372,-0.95785) (2.86042,-0.99528) (2.93666,-1.03046)
            (3.01235,-1.06338) (3.08744,-1.09407) (3.16184,-1.12253) (3.23552,-1.14877) (3.30839,-1.17283)
            (3.38041,-1.19473) (3.45154,-1.21450) (3.52172,-1.23217) (3.59092,-1.24778) (3.65910,-1.26136)
            (3.72621,-1.27296) (3.79225,-1.28262) (3.85717,-1.29039) (3.92095,-1.29631) (3.98359,-1.30044)
            (4.04505,-1.30281) (4.10534,-1.30349) (4.16443,-1.30253) (4.22233,-1.29998) (4.27903,-1.29589)
            (4.33453,-1.29031) (4.38883,-1.28330) (4.44194,-1.27491) (4.49385,-1.26519) (4.54459,-1.25421)
            (4.59415,-1.24199) (4.64256,-1.22861) (4.68982,-1.21411) (4.73595,-1.19854) (4.78097,-1.18194)
            (4.82490,-1.16437) (4.86775,-1.14587) (4.90954,-1.12649) (4.95030,-1.10628) (4.99004,-1.08526)
            (5.02880,-1.06350) (5.06659,-1.04102) (5.10343,-1.01787) (5.13936,-0.99409) (5.17439,-0.96970)
            (5.20855,-0.94476) (5.24187,-0.91929) (5.27438,-0.89332) (5.30609,-0.86689) (5.33704,-0.84002)
            (5.36724,-0.81276) (5.39674,-0.78511) (5.42555,-0.75712) (5.45370,-0.72880) (5.48122,-0.70019)
            (5.50814,-0.67130) (5.53447,-0.64215) (5.56025,-0.61277) (5.58551,-0.58318) (5.61026,-0.55339)
            (5.63454,-0.52343) (5.65837,-0.49331) (5.68178,-0.46304) (5.70480,-0.43265) (5.72744,-0.40214)
            (5.74974,-0.37153) (5.77172,-0.34083) (5.79341,-0.31005) (5.81484,-0.27921) (5.83602,-0.24831)
            (5.85699,-0.21736) (5.87777,-0.18637) (5.89839,-0.15535) (5.91888,-0.12431) (5.93925,-0.09325)
            (5.95955,-0.06217) (5.97979,-0.03109) (6.00000,0.00000) (6.02043,0.03142) (6.04088,0.06283)
            (6.06139,0.09423) (6.08199,0.12563) (6.10271,0.15702) (6.12358,0.18841) (6.14464,0.21978)
            (6.16591,0.25114) (6.18743,0.28250) (6.20923,0.31385) (6.23135,0.34520) (6.25383,0.37655)
            (6.27671,0.40790) (6.30003,0.43926) (6.32382,0.47063) (6.34814,0.50203) (6.37302,0.53345)
            (6.39852,0.56490) (6.42470,0.59640) (6.45159,0.62795) (6.47926,0.65956) (6.50776,0.69124)
            (6.53717,0.72301) (6.56755,0.75487) (6.59896,0.78684) (6.63149,0.81894) (6.66522,0.85119)
            (6.70024,0.88359) (6.73663,0.91618) (6.77450,0.94898) (6.81396,0.98200) (6.85513,1.01527)
            (6.89814,1.04883) (6.94312,1.08270) (6.99023,1.11691) (7.03963,1.15151) (7.09150,1.18653)
            (7.14604,1.22202) (7.20347,1.25803) (7.26403,1.29461)
        } node[cubic plane label, right, text = cubicEllInk] {$#3$};
    \end{scope}%
}
\newcommand{\CubicExceptionalChain}[2]{%
    \node[cubic plane label, above = 5pt] at (#1,0) {over $P_{#2}$};
    \def\CubicOffsets{0/0,1/-0.38,2/0.38,3/-0.38,4/0.38,5/-0.38,6/0.38,7/0}%
    \ifnum\CubicRealComponents=1\relax
        \ifnum#2=2\relax
            \def\CubicOffsets{0/0,1/0.65,2/0.35,3/2.25,4/1.95,5/2.60,6/2.50,7/0}%
        \fi
        \ifnum#2=3\relax
            \def\CubicOffsets{0/0,1/0.38,2/-0.38,3/0.38,4/-0.38,5/0.38,6/-0.38,7/0}%
        \fi
    \else
        \ifnum#2=2\relax\else
            \def\CubicOffsets{0/0,1/0.38,2/-0.38,3/0.38,4/-0.38,5/0.38,6/-0.38,7/0}%
        \fi
    \fi
    \foreach \k/\offset in \CubicOffsets {
        \coordinate (join-#2-\k) at ({#1+\offset},{-\k*\CubicStep});
    }
    \foreach \start/\finish/\kind in {0/1/survivor,1/2/exceptional,2/3/exceptional,3/4/exceptional,4/5/exceptional,5/6/exceptional,6/7/survivor} {
        \draw[cubic plane \kind,shorten <= -4.6pt, shorten >= -4.6pt] (join-#2-\start) -- (join-#2-\finish);
    }
}

\tikzset{
    cubic graph edge/.style={draw=black, line width=.7pt, line cap=round},
    cubic graph vertex/.style={circle, fill=black, inner sep=0pt, minimum size=1.8mm},
    cubic graph survivor/.style={circle, draw=red!65!black, fill=white, line width=.9pt, inner sep=0pt, minimum size=2.4mm},
    cubic graph label/.style={font=\small, inner sep=1.2pt},
    cubic plane panel/.style={baseline=(current bounding box.center), x=.95cm, y=.95cm, xscale=.68, yscale=.86},
    cubic graph panel/.style={baseline=(current bounding box.center)}
}
\newcommand{\CubicPlaneBefore}[1]{%
    \begin{tikzpicture}[cubic plane panel]
        \path (0,0) rectangle (12.8,0);
        \draw[cubic plane line] (0.24,0) -- (10.85,0) node[cubic plane label, right, text = cubicLineInk] {$L$};
        \ifnum#1=1\relax
            \CubicConnectedArc{0}{0.60}{C}
        \else
            \begin{scope}[shift = {(5.10,0)}, x = 3.42cm, y = 0.94cm]
                \draw[cubic plane elliptic] plot[domain = 0:180, samples = 121, variable = \t] ({-cos(\t)^2},{sin(\t)*cos(\t)*sqrt(1+cos(\t)^2)}) -- cycle;
                \draw[cubic plane elliptic] plot[domain = -0.75:0.75, samples = 101, variable = \t] ({1+\t*\t},{\t*sqrt((1+\t*\t)*(2+\t*\t))}) node[cubic plane label, right, text = cubicEllInk] {$C$};
            \end{scope}
        \fi
        \ifnum#1=1\relax
            \node[cubic plane label, above left = 2pt] at (1.65,0) {$P_1$};
            \node[cubic plane label, above right = 2pt] at (5.70,0) {$P_2$};
            \node[cubic plane label, below right = 2pt] at (9.75,0) {$P_3$};
        \else
            \node[cubic plane label, below left = 2pt] at (1.50,0) {$P_1$};
            \node[cubic plane label, below right = 2pt] at (5.10,0) {$P_2$};
            \node[cubic plane label, below left = 2pt] at (8.70,0) {$P_3$};
        \fi
    \end{tikzpicture}%
}
\newcommand{\CubicPlaneAfter}[1]{%
    \begin{tikzpicture}[cubic plane panel]
        \path (0,0) rectangle (12.8,0);
        \draw[cubic plane line] (0.24,0) -- (10.85,0) node[cubic plane label, right, text = cubicLineInk] {$L^{(21)}$};
        \def\CubicStep{0.60}
        \pgfmathsetmacro{\CubicFoot}{-7*\CubicStep}
        \ifnum#1=1\relax
            \CubicConnectedArc{\CubicFoot}{0.51}{C^{(21)}}
        \else
            \pgfmathsetmacro{\CubicOvalY}{\CubicFoot-0.76*sqrt(1-(1.80/2.15)^2)}
            \draw[cubic plane elliptic] (3.30,\CubicOvalY) ellipse (2.15 and 0.76);
            \node[cubic plane label, text = cubicEllInk] at (3.30,\CubicOvalY) {$C^{(21)}$};
            \draw[cubic plane elliptic] (10.65,{\CubicFoot+0.90}) .. controls (9.72,{\CubicFoot+0.70}) and (9.04,{\CubicFoot+0.28}) .. (8.70,\CubicFoot) .. controls (8.07,{\CubicFoot-0.54}) and (8.77,{\CubicFoot-1.05}) .. (10.65,{\CubicFoot-1.42}) node[cubic plane label, right, text = cubicEllInk] {$C^{(21)}$};
        \fi
        \foreach \x/\i in \CubicCrossings {\CubicExceptionalChain{\x}{\i}}
    \end{tikzpicture}%
}

\newcommand{\CubicGraphBefore}{%
    \begin{tikzpicture}[cubic graph panel]
        \node[cubic graph vertex] (line) at (0,0) {};
        \node[cubic graph label, above right=2pt] at (line.north east) {$L$};
        \node[cubic graph vertex] (cubic) at (0,-2.10) {};
        \node[cubic graph label, below right=2pt] at (cubic.south east) {$C$};
        \draw[cubic graph edge] (line) .. controls (-1.40,-0.52) and (-1.40,-1.58) .. node[midway,cubic graph label,left=2pt] {$P_1$} (cubic);
        \draw[cubic graph edge] (line) -- node[midway,cubic graph label,right=2pt] {$P_2$} (cubic);
        \draw[cubic graph edge] (line) .. controls (1.40,-0.52) and (1.40,-1.58) .. node[midway,cubic graph label,right=2pt] {$P_3$} (cubic);
    \end{tikzpicture}%
}

\newcommand{\CubicGraphAfter}{%
    \begin{tikzpicture}[cubic graph panel, yscale=1.15]
        \node[cubic graph vertex] (line) at (0,0) {};
        \node[cubic graph label, above right=2pt] at (line.north east) {$L^{(21)}$};
        \node[cubic graph vertex] (cubic) at (0,-3.68) {};
        \node[cubic graph label, below right=2pt] at (cubic.south east) {$C^{(21)}$};
        \foreach \i/\x in {1/-1.12,2/0,3/1.12} {
            \foreach \j/\kind in {1/survivor,2/vertex,3/vertex,4/vertex,5/vertex,6/vertex,7/survivor}
                \node[cubic graph \kind] (v-\i-\j) at (\x,{-0.46*\j}) {};
            \draw[cubic graph edge] (line) -- (v-\i-1);
            \foreach \j/\nextj in {1/2,2/3,3/4,4/5,5/6,6/7}
                \draw[cubic graph edge] (v-\i-\j) -- (v-\i-\nextj);
            \draw[cubic graph edge] (v-\i-7) -- (cubic);
        }
    \end{tikzpicture}%
}

\newcommand{\CubicGraphContracted}{%
    \begin{tikzpicture}[cubic graph panel]
        \node[cubic graph vertex] (isolatedL) at (-3.65,-1.08) {};
        \node[cubic graph label, below=2pt] at (isolatedL.south) {$L^{(21)}$};
        \node[cubic graph vertex] (isolatedC) at (3.65,-1.08) {};
        \node[cubic graph label, below=2pt] at (isolatedC.south) {$C^{(21)}$};
        \foreach \i/\x in {1/-1.60,2/0,3/1.60} {
            \node[cubic graph label, above=4mm] at (\x,0) {over $P_{\i}$};
            \foreach \j in {0,...,4}
                \node[cubic graph vertex] (v-\i-\j) at (\x,{-0.54*\j}) {};
            \foreach \j/\nextj in {0/1,1/2,2/3,3/4}
                \draw[cubic graph edge] (v-\i-\j) -- (v-\i-\nextj);
        }
    \end{tikzpicture}%
}

\newsavebox{\CubicCombinedBox}
\newcommand{\CubicCombinedPanels}[1]{%
    \def\CubicRealComponents{#1}%
    \ifnum#1=1\relax
        \def\CubicCrossings{1.65/1,5.70/2,9.75/3}%
    \else
        \def\CubicCrossings{1.50/1,5.10/2,8.70/3}%
    \fi
    \begin{lrbox}{\CubicCombinedBox}%
    \begin{tabular}{@{}c@{\hspace{9mm}}c@{}}
        \multicolumn{2}{c}{\small\bfseries (a) Geometric graph (left) and dual graph (right) before the blow-ups} \\[3mm]
        \CubicPlaneBefore{#1} & \CubicGraphBefore \\ \noalign{\vskip 4mm}
        \multicolumn{2}{c}{\small\bfseries (b) Geometric graph (left) and dual graph (right) after 21 blow-ups} \\[3mm]
        \CubicPlaneAfter{#1} & \CubicGraphAfter \\ \noalign{\vskip 4mm}
        \multicolumn{2}{c}{\small\bfseries (c) Dual graph of the curves contracted by $\mu_{21}$} \\[3mm]
        \multicolumn{2}{c}{\CubicGraphContracted}
    \end{tabular}%
    \end{lrbox}%
    \ifdim\wd\CubicCombinedBox>\linewidth
        \resizebox{\linewidth}{!}{\usebox{\CubicCombinedBox}}%
    \else
        \usebox{\CubicCombinedBox}%
    \fi
}
\begin{figure}[!htbp]
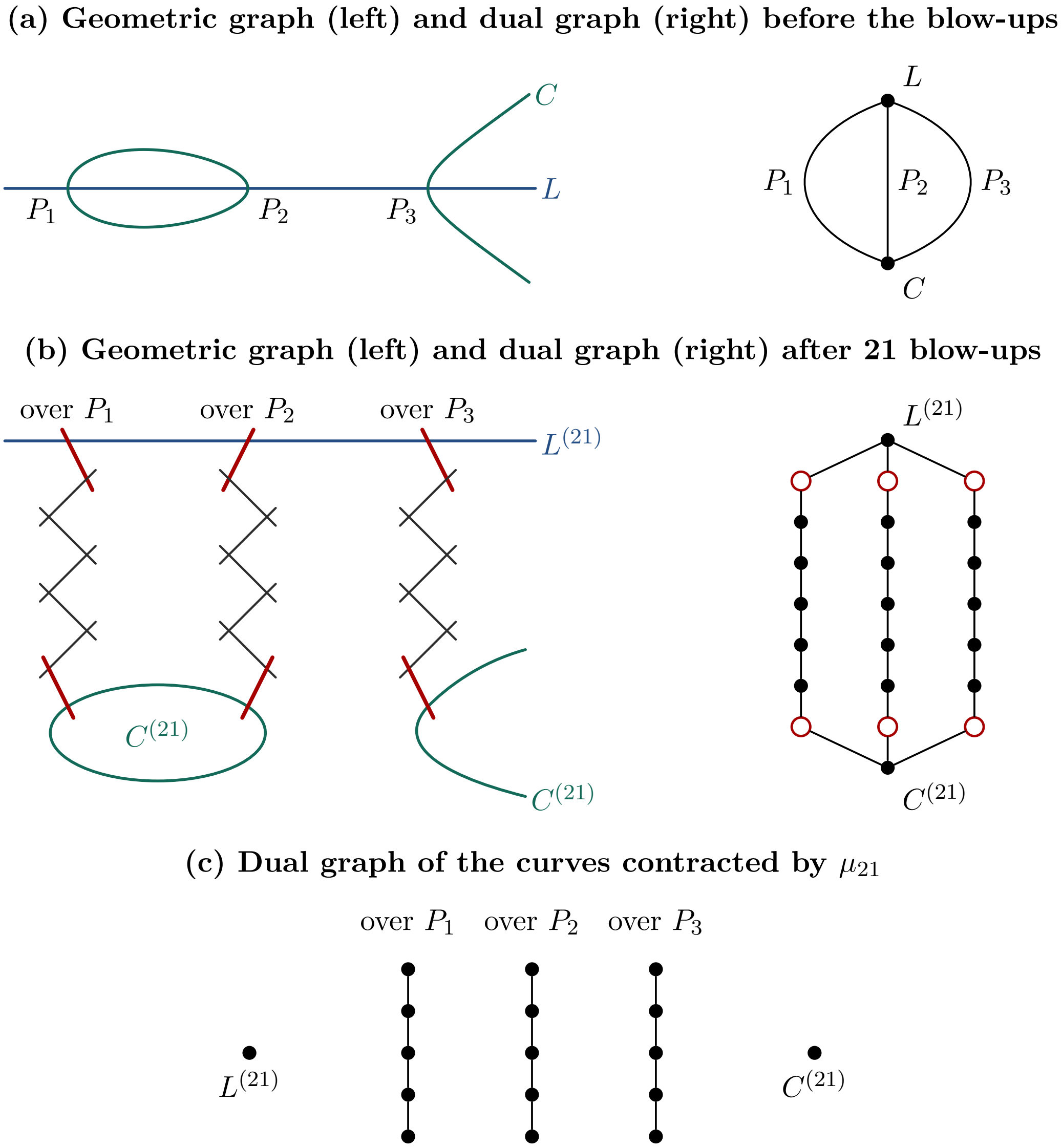

    \centering
    \CubicCombinedPanels{2}
    \par\smallskip
    \caption{The line $L$ and the cubic $C$ given by $y^2 = x^3 - x$. In the dual graphs, vertices represent curves and edges represent intersections. The six red curves in (b) correspond to the open vertices removed in (c).}
    \label{fig:cubic-line-geometry}
    \label{fig:more-simple-elliptic}
\end{figure}

\endgroup
\CubicGeometryEnd

To verify \ref{hyp:canonical-models}, we construct a boundary divisor $\Delta_m$ making $(X_m,\Delta_m)$ log canonical such that $K_{X_m} + \Delta_m$ is nef and big and has zero intersection precisely on the curves chosen for contraction in $(\pi_m^*B)_{\mathrm{red}}$. The proposition below, which follows from log abundance for surfaces, then yields a birational contraction $\mu_m \colon X_m \to Z_m$ onto a normal projective log canonical surface with ample $K_{Z_m}$. We will also use it when constructing the klt fillings in Section~\ref{uni:recipes}.

\begin{proposition}\label{prop:contract-chosen-curves}
Let $Y$ be a normal projective surface and $F_1,\ldots,F_s$ be curves in its smooth locus with negative definite intersection matrix. Let $\Delta = \sum_{j = 1}^s b_j F_j$ be the unique $\Q$-divisor satisfying $(K_Y + \Delta) \cdot F_i = 0$ for every $i$.
Suppose that $(Y,\Delta)$ is log canonical, $K_Y + \Delta$ is big, and $(K_Y + \Delta) \cdot S > 0$ for every irreducible curve $S \subset Y$ distinct from $F_1,\ldots,F_s$. Then, $K_Y + \Delta$ defines a birational contraction $\mu \colon Y \to Z$ of precisely $F_1,\ldots,F_s$. Moreover, $K_Z$ is ample and $K_Y + \Delta = \mu^*K_Z$.
\end{proposition}

\begin{proof}
It is not hard to see that $K_Y + \Delta$ is nef from the assumption, so it is semiample by log abundance \cite[Corollary~6.6]{Fujino}. Because it is also big, a sufficiently divisible multiple gives a birational contraction $\mu \colon Y \to Z$ onto a normal projective surface with $K_Y + \Delta \sim_{\Q} \mu^*H$ for some ample $\Q$-Cartier divisor $H$ on $Z$. An irreducible curve on $Y$ is contracted by $\mu$ exactly when its intersection with $K_Y + \Delta$ vanishes, so $\mu$ contracts exactly $F_1,\ldots,F_s$, implying $\mu_*\Delta = 0$. Set $K_Z := \mu_*K_Y$. Then $K_Z$ is $\Q$-Cartier and ample, with $K_Y + \Delta = \mu^*K_Z$.
\end{proof}

Denote by $L^{(m)}$ and $C^{(m)}$ the strict transforms of $L$ and $C$ on $X_m$. The initial blow-up at $P_i$ lowers both self-intersections by $1$, and the $\ell - 1$ subsequent blow-ups along each curve lower its self-intersection by another $\ell - 1$. Moreover, $L^2 = 1$ and $C^2 = 9$, so $(L^{(m)})^2 = 1 - 3\ell$ and $(C^{(m)})^2 = 9 - 3\ell$. Next, write
\[
    \Delta_m = \sum_{j=1}^s b_j F_j + b_C C^{(m)} + b_L L^{(m)}
\]
where $F_1,\ldots,F_s$ are the $\pi_m$-exceptional curves disjoint from both $C^{(m)}$ and $L^{(m)}$. Since $L^{(m)}$ is rational and $C^{(m)}$ is elliptic, the adjunction formula tells us that
\[
    \begin{aligned}
        0 &= (K_{X_m} + \Delta_m) \cdot L^{(m)} = -2 + (b_L - 1)(1 - 3\ell), \\
        0 &= (K_{X_m} + \Delta_m) \cdot C^{(m)} = (b_C - 1)(9 - 3\ell).
    \end{aligned}
\]
Thus, $b_L = 1 - 2/(3\ell - 1)$ and $b_C = 1$. Over each $P_i$, the first exceptional curve has multiplicity two in $\pi_m^*B$, and each further blow-up along either branch increases the multiplicity by one. Thus every survivor has multiplicity $\ell + 1$ and its coefficient in $(\pi_m^*B)_{\mathrm{red}} - \pi_m^*B/(\ell + 1)$ is zero. Moreover,
\[
    K_{X_m} + (\pi_m^*B)_{\mathrm{red}} - \frac{1}{\ell + 1}\pi_m^*B
    = \pi_m^*\left(K_X + \left(1 - \frac{1}{\ell + 1}\right)B\right)
\]
has zero intersection with every $F_j$. It follows that 
\[
    \left(\Delta_m - (\pi_m^*B)_{\mathrm{red}} + \frac{1}{\ell + 1}\pi_m^*B\right) \cdot F_j = 0.
\]
for every $j$. Since the matrix $(F_i \cdot F_j)$ is invertible, the coefficient of each $F_j$ in the parenthesized divisor is zero. Hence,
\[
    b_j = 1 - \frac{\ord_{F_j}(\pi_m^*B)}{\ell + 1}.
\]
for every $F_j$. Consequently,
\begin{equation}\label{eq:cubic-line-boundary-coefficients}
    \ord_F(\Delta_m) =
    \begin{cases}
        1 - \dfrac{2}{3\ell - 1}, & F = L^{(m)}, \\[4pt]
        1, & F = C^{(m)}, \\[2pt]
        1 - \dfrac{\ord_{F}(\pi_m^*B)}{\ell + 1}, & \text{F is } \pi_m\text{-exceptional}
    \end{cases}
\end{equation}
Since all coefficients lie in $[0,1]$, $X_m$ is smooth, and $(\pi_m^*B)_{\mathrm{red}}$ is SNC, $(X_m,\Delta_m)$ is log canonical. Using \eqref{eq:crepant-pullback} and $B \sim 4H$ for some ample divisor $H$, we obtain
\[
    K_{X_m} + \Delta_m \sim_{\Q}
    \frac{\ell - 3}{\ell + 1}\pi_m^*H
    + \frac{\ell - 3}{(\ell + 1)(3\ell - 1)}L^{(m)}
    + \frac{1}{\ell + 1}C^{(m)}.
\]
Because $\ell \geq 4$, all three coefficients are positive and $K_{X_m} + \Delta_m$ is big. Since each survivor meets $L^{(m)}$ or $C^{(m)}$ and $\pi_m^*H$ has positive intersection with every irreducible curve not contained in $(\pi_m^*B)_{\mathrm{red}}$, the divisor $K_{X_m} + \Delta_m$ is nef and has zero intersection precisely with the contracted curves. In addition, their intersection matrix is negative definite, so Proposition~\ref{prop:contract-chosen-curves} gives a birational contraction $\mu_m \colon X_m \to Z_m$ onto a log canonical surface with ample $K_{Z_m}$ satisfying
\begin{equation}\label{eq:cubic-line-crepant-pullback}
    K_{X_m} + \Delta_m = \mu_m^*K_{Z_m}.
\end{equation}
Every contracted curve lies in $(\pi_m^*B)_{\mathrm{red}}$, so \ref{hyp:canonical-models} holds.

For checking \ref{hyp:discrepancy-decay}, recall that $\mu_m$ contracts precisely the curves $F$ with $(K_{X_m} + \Delta_m) \cdot F = 0$. Among the components of $(\pi_m^*B)_{\mathrm{red}}$, only the last exceptional curve on each side over each $P_i$ has positive intersection with $(K_{X_m} + \Delta_m)$. These six curves are therefore the survivors and each of them has multiplicity $\ell + 1$ in $\pi_m^*B$. Hence,
\[
    \varepsilon_m = \max_{S \text{:survivor}} \frac{1}{\ord_S(\pi_m^*B)}
    = \frac{1}{\ell + 1} = \frac{6}{m + 9} \longrightarrow 0,
\]

\section{Filling isolated log canonical singularities}
\label{uni:recipes}

In this section, we construct klt fillings for isolated non-klt points of types~\textup{(2)}, \textup{(2)}$^*$, and \textup{(3)}$^*$ in Kobayashi's classification \cite[Theorem~3.1]{Kob90}. In affine Dynkin notation, the cycles in Cases 1 and 2 in Remark \ref{rem:four-lines-singularities} have types $\widetilde A_3$ and $\widetilde A_2$, respectively. A quotient cusp of type~\textup{(2)}$^*$ has graph type $\widetilde D_n$ with $n \geq 5$. For type~\textup{(3)}$^*$, the arm determinants $(2,2,2,2)$, $(3,3,3)$, $(2,4,4)$, and $(2,3,6)$ give graph types $\widetilde D_4$, $\widetilde E_6$, $\widetilde E_7$, and $\widetilde E_8$, respectively. When $B = 0$, the minimal good resolution of a point of these three types contains two exceptional curves $C$ and $C'$ meeting transversely with $A_X(C) = 0$ and $0 \leq A_X(C') < 1$. Over a simple elliptic point of type~\textup{(3)}, the exceptional divisor consists of a single smooth elliptic curve, so there is no such crossing. Alexeev and Liu approximate the volume of a log surface by volumes of birational log surfaces by successively blowing up crossings along a component of coefficient one in the crepant boundary \cite[Theorem~3.3 and Corollary~3.5]{ALAccumulation}. The exceptional divisor over each of the three singularity types above contains such a crossing. Following their blow-up scheme, we choose for each singularity type which exceptional curves to keep so that the rest contract to cyclic quotient singularities and the resulting klt models meet the hypotheses of Theorem~\ref{thm:main}.

\subsection{The blow-up sequence and the global contraction}

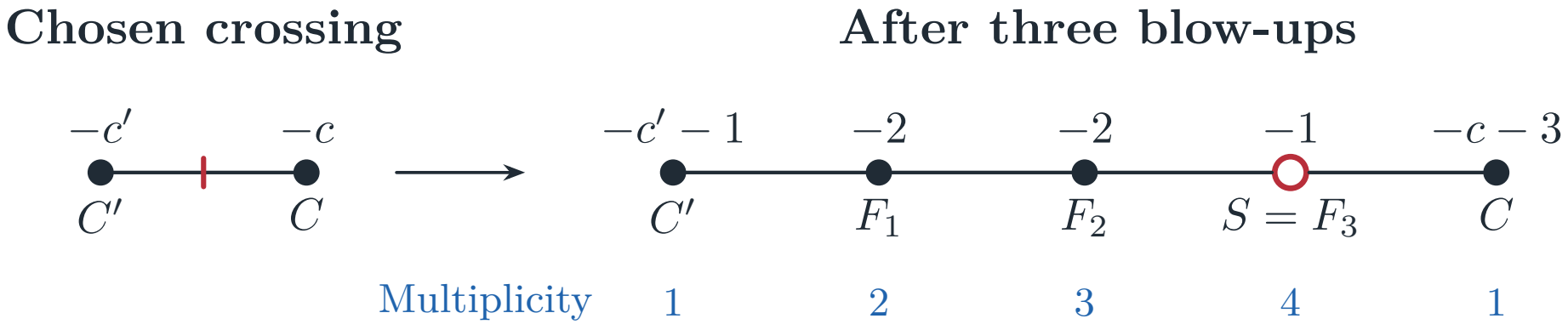
\begin{figure}[!htbp]
\centering
\begin{tikzpicture}[filling graph]
    \node[filling title] at (1.35,1.35) {Chosen crossing};
    \node[filling title] at (8.3,1.35) {After three blow-ups};

    \node[filling vertex] (Cp) at (.55,.25) {};
    \node[filling vertex] (C) at (2.15,.25) {};
    \draw[filling edge] (Cp) -- (C);
    \fillingMark{Cp}{C}

    \node[filling text,above=4pt] at (Cp) {$-c'$};
    \node[filling text,above=4pt] at (C) {$-c$};
    \node[filling text,below=4pt] at (Cp) {$C'$};
    \node[filling text,below=4pt] at (C) {$C$};

    \draw[filling arrow] (2.85,.25) -- (3.85,.25);

    \foreach \name/\x/\wt/\lab/\mult in {
        A/5.00/{-c' - 1}/{C'}/1,
        B/6.60/{-2}/{F_1}/2,
        D/8.20/{-2}/{F_2}/3,
        F/11.40/{-c - 3}/{C}/1
    }{
        \node[filling vertex] (\name) at (\x,.25) {};
        \node[filling text,above=4pt] at (\name) {$\wt$};
        \node[filling text,below=4pt] at (\name) {$\lab$};
        \node[filling number] at (\x,-.76) {$\mult$};
    }

    \node[filling survivor] (S) at (9.80,.25) {};
    \node[filling text,above=4pt] at (S) {$-1$};
    \node[filling text,below=4pt] at (S) {$S = F_3$};
    \node[filling number] at (9.80,-.76) {$4$};
    \node[filling number,anchor=east] at (4.42,-.76) {Multiplicity};

    \draw[filling edge] (A) -- (B) -- (D) -- (S) -- (F);
\end{tikzpicture}
\caption{Three blow-ups at the marked crossing following $C$.}
\label{fig:filling-crossing}
\end{figure}

Take $B = 0$, so $\widetilde B$ is just the reduced exceptional divisor of $f$. At a crossing of two components $C$ and $C'$ of $\widetilde B$ over $p \in \Sigma_{\mathrm{nklt}}$, blow up the intersection point and then perform $k - 1$ further blow-ups at the point where the strict transform of $C$ meets the newest exceptional curve. Denote the final exceptional curve by $S$, and let $\pi_m \colon X_m \to \widetilde X$ be the composition of all chosen blow-ups. Along $S$, the pullbacks $\pi_m^*C$ and $\pi_m^*C'$ have multiplicities $k$ and $1$, which gives $\ord_S(\pi_m^*\widetilde B) = k + 1$ and
\begin{equation}\label{uni:cutweights}
    A_X(S) = kA_X(C) + A_X(C').
\end{equation}
Figure~\ref{fig:filling-crossing} illustrates the sequence for $k = 3$. The upper labels give the self-intersection numbers and the bottom row gives the multiplicities in $\pi_m^*\widetilde B$. 

Over each $p \in \Sigma_{\mathrm{nklt}}$, we keep the last exceptional curve over each chosen crossing and contract all other components of $(f \circ \pi_m)^{-1}(p)$. Let $\Delta_m$ be the $\Q$-divisor supported on the curves chosen for contraction and determined by $(K_{X_m} + \Delta_m) \cdot D = 0$ for every such curve $D$. The intersection matrix in each fiber is negative definite, so these equations determine $\Delta_m$ uniquely. To apply Proposition~\ref{prop:contract-chosen-curves} and obtain a contraction $\mu_m \colon (X_m,\Delta_m) \to (Z_m,0)$ satisfying \ref{hyp:canonical-models}, we also need $(K_{X_m} + \Delta_m) \cdot S > 0$ for every survivor $S$. For each curve $D$ chosen for contraction, write $A_{Z_m}(D) := 1 - \ord_D(\Delta_m)$. Later, we will show that it coincides with the log discrepancy of $D$ over $Z_m$ after constructing $\mu_m$.

Fix $p \in \Sigma_{\mathrm{nklt}}$ and consider one of the chains chosen for contraction over $p$, which contracts to a cyclic quotient singularity. Denote the contracted chain by $[c_1,\ldots,c_\ell]$, where $C_1,\ldots,C_\ell$ are smooth rational curves in the chain and $C_i^2 = -c_i \leq -2$. A string of $j$ consecutive $(-2)$-curves is written as $j \times 2$. Suppose that the survivor $S$ meets the contracted curves transversely at exactly two points on $C_i$ and $C_j$, respectively. Since the survivor $S$ is a $(-1)$-rational curve, the adjunction formula gives $K_{X_m} \cdot S = -1$. Therefore,
\begin{equation}\label{uni:twoneighbours}
    (K_{X_m} + \Delta_m) \cdot S = 1 - A_{Z_m}(C_i) - A_{Z_m}(C_j).
\end{equation}
Formula~\eqref{uni:twoneighbours} tests positivity on a survivor using the discrepancies of its two neighbors. When $S$ is the only survivor over $p$, the following lemma computes $(K_{X_m} + \Delta_m) \cdot S$ in terms of $A_X(S)$ and the intersection matrices of the exceptional curves.

\begin{lemma}\label{uni:onecut}
Suppose that $S$ is the only survivor over $p$. Let $H$ be the negative of the intersection matrix of the components of $f^{-1}(p)$ on $\widetilde X$ and $N$ be the negative of the intersection matrix of the curves $C_1,\ldots,C_\ell$ chosen for contraction over $p$ on $X_m$. Then
\begin{equation}\label{uni:schur}
    (K_{X_m} + \Delta_m) \cdot S = \bigl(1 - A_X(S)\bigr)\frac{\det H}{\det N}.
\end{equation}
In particular, the intersection is positive precisely when $A_X(S) < 1$. 
\end{lemma}

\begin{proof}
\textcolor{black}{Let $M$ denote the negative intersection matrix of $C_1,\ldots,C_\ell,S$ on $X_m$, taken in that order. For a single blow-up $\sigma$ over $p$ with exceptional curve $F$, write $D_1,\ldots,D_s$ for the fiber components prior to $\sigma$. With respect to the basis $\{\sigma^*D_1,\ldots,\sigma^*D_s,F\}$, the negative intersection matrix takes the block-diagonal form
\[
    \begin{pmatrix}
        (-D_i \cdot D_j)_{1 \leq i,j \leq s} & 0 \\
        0 & 1
    \end{pmatrix}.
\]
Re-index the components so that $D_1$ and $D_2$ meet at the center of $\sigma$. Passing to the basis $\{\sigma^*D_1 - F,\sigma^*D_2 - F,\sigma^*D_3,\ldots,\sigma^*D_s,F\}$ of irreducible components in the new fiber replaces the first two total transforms with their strict transforms.} This transition matrix has determinant one, so the determinant of the negative intersection matrix remains invariant under each blow-up, and repeating this across all blow-ups over $p$ gives $\det M = \det H$. Let $v$ be the column vector whose entries are the coefficients of $(f \circ \pi_m)^*K_X - (K_{X_m} + \Delta_m)$ along $C_1,\ldots,C_\ell,S$. Then,
\[
    Mv = (0,\ldots,0,(K_{X_m} + \Delta_m) \cdot S)^t.
\]
Since $\ord_S(\Delta_m) = 0$, the last entry of $v$ is $1 - A_X(S)$. By the cofactor formula, the bottom-right entry of $M^{-1}$ is $\det N/\det M$. Multiplying by $M^{-1}$ and comparing the last entries yields \eqref{uni:schur}. 
\end{proof}
\begin{remark}
    Recall the divisor $H_m$ from the proof of Lemma \ref{lem:divisor-squeeze}. $H_m$ is effective and $H_m \cdot S < 0$, so $\ord_S(H_m) = 1 - A_X(S) > 0$ and hence $A_X(S) < 1$ is necessary for every survivor $S$ over $p$ regardless of the number of survivors. This also explains why the blow-ups must follow a curve $C$ with $A_X(C) = 0$. Otherwise \eqref{uni:cutweights} forces $A_X(S) = kA_X(C) + A_X(C') \geq 1$ if $k$ is large enough.
\end{remark}
We now use these local intersection calculations to construct the model. Suppose that the curves chosen for contraction form disjoint chains of smooth rational curves of self-intersection at most $-2$ and $(K_{X_m} + \Delta_m) \cdot S > 0$ for every survivor $S$. Let the minimum length of the blow-up sequences tend to infinity with $m$. To apply Proposition~\ref{prop:contract-chosen-curves}, we first verify bigness and positivity on curves outside the exceptional fibers. Take $G \geq \widetilde B$ from Section~\ref{sec:volume-squeeze} and fix a small rational $t > 0$ such that $f^*K_X - tG$ is ample. Near the fiber $(f \circ \pi_m)^{-1}(p)$, write
\begin{equation}\label{eq:fiber-divisor-difference}
    K_{X_m} + \Delta_m - \pi_m^*(f^*K_X - tG)
    = \sum_{i=1}^{\ell} b_i C_i + \sum_{S\text{ over }p} b_S S.
\end{equation}
where the second sum runs over the survivors over $p$. Recall that $\ord_S(\pi_m^*\widetilde B) = k + 1$ if $S$ is the survivor of a sequence of $k$ blow-ups. Since $\ord_S(\Delta_m) = 0$ and the minimum length of the blow-up sequences tends to infinity,
\[
    b_S = t\ord_S(\pi_m^*G) - (1 - A_X(S))
    \geq t\ord_S(\pi_m^*\widetilde B) - 1
    = t(k + 1) - 1 \geq 0
\]
for every survivor when $m$ is sufficiently large. In addition, $(K_{X_m} + \Delta_m)\cdot C_i = 0$ for each curve $C_i$ chosen for contraction over $p$, so intersecting \eqref{eq:fiber-divisor-difference} with $C_i$ and rearranging gives
\[
    \sum_j (-C_i\cdot C_j)b_j
    = \pi_m^*(f^*K_X - tG)\cdot C_i + \sum_S b_S(S\cdot C_i) \geq 0.
\]
Since $(-C_i \cdot C_j)^{-1}$ has nonnegative entries, every $b_i$ is nonnegative. Thus the difference in \eqref{eq:fiber-divisor-difference} is effective and supported on the exceptional fibers. It follows that $K_{X_m} + \Delta_m$ is big and has positive intersection with every irreducible curve outside these fibers, since $\pi_m^*(f^*K_X - tG)$ has both properties. Within the fibers, the intersection is positive on the survivors by assumption and zero on the chosen curves by definition. 

Fix one chain $[c_1,\ldots,c_\ell]$. By adjunction formula, $K_{X_m} \cdot C_i = c_i - 2$, so the defining equations $(K_{X_m} + \Delta_m) \cdot C_i = 0$ give 
\begin{equation}\label{uni:chain}
    c_i A_{Z_m}(C_i) = A_{Z_m}(C_{i - 1}) + A_{Z_m}(C_{i + 1})
\end{equation}
for $1 \leq i \leq \ell$, where we formally assign $A_{Z_m}(C_0) = A_{Z_m}(C_{\ell + 1}) = 1$. Next, we show that $0 < A_{Z_m}(C_i) \leq 1$ for every $i$. By contradiction, assume that $\min_{1 \leq i \leq \ell} A_{Z_m}(C_i) \leq 0$ and let $i_0$ be the first index attaining the minimum. Then, \eqref{uni:chain} gives
\[
    2A_{Z_m}(C_{i_0}) < A_{Z_m}(C_{i_0 - 1}) + A_{Z_m}(C_{i_0 + 1}) = c_{i_0}A_{Z_m}(C_{i_0}) \leq 2A_{Z_m}(C_{i_0}),
\]
This contradiction proves that $A_{Z_m}(C_i) > 0$ for every $i$. Using a similar argument for the maximum proves $A_{Z_m}(C_i) \leq 1$. Thus $0 < A_{Z_m}(C_i) \leq 1$ for every $i$, so the coefficients of $\Delta_m$ along each chain lie in $[0,1)$. 

Since $\Delta_m$ has SNC support in the smooth locus and $X_m$ is klt elsewhere, $(X_m,\Delta_m)$ is klt. Proposition \ref{prop:contract-chosen-curves} then yields a birational contraction $\mu_m \colon X_m \to Z_m$ satisfying \ref{hyp:canonical-models}. The other two hypotheses follow from the construction, so these klt fillings converge in the pointed Gromov--Hausdorff sense and smoothly away from the singularities. In the next three subsections, we will specify the blow-up choices for cusps, quotients of cusps, and quotients of simple elliptic singularities. 

\subsection{Cusps}

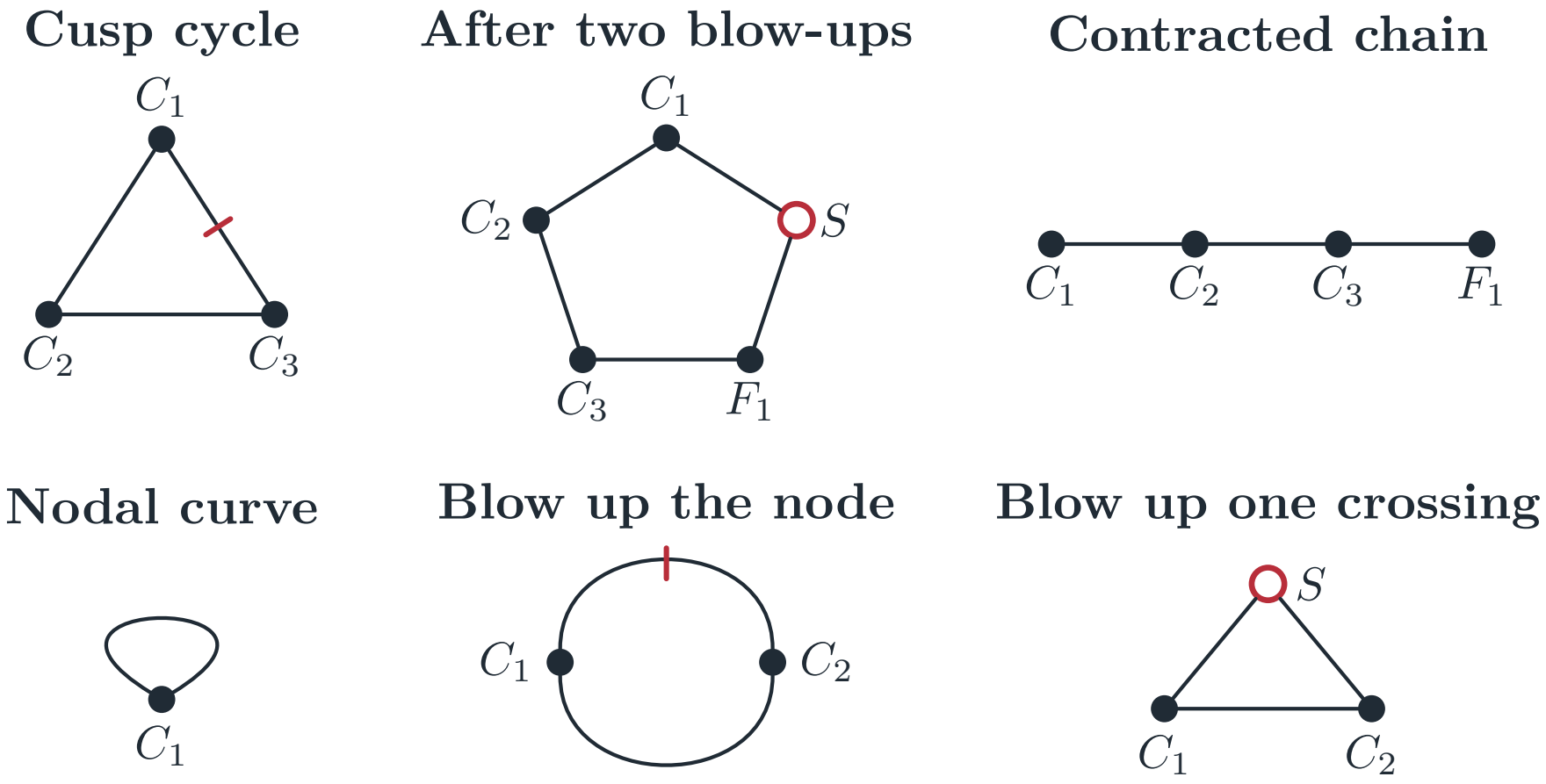
\begin{figure}[htbp]
\centering
\begin{tikzpicture}[filling graph]
    \node[filling title] at (1.45,1.59) {Cusp cycle};
    \node[filling title] at (5.25,1.59) {After two blow-ups};
    \node[filling title] at (9.78,1.59) {Contracted chain};

    \begin{scope}[shift={(1.45,0)}]
        \node[filling vertex] (A) at (0,.79) {};
        \node[filling vertex] (B) at (-.85,-.53) {};
        \node[filling vertex] (D) at (.85,-.53) {};
        \draw[filling edge] (A) -- (B) -- (D) -- (A);
        \fillingMark{D}{A}
        \node[filling text,above=3pt] at (A) {$C_1$};
        \node[filling text,below=3pt] at (B) {$C_2$};
        \node[filling text,below=3pt] at (D) {$C_3$};
    \end{scope}

    \begin{scope}[shift={(5.25,0)}]
        \node[filling vertex] (A) at (0,.8) {};
        \node[filling vertex] (B) at (-.98,.18) {};
        \node[filling vertex] (D) at (-.63,-.87) {};
        \node[filling vertex] (F) at (.63,-.87) {};
        \node[filling survivor] (S) at (.98,.18) {};
        \draw[filling edge] (A) -- (B) -- (D) -- (F) -- (S) -- (A);
        \node[filling text,above=3pt] at (A) {$C_1$};
        \node[filling text,left=3pt] at (B) {$C_2$};
        \node[filling text,below=3pt] at (D) {$C_3$};
        \node[filling text,below=3pt] at (F) {$F_1$};
        \node[filling text,right=3pt] at (S) {$S$};
    \end{scope}

    \begin{scope}[shift={(8.15,0)}]
        \foreach \name/\x/\lab in {
            A/0/{C_1}, B/1.08/{C_2},
            D/2.16/{C_3}, F/3.24/{F_1}
        }{
            \node[filling vertex] (\name) at (\x,0) {};
            \node[filling text,below=3pt] at (\name) {$\lab$};
        }
        \draw[filling edge] (A) -- (B) -- (D) -- (F);
    \end{scope}

    \begin{scope}[shift={(0,-3.28)}]
        \node[filling title] at (1.45,1.31) {Nodal curve};
        \node[filling title] at (5.25,1.31) {Blow up the node};
        \node[filling title] at (9.78,1.31) {Blow up one crossing};

        \node[filling vertex] (N) at (1.45,-.15) {};
        \draw[filling edge]
            (N) .. controls +(-1.30,.80) and +(1.30,.80) .. (N);
        \node[filling text,below=4pt] at (N) {$C_1$};

        \node[filling vertex] (A) at (4.45,.13) {};
        \node[filling vertex] (J) at (6.05,.13) {};
        \draw[filling edge] (A) .. controls +(0,1) and +(0,1) .. (J);
        \draw[filling edge] (A) .. controls +(0,-1) and +(0,-1) .. (J);
        \draw[filling mark] (5.25,.76) -- (5.25,.99);
        \node[filling text,left=4pt] at (A) {$C_1$};
        \node[filling text,right=4pt] at (J) {$C_2$};

        \node[filling vertex] (A) at (9,-.22) {};
        \node[filling vertex] (J) at (10.56,-.22) {};
        \node[filling survivor] (S) at (9.78,.72) {};
        \draw[filling edge] (A) -- (S) -- (J) -- (A);
        \node[filling text,below=4pt] at (A) {$C_1$};
        \node[filling text,below=4pt] at (J) {$C_2$};
        \node[filling text,right=4pt] at (S) {$S$};
    \end{scope}
\end{tikzpicture}
\caption{Blow-ups of the cusp cycle in Case 2 of the four-line examples (top) and of a nodal cusp (bottom).}
\label{fig:filling-cusp}
\end{figure}

\textcolor{black}{On the minimal good resolution $\widetilde X$, let $C_1,\ldots,C_\ell$ denote the components of the exceptional cycle over a cusp $p$ of type~\textup{(2)}, indexed in cyclic order with $C_i^2 = -c_i$. Every $C_i$ is a smooth rational curve intersecting the rest of the cycle transversely in two points. Performing the construction above at a crossing of $C_\ell$ and $C_1$, with the subsequent blow-ups taken along $C_1$, leaves the chain
\[
    [c_1 + k,c_2,\ldots,c_{\ell - 1},c_\ell + 1,(k - 1) \times 2]
\]
to be contracted. When the cycle is nodal, blowing up the node first produces a cycle of two rational curves, and iterating the remaining blow-ups leaves the chain $[c_1 + k,k \times 2]$ for contraction. Because $S$ is the unique curve over $p$ surviving the contraction and $A_X(S) = 0$ by \eqref{uni:cutweights}, Lemma~\ref{uni:onecut} implies $(K_{X_m} + \Delta_m) \cdot S > 0$.} For example, let $X$ be a four-line surface from Case 2 in Remark~\ref{rem:four-lines-singularities}. The strict transforms of $L_2$, $L_3$, and $L_4$ form the cycle $C_1, C_2, C_3$ over its cusp on the resolution. The upper row of Figure~\ref{fig:filling-cusp} illustrates two blow-ups over $C_1 \cap C_3$ following $C_1$. Keeping the last exceptional curve leaves the chain $[c_1 + 2,c_2,c_3 + 1,2]$ for contraction. For all sufficiently large $k$, the filling $Z_k$ replaces the cusp by a cyclic quotient singularity.

The lower row illustrates the same construction for a nodal cusp. Blowing up the node produces a $(-1)$-curve meeting the strict transform at two points. The next blow-up takes place at one of these crossings and preserves the other.

\subsection{Quotients of cusps}

Over a quotient cusp $p$ of type~\textup{(2)}$^*$, the minimal good resolution has a central chain of smooth rational curves $C_1,\ldots,C_\ell$ with $C_i^2 = -c_i \leq -2$, together with two terminal $(-2)$-curves meeting each end \cite[Theorem~3.1]{Kob90}. Label the four terminal curves so that $F_1,F_2$ meet $C_1$ and $F_3,F_4$ meet $C_\ell$. Write 
\[
    f^*K_X - K_{\widetilde X} = \sum_{i=1}^\ell x_i C_i + \sum_{j=1}^4 y_j F_j
\]
Intersecting the equation with the four terminal curves gives $y_1 = y_2 = x_1/2$ and $y_3 = y_4 = x_\ell/2$. Substituting these values into the intersection equations for the central curves gives
\[
    \begin{aligned}
        (c_1 - 1)x_1 - x_2 &= c_1 - 2, \\
        -x_{i - 1} + c_i x_i - x_{i + 1} &= c_i - 2
            && (1 < i < \ell), \\
        -x_{\ell - 1} + (c_\ell - 1)x_\ell &= c_\ell - 2.
    \end{aligned}
\]
In each row, the right-hand side is the sum of the coefficients on the left. Thus, $x_i = 1$ for every $i$ solves the system and hence $y_j = 1/2$ for every $j$. The exceptional intersection matrix is negative definite, so this solution is unique. Hence near $f^{-1}(p)$,
\[
    f^*K_X - K_{\widetilde X}
    = \sum_{i = 1}^{\ell} C_i + \frac12 \sum_{j = 1}^{4} F_j.
\]
Consequently, $A_X(C_i) = 0$ and $A_X(F_j) = 1/2$. Also, at least one $ c_i$ must be greater than 2. Otherwise, if every $c_i = 2$, the system would be homogeneous, and the zero vector would also be a solution, contradicting uniqueness.

Choose one crossing at each end of the central chain, say $F_1 \cap C_1$ and $F_3 \cap C_\ell$. For each chosen crossing $F \cap C$, blow it up once, perform $k_F - 1$ further blow-ups following $C$ and keep the last exceptional curve $S_F$. The strict transforms of $F_2,C_1,\ldots,C_\ell,F_4$ form the middle chain chosen for contraction. On the $F$ side of $S_F$, the outer chain has weights $[3,(k_F - 1) \times 2]$. By \eqref{uni:chain}, its component meeting $S_F$ has log discrepancy $2k_F/(2k_F + 1)$ and then \eqref{uni:twoneighbours} says
\begin{equation}\label{uni:forktest}
    (K_{X_m} + \Delta_m) \cdot S_F
    = 1 - \frac{2k_F}{2k_F + 1} - A_{Z_m}(C)
    = \frac{1}{2k_F + 1} - A_{Z_m}(C).
\end{equation}

\begin{proposition}\label{uni:equalforks}
If the blow-up sequences at $F_1 \cap C_1$ and $F_3 \cap C_\ell$ have the same length, namely $k_{F_1} = k_{F_3} = k$, then $K_{X_m} + \Delta_m$ has positive intersection with both $S_{F_1}$ and $S_{F_3}$.
\end{proposition}

\begin{proof}
The middle contracted chain is $[2,c_1 + k,c_2,\ldots,c_{\ell - 1},c_\ell + k,2]$. Let $N$ be the negative of its intersection matrix and put
\[
    \mathbf{a} = \bigl(A_{Z_m}(F_2),A_{Z_m}(C_1),\ldots,A_{Z_m}(C_\ell),A_{Z_m}(F_4)\bigr)^t.
\]
By \eqref{uni:forktest}, it suffices to show that $A_{Z_m}(C_1)$ and $A_{Z_m}(C_\ell)$ are both less than $(2k + 1)^{-1}$. To achieve this, set 
\[
    \mathbf{u} = \frac{1}{2k + 1}(k + 1,1,\ldots,1,k + 1)^t
\]
By \eqref{uni:chain}, $N\mathbf{a} = (1,0,\ldots,0,1)^t$. Multiplying $\mathbf{u}$ by $N$ and subtracting gives
\[
    N(\mathbf{u} - \mathbf{a}) = \frac{1}{2k + 1}(0,c_1 - 2,\ldots,c_\ell - 2,0)^t.
\]
Every $c_i \geq 2$ and at least one $c_i > 2$. Since every entry of $N^{-1}$ is positive, so is every entry of $\mathbf{u} - \mathbf{a}$. This leads to $A_{Z_m}(C_i) < (2k + 1)^{-1}$ for each $i$, as desired.
\end{proof}
\begin{figure}[htbp]
\centering
\pgfmathsetlengthmacro{\cuspXUnit}{min(1cm, .0665 * \linewidth)}
\begin{tikzpicture}[
    x = \cuspXUnit, y = 1cm, scale = .95,
    vertex/.style = {circle, fill = black, inner sep = 0pt, minimum size = 4.5pt},
    survivor/.style = {vertex, draw = red!65!black, fill = white, line width = .9pt, minimum size = 6pt},
    link/.style = {draw = black, line width = .65pt, line cap = round},
    tick/.style = {draw = red!65!black, line width = 1.15pt, line cap = round},
    lab/.style = {font = \small, inner sep = 2pt},
    panel/.style = {font = \small\bfseries}
]
    \node[panel] at (0,1.95) {Two chosen crossings};

    \draw[link] (-.76,0) -- (.76,0);
    \foreach \side/\central/\upperIndex/\lowerIndex/\weight/\nameAnchor in {-1/1/1/2/{-2}/west,1/2/3/4/{-3}/east} {
        \begin{scope}[shift = {({\side * .76},0)}]
            \draw[link] ({1.00 * \side},.94) -- (0,0) -- ({1.00 * \side},-.94);
            \draw[tick] ({.50 * \side - .055}, {.47 + .065 * \side})
                -- ({.50 * \side + .055}, {.47 - .065 * \side});
            \node[vertex] at (0,0) {};
            \node[lab, above = 4pt, xshift = {-\side * 2.5pt}] at (0,0) {$C_{\central}$};
            \node[lab, below = 4pt, xshift = {-\side * 2.5pt}] at (0,0) {$\weight$};
            \node[vertex] at ({1.00 * \side},.94) {};
            \node[lab, anchor = \nameAnchor] at ({.85 * \side},.94) {$F_{\upperIndex}$};
            \node[lab, above = 4pt] at ({1.00 * \side},.94) {$-2$};
            \node[vertex] at ({1.00 * \side},-.94) {};
            \node[lab, anchor = \nameAnchor] at ({.85 * \side},-.94) {$F_{\lowerIndex}$};
            \node[lab, below = 4pt] at ({1.00 * \side},-.94) {$-2$};
        \end{scope}
    }

    \begin{scope}[shift = {(8.85,0)}]
        \node[panel] at (0,1.95) {After two blow-ups at each crossing};
        \draw[link] (-.76,0) -- (.76,0);
        \foreach \side/\upperIndex/\weight in {-1/1/{-4},1/3/{-5}} {
            \begin{scope}[shift = {({\side * .76},0)}]
                \coordinate (base) at (0,0);
                \coordinate (kept) at ({.87 * \side},.44);
                \coordinate (first) at ({1.74 * \side},.78);
                \coordinate (tip) at ({2.61 * \side},.99);
                \coordinate (lower) at ({1.00 * \side},-.94);
                \draw[link] (lower) -- (base) -- (kept) -- (first) -- (tip);
                \foreach \point in {base,first,tip,lower}
                    \node[vertex] at (\point) {};
                \node[survivor] at (kept) {};
                \node[lab, below = 4pt, xshift = {-\side * 2.5pt}] at (base) {$\weight$};
                \node[lab, above = 4pt] at (kept) {$-1$};
                \node[lab, below = 4pt] at (kept) {$S_{F_{\upperIndex}}$};
                \node[lab, above = 4pt] at (first) {$-2$};
                \node[lab, above = 4pt] at (tip) {$-3$};
                \node[lab, below = 4pt] at (lower) {$-2$};
            \end{scope}
        }
    \end{scope}
\end{tikzpicture}
\caption{A quotient cusp with central chain $[2,3]$.}
\label{fig:filling-quotient-cusp}
\end{figure}
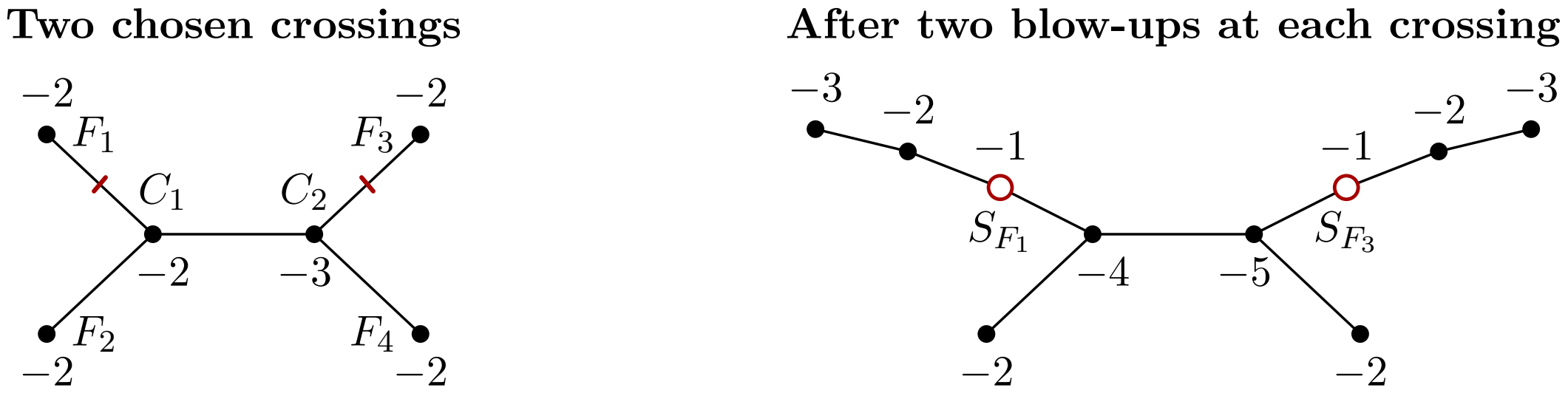

\subsection{Quotients of simple elliptic singularities}

Over a singularity of type~\textup{(3)}$^*$, the exceptional fiber on the minimal good resolution consists of a central rational curve $E_0$ with $E_0^2 = -b$ and three or four arms. Let $\nu$ be the number of arms. Within each arm, we order the curves starting from the component $F_j$ that meets $E_0$ and write $N_j$ for the negative intersection matrix of the $j$th arm with $n_j := \det N_j$. By \cite[Theorem~3.1]{Kob90}, we may index the arms so that
\[
    (n_1,\ldots,n_\nu) \in \{(2,2,2,2),(3,3,3),(2,4,4),(2,3,6)\}.
\]
Fix $j \in \{1,\ldots,\nu\}$ and write $C_1,\ldots,C_{\ell_j}$ for the curves in the $j$th arm, numbered from $C_1 = F_j$ to the outer tip. Put $\mathbf{a}_j = (A_X(C_1),\ldots,A_X(C_{\ell_j}))^t$. Intersecting $f^*K_X$ with each $C_i$ gives 
\[
    N_j \mathbf{a}_j = 
    \begin{cases}
        A_X(E_0) + 1, & \ell_j = 1  \\[0.2cm]
        (A_X(E_0), 1)^t, & \ell_j =2 \\[0.2cm]
        (A_X(E_0), 0, \dots, 0, 1)^t, & \ell_j > 2 
    \end{cases}
\]
Hence, taking the first component of $\mathbf{a}_j$ gives
\begin{equation}\label{eq:star-first-curve-discrepancy}
    A_X(F_j) = A_X(C_1) = (N_j^{-1})_{11} A_X(E_0) + (N_j^{-1})_{1,\ell_j} = \frac{d_j A_X(E_0) + 1}{n_j}.
\end{equation}
where $d_j$ is the determinant obtained by deleting the first row and column of $N_j$, with the empty determinant equal to one. The last equality follows from the cofactor formula, which yields that $(N_j^{-1})_{11} = d_j/n_j$ and $(N_j^{-1})_{1,\ell_j} = 1/n_j$. We now order the components of the entire fiber starting with $E_0$, followed by the arms one after another for $j = 1,\ldots,\nu$, where the curves within each arm are arranged from $F_{j}$ to its outer tip. Since $E_0$ meets only the first curve of each arm, the negative intersection matrix is
\[
    H =
    \begin{pmatrix}
        b & -e_1^t & \cdots & -e_1^t \\
        -e_1 & N_1 & & 0 \\
        \vdots & & \ddots & \\
        -e_1 & 0 & & N_\nu
    \end{pmatrix},
\]
Here, each $e_1$ denotes $(1, 0, \ldots, 0)^t$, whose dimension equals the number of curves in the corresponding arm. Put $N = \operatorname{diag}(N_1,\ldots,N_\nu)$ and let $e$ be the column vector whose $j$th block is the first standard basis vector of the $j$th arm. Then,
\[
    \begin{pmatrix}
        1 & e^t N^{-1} \\
        0 & I
    \end{pmatrix} H 
    =
    \begin{pmatrix}
        b - e^t N^{-1}e & 0 \\
        -e & N
    \end{pmatrix}
    =
    \begin{pmatrix}
        b - \sum_{j = 1}^{\nu} d_j / n_j & 0 \\
        -e & N
    \end{pmatrix}
\]
The leftmost matrix has determinant one, so 
\[
    \det H = \left(b - \sum_{j = 1}^{\nu} \frac{d_j}{n_j}\right)\prod_{j = 1}^{\nu} n_j.
\]
Since $H$ is positive definite and each $n_j > 0$, it follows that
\begin{equation}\label{uni:starnegative}
    b - \sum_{j = 1}^{\nu} \frac{d_j}{n_j} > 0.
\end{equation}
Write $f^*K_X = K_{\widetilde X} + \bigl(1 - A_X(E_0)\bigr)E_0 + \sum_D \bigl(1 - A_X(D)\bigr)D$, where the sum runs over all irreducible curves in the arms. In the sum, only $F_1,\ldots,F_\nu$ meet $E_0$, each transversely once, so
\[
    \begin{aligned}
        0 = f^*K_X \cdot E_0
        &= (b - 2) - b\bigl(1 - A_X(E_0)\bigr) + \sum_{j = 1}^{\nu}\bigl(1 - A_X(F_j)\bigr) \\
        &= b A_X(E_0) + \nu - 2 - \sum_{j = 1}^{\nu} A_X(F_j).
    \end{aligned}
\]
Substituting \eqref{eq:star-first-curve-discrepancy} for $A_X(F_j)$ gives
\[
    b A_X(E_0) = 2 - \nu + A_X(E_0)\sum_{j = 1}^{\nu}\frac{d_j}{n_j} + \sum_{j = 1}^{\nu}\frac{1}{n_j}.
\]
The last sum equals $1$ for each three-arm tuple and $2$ for the four-arm tuple, so it equals $\nu - 2$ in every case. Thus,
\[
    \left(b - \sum_{j = 1}^{\nu}\frac{d_j}{n_j}\right) A_X(E_0) = 0.
\]
By \eqref{uni:starnegative}, $A_X(E_0) = 0$ and hence $A_X(F_j) = 1 / n_j$. 

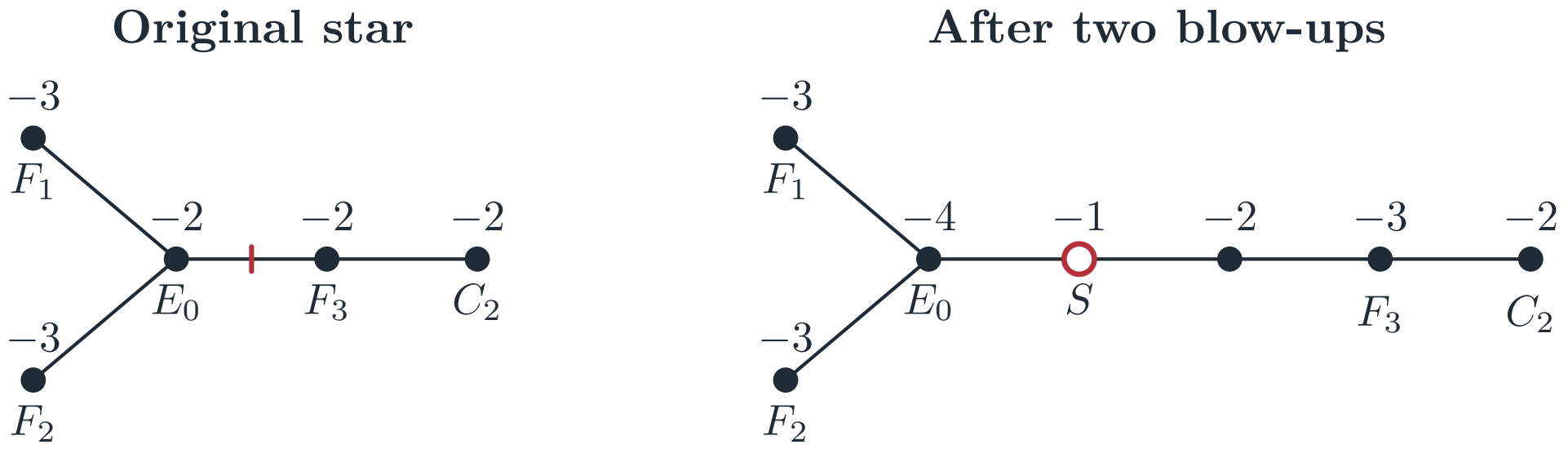
\begin{figure}[htbp]
\centering
\begin{tikzpicture}[filling graph, x = 1cm, y = 1cm]
    \node[filling title] at (.7,1.85) {Original star};
    \node[filling title] at (7.95,1.85) {After two blow-ups};

    \foreach \origin/\weight in {0/-2,6.10/-4} {
        \begin{scope}[shift = {(\origin,0)}]
            \draw[filling edge] (-1.16,.98) -- (0,0) -- (-1.16,-.98);
            \node[filling vertex] (central) at (0,0) {};
            \node[filling text,above = 4pt] at (central) {$\weight$};
            \node[filling text,below = 4pt] at (central) {$E_0$};
            \foreach \y/\i in {.98/1,-.98/2} {
                \node[filling vertex] (tip) at (-1.16,\y) {};
                \node[filling text,above = 4pt] at (tip) {$-3$};
                \node[filling text,below = 4pt] at (tip) {$F_{\i}$};
            }
        \end{scope}
    }

    \draw[filling edge] (0,0) -- (2.44,0);
    \draw[filling mark] (.61,-.10) -- (.61,.10);
    \foreach \x/\name in {1.22/F_3,2.44/C_2} {
        \node[filling vertex] (curve) at (\x,0) {};
        \node[filling text,above = 4pt] at (curve) {$-2$};
        \node[filling text,below = 4pt] at (curve) {$\name$};
    }

    \begin{scope}[shift = {(6.10,0)}]
        \draw[filling edge] (0,0) -- (4.88,0);
        \node[filling survivor] (survivor) at (1.22,0) {};
        \node[filling text,above = 4pt] at (survivor) {$-1$};
        \node[filling text,below = 4pt] at (survivor) {$S$};
        \foreach \x/\weight in {2.44/-2,3.66/-3,4.88/-2} {
            \node[filling vertex] (curve) at (\x,0) {};
            \node[filling text,above = 4pt] at (curve) {$\weight$};
        }
        \node[filling text,below = 6.7pt] at (3.66,0) {$F_3$};
        \node[filling text,below = 6.7pt] at (4.88,0) {$C_2$};
    \end{scope}
\end{tikzpicture}
\caption{Two blow-ups at $E_0 \cap F_3$ following $E_0$.}
\label{fig:filling-three-arm-star}
\end{figure}

To construct a klt filling of a three-arm star, it suffices to apply the blow-up sequence over a crossing of $E_0$ and $F_j$, say $E_0 \cap F_3$, following $E_0$ and keeping the last exceptional curve $S$. Write $k$ for the length of the sequence. By \eqref{uni:cutweights}, $A_X(S) = A_X(F_3) = 1 / n_3 < 1$. Since $S$ is the only survivor over the point, Lemma \ref{uni:onecut} gives $(K_{X_m} + \Delta_m) \cdot S > 0$. Figure \ref{fig:filling-three-arm-star} shows the case $k = 2$ for the star with arms $[3]$, $[3]$, and $[2,2]$, with the blown-up crossing on the $[2,2]$ arm. 

\begin{figure}[htbp]
\centering
\pgfmathsetlengthmacro{\panelOffset}{min(7.25cm, .55 * \linewidth)}
\begin{tikzpicture}[
    x = .92cm, y = 1cm,
    star vertex/.style = {circle, fill = black, inner sep = 0pt, minimum size = 4.5pt},
    star survivor/.style = {star vertex, draw = red!65!black, fill = white, line width = .9pt, minimum size = 6pt},
    link/.style = {draw = black, line width = .65pt, line cap = round},
    cut tick/.style = {draw = red!65!black, line width = 1.2pt, line cap = round},
    star text/.style = {font = \small, inner sep = 2pt},
    panel/.style = {anchor = base, font = \small\bfseries, inner sep = 0pt}
]
    \node[panel] at (0,1.80) {(a) Chosen crossings};
    \draw[link] (-1.65,0) -- (1.65,0);
    \draw[link] (0,-1.10) -- (0,1.10);
    \node[star vertex] at (0,0) {};
    \node[star text, above right = 2pt] at (0,0) {$E_0$};
    \foreach \x/\i in {-1.65/1,1.65/2} {
        \node[star vertex] at (\x,0) {};
        \node[star text, above = 3pt] at (\x,0) {$-2$};
        \node[star text, below = 3pt] at (\x,0) {$F_{\i}$};
    }
    \foreach \y/\i in {1.10/3,-1.10/4} {
        \node[star vertex] at (0,\y) {};
        \node[star text, right = 3pt] at (0,\y) {$F_{\i}$};
        \node[star text, left = 3pt] at (0,\y) {$-2$};
    }
    \foreach \x in {-.82,.82}
        \draw[cut tick] (\x,-.10) -- (\x,.10);

    \begin{scope}[xshift = \panelOffset]
        \node[panel] at (0,1.80) {(b) Two blow-ups at each crossing};
        \draw[link] (-3.6,0) -- (3.6,0);
        \draw[link] (0,-1.10) -- (0,1.10);
        \node[star vertex] at (0,0) {};
        \node[star text, above right = 2pt] at (0,0) {$E_0$};
        \foreach \y/\i in {1.10/3,-1.10/4} {
            \node[star vertex] at (0,\y) {};
            \node[star text, right = 3pt] at (0,\y) {$F_{\i}$};
            \node[star text, left = 3pt] at (0,\y) {$-2$};
        }
        \foreach \x/\i in {-3.6/1,3.6/2} {
            \node[star vertex] at (\x,0) {};
            \node[star text, above = 3pt] at (\x,0) {$-3$};
            \node[star text, below = 3pt] at (\x,0) {$F_{\i}$};
        }
        \foreach \x in {-2.4,2.4} {
            \node[star vertex] at (\x,0) {};
            \node[star text, above = 3pt] at (\x,0) {$-2$};
        }
        \foreach \x/\i in {-1.35/1,1.35/2} {
            \node[star survivor] at (\x,0) {};
            \node[star text, above = 3pt] at (\x,0) {$-1$};
            \node[star text, below = 3pt] at (\x,0) {$S_{\i}$};
        }
    \end{scope}
\end{tikzpicture}
\caption{Filling a four-arm star.}
\label{fig:filling-four-arm-star}
\end{figure}
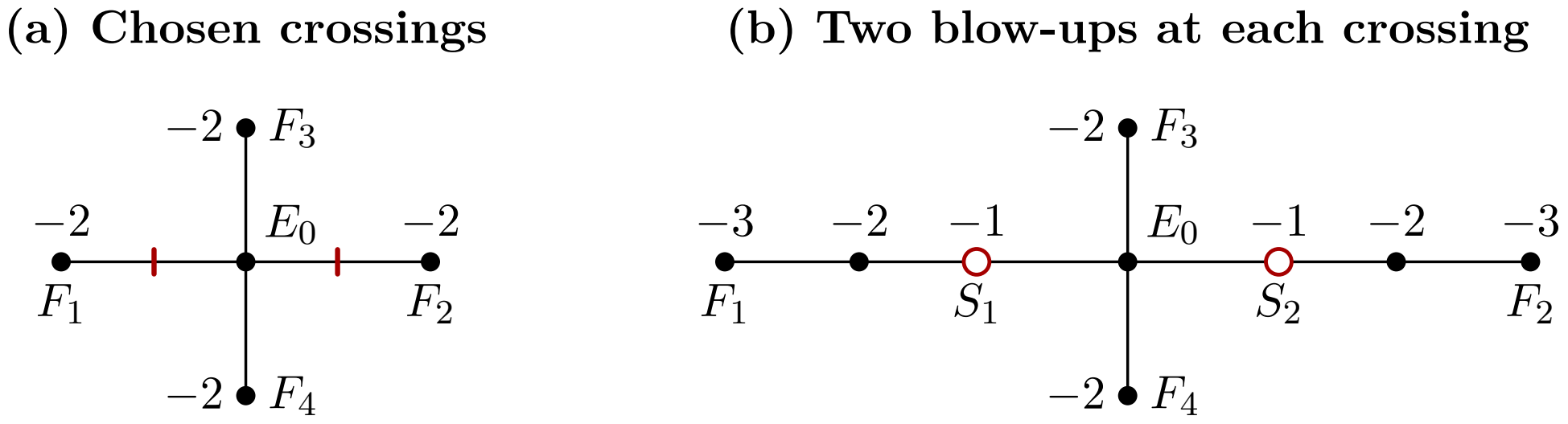

For a four-arm star, we blow up $E_0 \cap F_1$ and $E_0 \cap F_2$, leaving the central curve connecting the remaining two arms in a chain. At each of the chosen crossings, perform $k$ blow-ups following $E_0$ and denote the last exceptional curves by $S_1$ and $S_2$, respectively. Each arm consists of a single $(-2)$-curve $F_j$, so $d_j = 1$ for every $j$ and \eqref{uni:starnegative} gives $b > 2$. Figure~\ref{fig:filling-four-arm-star} illustrates the case $k = 2$.
The strict transforms of $F_3,E_0,F_4$ form the middle chain $[2,b + 2k,2]$ and each outer chain is $[3,(k - 1) \times 2]$. Applying \eqref{uni:chain} at the two ends of the middle chain gives $2A_{Z_m}(F_j) = 1 + A_{Z_m}(E_0)$ for $j = 3,4$, so the equation at $E_0$ reduces to
\[
    (b + 2k) A_{Z_m}(E_0) = A_{Z_m}(F_3) + A_{Z_m}(F_4) = 1 + A_{Z_m}(E_0),
\]
which yields $A_{Z_m}(E_0) = 1 / (b + 2k - 1)$. Each survivor meets $E_0$ on one side and the end of an outer chain on the other, and as in the computation for \eqref{uni:forktest}, that outer endpoint has log discrepancy $2k / (2k + 1)$. Thus \eqref{uni:twoneighbours} tell us that for $j = 1,2$,
\[
    (K_{X_m} + \Delta_m) \cdot S_j
    = \frac{1}{2k + 1} - \frac{1}{b + 2k - 1}
    = \frac{b - 2}{(2k + 1)(b + 2k - 1)} > 0.
\]
The construction therefore contracts the three chains to three cyclic quotient singularities on $Z_m$.

\begin{remark}
    The filling construction in this section can be understood in the more general framework of toroidal compactifications developed in \cite{AMRT}. This leads to natural questions of higher generalizations, which will be studied elsewhere. 
\end{remark}

\end{document}